\documentclass[10pt]{amsart}
\usepackage{geometry}
\usepackage{hyperref}
\usepackage{graphicx}
\usepackage{enumitem}
\usepackage{amssymb}
\usepackage{mathrsfs}
\usepackage{amsthm}

\newtheorem{theorem}{Theorem}

\newtheorem{corollary}[theorem]{Corollary}

\newtheorem{theoremn}{Theorem}[section]
\newtheorem{lemman}[theoremn]{Lemma}
\newtheorem{propositionn}[theoremn]{Proposition}

\newtheorem{corollaryn}[theoremn]{Corollary}

\newtheorem*{theorem*}{Theorem}
\newtheorem*{lemma*}{Lemma}

\theoremstyle{definition}

\newtheorem{remark}[theoremn]{Remark}
\newtheorem{example}[theoremn]{Example}

\newtheoremstyle{definition*}{\topsep}{\topsep}{}{0pt}{\bfseries}{.}{ }{\thmname{#1}\thmnumber{ #2}\thmnote{ (#3)}}
\theoremstyle{definition*}
\newtheorem*{definition*}{Definition}
\newtheorem*{remark*}{Remark}
\newtheorem*{claim*}{Claim}

\newcommand{\eqn}[1]{\eqno\hbox{\refstepcounter{equation}\label{eq:#1}\normalfont(\theequation)}}
\newcommand{\eref}[1]{\eqref{eq:#1}}
\newcommand{\tr}{\operatorname{tr}}
\newcommand{\rank}{\operatorname{rk}}
\newcommand{\Syl}{\operatorname{Syl}}
\newcommand{\diag}{\operatorname{diag}}
\newcommand{\im}{\operatorname{im}}

\newcommand{\R}{\mathbb R}
\newcommand{\C}{\mathbb C}
\newcommand{\Z}{\mathbb Z}
\newcommand{\F}{\mathbb F}

\newcommand{\ZZ}{\mathcal Z}
\newcommand{\VV}{\mathcal V}
\newcommand{\AAset}{\mathcal A}

\newcommand{\ip}[2]{\langle #1,#2\rangle}
\newcommand{\abs}[1]{\lvert #1\rvert}
\newcommand{\nm}[1]{\lVert #1\rVert}

\newcommand{\ind}{\operatorname{Ind}}
\newcommand{\res}{\mathcal R}
\newcommand{\infla}{\mathcal F}
\newcommand{\one}{\mathbf1}
\newcommand{\conj}[1]{\overline{#1}}

\newcommand{\aut}{\operatorname{Aut}}
\newcommand{\sgn}{\operatorname{sgn}}

\begin{document}
\baselineskip 13pt

\title[A shorter proof of the odd order theorem]{A shorter proof of the odd order theorem}
\author{{M.~Yas\.{I}r} K{\i}zmaz}
\address{Department of Mathematics, Bilkent University, 06800 Bilkent, Ankara, Turkey}
\email{yasirkizmaz@bilkent.edu.tr}

\begin{abstract}
A famous theorem of Feit and Thompson states that every finite group of odd order is solvable.
In this article, we give a shorter proof of this theorem by using orthogonal projections on the
lattice of virtual characters. We carry out the required local analysis by adapting and
shortening the arguments of Bender and Glauberman. Firstly, we show
that if all maximal subgroups of a minimal counterexample are of Type I, then a congruence modulo
four gives incompatible projection bounds. Here we use at most two orbits of pairs of linear
characters for each conjugacy class of maximal subgroups. Secondly, for Type P we construct the
Feit-Thompson character grid from the image of one real skew-symmetric matrix in each ambient
group. Lastly, we prove that a second projection removes a pair of conjugate characters from the
inner product on the domain of the Dade isometry. The resulting norm and support bounds suffice
for the final comparison. The first and the last step use an operator built from a choice of
signs on the pairs of mutually inverse conjugacy classes, which exists in every group of odd
order.
\end{abstract}

\maketitle

\section{Introduction}

All groups considered in this article are finite. A famous result of Feit and Thompson in
\cite{FT} states:

\begin{theorem*}[Feit-Thompson]
Every group of odd order is solvable.
\end{theorem*}

In this article, we give a shorter proof of this theorem. In Sections
\ref{sec small}--\ref{sec partners}, we carry out the local analysis by adapting and
shortening the arguments of Bender and Glauberman \cite{BG}. The results we invoke from
\cite{BG} without proof are standard preliminary results. On the character side, our
proof uses orthogonal projections on the lattice of virtual characters.

Let us first recall some of the history. In 1957, Suzuki proved the solvability of groups of odd
order in which the centralizer of every nonidentity element is abelian (see \cite{Su}). In 1960,
Feit, Hall and Thompson extended this result in \cite{FHT} to the case that every nonidentity
element has a nilpotent centralizer. The general case was settled by Feit and Thompson in
\cite{FT}. The division between local analysis and character theory in
\cite[Chapters III--V]{FT} is retained in the revision by Bender and Glauberman \cite{BG} and
Peterfalvi \cite{PF}. Glauberman describes the revision in \cite{Gl}. It also forms the basis of
the formal proof of Gonthier et al. (see \cite[Sections 1--2]{Gon}).

One difficulty in the proof of the theorem is that the natural isometries from a subgroup to the
whole group are defined only on class functions with restricted support. For example, let
$L\leq G$ where $|G|$ is odd, and let $H$ be a normal Hall subgroup of $L$. Assume that the Dade
isometry $\tau$ into class functions on $G$ is defined on functions supported on
$H^\#=H\setminus\{1\}$. If $\chi$ is induced from a linear character of $H$, then $\chi$ has
nonzero degree, and so $\tau\chi$ is not defined. On the other hand, $\chi-\conj\chi$ vanishes
at the identity and can be transported. Coherence theory addresses this difficulty by extending
an isometry from differences to a family of characters. It is natural to wonder how much of such
an extension is needed to compare two maximal subgroups. This is our motivation for the
following theorem.

Before stating our main result, we note some of our conventions: Let $L=H\rtimes A$ be a
subgroup of a group $G$ of odd order where $H$ is a normal Hall subgroup of $L$ and $e=|A|>1$.
Let $Z\leq Z(H)$ be normal in $L$. We write $\tau$ for the Dade isometry defined on the class
functions of $L$ which are supported on $H^\#$, under the fusion and centralizer hypotheses of
Section \ref{sec transport}. On the real span of the nonprincipal irreducible characters of $G$,
we construct an orthogonal operator $J_G$ with $J_G^2=-I$. We postpone the definition of $J_G$
to Section \ref{sec p}.

The following is the main theorem of our article.

\begin{theorem}\label{thm A}
Let $L=H\rtimes A$, $Z$, $\tau$ and $J_G$ be as above. Assume that
$\sqrt{|H|}-\sqrt{|H:Z|}>e$ and that $\chi$ is induced from a linear character of $H/H'Z$ with
$A$-orbit of length $e$. Set $\sigma=\tau(\chi-\conj\chi)$ and let $\Pi$ be the projection onto
the real plane spanned by $\sigma$ and $J_G\sigma$. Then for all class functions $f$ on $L$
satisfying $f(x^{-1})=\conj{f(x)}$, we have
$$
 \nm{(I-\Pi)\tau f}^2
 =\nm f^2-\abs{\ip f\chi}^2-\abs{\ip f{\conj\chi}}^2
 \qquad (\operatorname{supp} f\subseteq H^\#).
$$
\end{theorem}

Thus, we can remove the two local coordinates from every scalar product by projecting on the
global side. The vector $\sigma$ is a virtual character of $G$ of
squared norm two with $\conj\sigma=-\sigma$, and so $\sigma=\psi-\conj\psi$ for some irreducible
character $\psi$ of $G$. The operator $J_G$ sends each nonprincipal irreducible character
$\psi$ to $\pm\conj\psi$, with opposite signs for $\psi$ and $\conj\psi$. Hence,
$J_G\sigma=\pm(\psi+\conj\psi)$ and $\Pi$ is the projection onto the plane spanned by $\psi$ and
$\conj\psi$. The proof of Theorem \ref{thm A} shows more: for one of the signed
choices $\psi$, $-\conj\psi$, the two coordinates of $\tau f$ in this plane are $\ip f\chi$ and
$\ip f{\conj\chi}$ (see \eref{oneaxis} and its transpose). Thus, on its whole domain, $\tau$
behaves as if it were defined at $\chi$ and $\conj\chi$.

Theorem \ref{thm A} is used twice in our proof. As a first consequence of it, we obtain the
following.

\begin{corollary}\label{cor B}
Assume the hypotheses and the notation of Theorem \ref{thm A}. Set
$\rho=\ind_H^L E_H$ and $Y=(I-\Pi)\tau(\rho-\chi)$. Let $\AAset$ be the union of the
sets to which $\tau$ transports $H^\#$. Then
$$
 \nm Y^2=e,\qquad \nm{Y-e\one_{\AAset}}^2=e/|H|.
$$
Consequently, $Y$ is orthogonal to every virtual character of squared norm less than $|H|/e$
vanishing on $\AAset$.
\end{corollary}

In the last assertion, the strict inequality makes the inner product smaller than one in
absolute value, and integrality does the rest. The applications in Sections \ref{sec five} and
\ref{sec final} depend on which characters can be tested in this way. Theorem \ref{thm A} and
Corollary \ref{cor B} are contained in Theorem \ref{thm delete} and Corollary \ref{cor mass},
respectively.

\subsection{Origin of the projections}
The starting point was the proof of two solvability theorems of Isaacs given in
\cite[Proposition 2.2 and Section 3]{ysr} by the author. In the case $p=3$, the commuting graph
on involutions of a minimal counterexample is regular of valency $d$, and any two distinct
vertices have exactly one common neighbor. Thus, its adjacency matrix $A$ satisfies
$$
 A^2=(d-1)I+\one\one^{\mathsf T}.
$$
For $d>2$ and a prime $\ell\mid d-1$, this gives that
$A^\ell\equiv\one\one^{\mathsf T}\pmod\ell$. Taking traces yields a contradiction as the graph
has $d^2-d+1$ vertices and $\tr(A^\ell)\equiv(\tr A)^\ell=0\pmod\ell$.

We first applied this counting idea to groups of odd order in which every nonidentity element
has a nilpotent centralizer. As we mentioned above, Feit, Hall and Thompson proved the
solvability of these groups in \cite{FHT}, extending the result of Suzuki for abelian
centralizers in \cite{Su}. In the argument for these CN-groups given in
\cite[Sections 1--5]{CN}, a partition by subgroups takes the place of the graph. Let $C_H$ be
the incidence matrix of elements and right cosets of $H$. The $(x,y)$ entry of
$C_H C_H^{\mathsf T}$ is one if $xy^{-1}\in H$ and zero otherwise. Dividing the matrix by $|H|$
gives the orthogonal projection onto functions constant on the cosets. Keeping these projections
separate allows us to compare the contributions of different subgroups.

The second ingredient is special to odd order. In a group $D$ of odd order, no nonidentity
element is conjugate to its inverse. Thus, the nonidentity classes come in pairs, and we can
distinguish the two classes of each pair by assigning them opposite signs. The same choice of
signs gives a skew-adjoint operator $J_R$ in every unitary representation $R$ of $D$, with
$J_R^2=P_R-I$ for the fixed-space projection $P_R$. On a nonprincipal irreducible
representation, $J_R$ is one of the scalars $\mathrm i$ and $-\mathrm i$, and so the class signs
select one character from each nonprincipal conjugate pair $\{\chi,\conj\chi\}$. On a real
representation with zero fixed space, we obtain an equivariant complex structure. Quillen
obtains such a structure in \cite[pp. 31--32]{Q} by choosing one irreducible representation from
each nontrivial dual pair. Here the choice is made on conjugacy classes, and every intertwiner
preserves the construction. On passing to traces, we obtain the operator $J_D$ on class
functions and the parity identity \eref{even}.

The choices for different groups are independent. In particular, we need no compatibility of the
signs with the Dade isometry. We use the intertwining-number formula, induction and restriction,
and Fourier analysis on abelian groups. For the underlying character theory, we refer to
\cite[Chapters 2 and 5]{Isch}. We do not need to choose a basis of irreducible characters of the
ambient group in the proofs.

\subsection{Relation to the classical proof}
On the character side, the two comparisons most relevant to our proof concern the grid and
coherence.

For the cyclic subgroup arising in Type P, the grid is the one in \cite[Lemma 13.1]{FT} and
\cite[(3.2)]{PF}. Collins gave a combinatorial proof in \cite{C}, as discussed in
\cite[p. 93]{PF}. For $W=A\times B$, the data available on $A^\#B^\#$ give induced differences
indexed by rectangles of the character group of $W$. After subtracting the principal character,
each has squared norm three. In Theorem \ref{thm grid}, we combine their skew parts with
coefficients summing to zero in one direction. The image projection of the resulting convolution
matrix separates the two edges of the grid by \eref{read}. The interior then follows from the
rectangles. This matrix is chosen for the particular subgroup $W$ and can have a kernel beyond
the constants.

The orthogonal splitting in \cite[(5.4)]{PF} already separates the constituents of a transported
difference from their orthogonal complement. For our $\chi$, these constituents span the plane
of $\Pi$. Equation \eref{oneaxis} and its conjugate identify both coordinates for every
supported function. This gives the estimates for $Y$ before any coherent extension has been
constructed. One can compare this with the use of coherence for $\tau(\rho-\chi)$ in
\cite[(7.8)]{PF}.

In his proof of coherence under the Frobenius section hypotheses of \cite[Theorem 1]{Si}, Sibley
uses class multiplication to obtain a divisibility condition. In Lemma \ref{lem single}, the
integer to be estimated is a Fourier coefficient of the adjoint of an integral extension of
$\tau$, restricted to a central subgroup $Z$ of $H$. Counting fixed points on the sets $zR(z)$
and their conjugates gives divisibility by $|H:Z|$. A norm bound then forces all the
nonprincipal coefficients on $Z$ to be equal. We recover the Frobenius case \cite[(12.6)]{PF} as
a consequence. For the exclusion of Type V \cite[(10.10)]{PF} and the last comparison, we use
the formula directly.

\subsection{Reduction and local preliminaries}
Let $G$ be a counterexample of least order to the theorem of Feit and Thompson. Then $G$ is a
nonabelian simple group and all proper subgroups of $G$ are solvable, as solvability is closed
under extensions. We write $x^g=g^{-1}xg$, $X^G=\bigcup_{g\in G}X^g$ and
$X^\#=X\setminus\{1\}$. A subset of $G^\#$ is said to be \textbf{TI} if its distinct conjugates
are disjoint. For a subgroup, this condition is applied to its nonidentity elements. We write
$\pi(M)$ for the set of prime divisors of $|M|$. For a maximal subgroup $M$ of $G$, we set
$$
 \sigma(M)=\{r\in\pi(M):N_G(P)\leq M
       \text{ for }P\in \Syl_r(M)\},
 \qquad H_M=O_{\sigma(M)}(M).
$$
We prove that $1<H_M\leq M'<M$, that $H_M$ is a Hall subgroup of $G$ and that $M=H_M\rtimes E$
where $E$ is of rank at most two and $E'$ is nilpotent. We write $\tau_2(M)$ for the set of
primes of rank two in $E$. Let $\kappa(M)$ be the set of primes $r\in\pi(E)$ for which a Sylow
$r$-subgroup of $E$ is cyclic and some element of order $r$ in $E$ fixes a nonidentity element
of $H_M$. We say that $M$ is of \textbf{Type I} if $\kappa(M)$ is empty and of \textbf{Type P}
otherwise.

We establish the local facts just stated in Sections \ref{sec small}--\ref{sec planes}. We
derive the length bound by using \eref{endvariance} and an orbit count. Transitivity and
uniqueness follow the arguments of \cite[Sections 7--9]{BG} and Bender \cite{B}. The preliminary
results we use include Thompson's characteristic subgroup theorem, the Hall-Higman theorem and
the $ZJ$-theorem in the forms of \cite[Theorems 1.13, 6.1 and 6.2]{BG}. We use the last two
results only in solvable groups.

\subsection{How the character argument simplifies the local analysis}
The structural alternatives of Peterfalvi in \cite[(8.8)]{PF} draw on \cite[Section 16]{BG}.
Several of the finer distinctions among maximal subgroups enter the proof through the hypotheses
of the coherence theorems. The projections allow us to stop the local analysis earlier in two
cases and to defer a third question until the character calculation has supplied more
information.

First assume that every maximal subgroup is of Type I. In \cite[(8.1.c), (8.3)]{PF}, the local
description includes, for each complement $E$, a subgroup of the same exponent as $E$ acting
freely on the nonidentity elements of the kernel. Once fusion and the partition of $G^\#$ have
been established in Section \ref{sec one}, an orbit bound suffices in place of this condition.
Let $m$ be the least complement order. For each conjugacy class of maximal subgroups, we choose
one Sylow factor $P$ of $H_M$. By Lemma \ref{lem minorbit}, we have $|E:E_\lambda|\geq m$ for
every nonprincipal linear character $\lambda$ of $P/\Phi(P)$, with strict inequality if
$|E|>m$. We use at most two $E$-orbits of inverse pairs per class. For choices from distinct
classes, the two normalized inner products in \eref{Imod} are even and their sum is two modulo
four. Thus, exactly one of them is two modulo four. Applying Bessel's inequality in the two
directions gives \eref{Icost}. Together with the orbit bound, these inequalities contradict the
partition identity \eref{partitionI}.

Section \ref{sec prime} proves the prime partition in general. The argument with a line in
\eref{line} treats together the cases of
\cite[Theorem 12.7, Lemma 12.8 and Corollary 12.9]{BG}. Proposition \ref{prop partners} recovers
the pairing of \cite[Theorem 14.7]{BG} by maximizing $|W|$ and using \eref{paircost}. The two
Type P classes have representatives meeting in the cyclic group $W$ used for the grid of
Sections \ref{sec grid} and \ref{sec local}.

For Type V, Peterfalvi uses the three cases of \cite[(8.7)]{PF} to establish coherence in the
proof of \cite[(10.10)]{PF}. Our argument treats Type V without this subdivision. Write
$L=H\rtimes A$ where $H=L'$ is nilpotent and $e=|A|$. A nonprincipal column of the local grid
gives an irreducible character of $H$ of degree at least $2e-1$. Hence,
$|H:Z(H)|\geq(2e-1)^2$. Since $|Z(H)|\geq3$, this yields that
$$
 \sqrt{|H|}-\sqrt{|H:Z(H)|}\geq(\sqrt3-1)(2e-1)>e.
$$
Thus, the grid itself supplies the numerical hypothesis of Theorem \ref{thm delete}. After
deleting one conjugate pair, a single pair of columns suffices to identify $Y$ with the first
column sum in Theorem \ref{thm five}.

Lastly, the comparison in Section \ref{sec final} requires a Frobenius subgroup of Type I.
Peterfalvi proves the Frobenius property for every maximal subgroup of Type I in
\cite[(12.7)]{PF}. We prove it for the particular maximal subgroup needed here, after Sections
\ref{sec module} and \ref{sec field} have identified the two field actions. At that stage, the
two Sylow subgroups are elementary abelian of rank at least three. By using these ranks and the
action of the field multipliers, we show in Lemma \ref{lem normalizer} that the complement has
no elementary abelian subgroup of rank two. The normalizer calculation \eref{intersection} then
gives the strict containment needed for the order bound in that lemma.

The classical proof concludes with the group-theoretic argument of \cite[Chapter VI]{FT},
simplified by Peterfalvi in \cite{Pe} and presented in \cite[Appendix C]{BG}. Here we apply the
deletion formula to the Frobenius subgroup just obtained. Parity forces every grid coefficient
of $Y$ to be odd. These coefficients exhaust its squared norm, leaving a support bound
incompatible with the sizes of the conjugacy sets.

The article is organized as follows.
Sections \ref{sec p} and \ref{sec transport} contain the character-theoretic tools, Sections
\ref{sec small}--\ref{sec partners} the local analysis together with the exclusion of the case
of Type I alone in Section \ref{sec one}, and Sections \ref{sec grid}--\ref{sec final} the
character arguments for Type P. A reader who is mainly interested in the new ideas may read
Section \ref{sec p} and then pass to Sections \ref{sec grid}--\ref{sec centre}, which depend on
the local analysis only through the hypotheses stated there.

\section{Compatible orientations and the trace lattice}\label{sec p}

Let $D$ be a group of odd order. In this section, we choose a sign on each pair of mutually
inverse classes of $D$ and build from this choice an operator $J_R$ in every unitary
representation $R$ of $D$ and an operator $J_D$ on class functions satisfying the parity
identity \eref{even}. The proofs do not use a list of the irreducible characters of $D$, but we
use irreducible characters freely in the explanations and in the examples.

\subsection{The problem}
Let $\tau$ be the Dade isometry of Section \ref{sec transport} into the class functions of a
group $G$ of odd order, and let $\chi$ be a nonprincipal irreducible character in the source
such that $\chi-\conj\chi$ lies in the domain of $\tau$. Then $\tau\chi$ is not defined, but
$\sigma=\tau(\chi-\conj\chi)$ is a virtual character of $G$ of squared norm two with
$\conj\sigma=-\sigma$, as $\tau$ preserves virtual characters and commutes with complex
conjugation. Thus, $\sigma=\psi-\conj\psi$ for some irreducible character $\psi$ of $G$. To
recover $\psi$ and $\conj\psi$ from $\sigma$ by a linear operation, we need a rule which selects
one member of each pair $\{\psi,\conj\psi\}$ of nonprincipal irreducible characters. Given such
a rule, we define a real linear operator $J$ by $J\psi=\conj\psi$ and $J\conj\psi=-\psi$ for
each selected $\psi$. Then $J^2=-I$ on the real span of the nonprincipal irreducible characters
and $J(\psi-\conj\psi)=\pm(\psi+\conj\psi)$ for every such $\psi$, with the plus sign if $\psi$
is selected. Hence, $\sigma$ and $J\sigma$ span the same plane as $\psi$ and $\conj\psi$.

We make the selection on conjugacy classes: we select one class from each pair of mutually
inverse classes. The resulting operator on a
representation $R$ is $J_R=R(j)$ for a single central element $j$ of the group algebra, and so
every intertwiner respects it. The operator $J_D$ on class functions is obtained by taking
traces. It sends a nonprincipal irreducible character $\chi$ to $\pm\conj\chi$, whereas $J_R$
is the scalar $\pm\mathrm i$ on the corresponding representation.

\subsection{Class signs and the operator \texorpdfstring{$J_R$}{J}}
Let $D$ be a group of odd order $n$. We pair the nonidentity classes of $D$ by inversion. Note
that no such class is fixed. In fact, if $g^x=g^{-1}$, then $x^2$ centralizes $g$, and so does $x$ as $x$ is a power of
$x^2$. Then $g=g^{-1}$, which gives $g=1$ as $n$ is odd. We choose a class function $\epsilon$
with opposite signs $\pm1$ on each pair and $\epsilon(1)=0$. Thus,
$$
 \epsilon(g^{-1})=-\epsilon(g)\in\{1,-1\}\qquad(g\in D^\#).
$$
We call $\epsilon$ a choice of \textbf{class signs} for $D$. If $D$ has $k$ classes, then there
are $2^{(k-1)/2}$ such choices. In this section, an \textbf{action} of $D$
means a finite-dimensional complex representation of $D$. By averaging a
Hermitian inner product, we may take each such action to be unitary.
For an action $R$, we set
$$
 P_R=n^{-1}\sum_gR(g),\quad K_R=\sum_g\epsilon(g)R(g),\quad
 J_R=K_R(P_R-K_R^2)^{-1/2}. \eqn{polar}
$$
Here $P_R$ is the orthogonal projection onto the space of fixed vectors of $R$. We call the
orthogonal complement of the fixed space the \textbf{moving part} of $R$. We shall see that
$K_R$ is skew-adjoint, vanishes
on the fixed space and is invertible on the moving part. Thus, $J_R$ is the polar factor
of $K_R$, that is, $K_R$ divided by its absolute value on the moving part. The summand $P_R$ in
\eref{polar} only makes the operator under the root invertible on the fixed space, where
$J_R=0$.

\begin{lemman}\label{lem parity}
The positive inverse square root in \eref{polar} exists. We have $J_R^*=-J_R$,
$J_R^2=P_R-I$ and $TJ_R=J_ST$ for every intertwiner $T:R\to S$.
Moreover, the construction commutes with complex conjugation.
\end{lemman}

\begin{proof}[\textbf{Proof.}]
We work in the rational group algebra $\mathbb QD$ and set
$$
 p=n^{-1}\sum_g g,\qquad k=\sum_g\epsilon(g)g,\qquad c=p-k^2,
$$
so that $P_R=R(p)$ and $K_R=R(k)$ for every action $R$. The elements $p$, $k$ and $c$ are
central as $\epsilon$ is a class function.

\textbf{Step 1.} The matrix $K_R$ is skew-adjoint, $K_RP_R=P_RK_R=0$ and $P_R-K_R^2$ is
positive semidefinite. Since $R$ is unitary, we have $R(g)^*=R(g^{-1})$. Hence, $P_R^*=P_R$ and
$$
 K_R^*=\sum_g\epsilon(g)R(g^{-1})=\sum_g\epsilon(g^{-1})R(g)=-K_R .
$$
We have $R(h)P_R=P_R$ for all $h\in D$. Thus, $P_R$ is the orthogonal projection onto the fixed
space and
$$
 K_RP_R=P_RK_R=\Big(\sum_g\epsilon(g)\Big)P_R=0,
$$
as the signs cancel in pairs. Note that $-K_R^2=K_R^*K_R$ is positive semidefinite. Thus,
$C_R=P_R-K_R^2=R(c)$ is Hermitian and positive semidefinite.

\textbf{Step 2.} The element $c$ is a unit of $\mathbb QD$.
This is the place where the oddness of $n$ is used. Let $\Gamma$ be the ring of all elements of
$\mathbb QD$ whose coefficients have odd denominators. Since $n$ is odd, we have
$n^{-1}\equiv1\pmod2$ among such rationals, and $\epsilon(g)\equiv1\pmod2$ for $g\neq1$. Hence,
$$
 p\equiv\sum_g g,\qquad k\equiv\sum_{g\neq1}g\equiv p-1\pmod{2\Gamma}.
$$
As $p^2=p$, we obtain that $k^2\equiv(p-1)^2=1-p$ and so
$$
 c=p-k^2\equiv 2p-1\equiv1\pmod{2\Gamma}.
$$
With respect to the basis $D$ of $\Gamma$, left multiplication
by $c$ has a matrix with entries of odd denominator which is congruent to the identity matrix
modulo $2$. Its determinant is congruent to $1$ modulo $2$, and so it is nonzero. Thus, left
multiplication by $c$ is bijective on $\mathbb QD$ and there is $c'\in\mathbb QD$ with $cc'=1$.
It follows that $C_R=R(c)$ is invertible in every action $R$, with inverse $R(c')$. By Step 1,
$C_R$ is positive definite. In particular, the positive inverse square root $C_R^{-1/2}$
exists.

\textbf{Step 3.} The operator $J_R$ is the image of one central element of the real group
algebra. Let $t_1,\ldots,t_m$ be the distinct eigenvalues of left multiplication by $c$ on $\C D$. They
are positive real numbers, by Steps 1 and 2 applied to the regular action. Choose a real
polynomial $q$ with $q(t_i)=t_i^{-1/2}$ for all $i$, and set
$$
 j=k\,q(c)\in\R D .
$$
Let $\mu=\prod_i(X-t_i)$. Left multiplication by $c$ is Hermitian in the regular action, and
hence is annihilated by $\mu$. Applying this to the identity element, we get $\mu(c)=0$ in
$\C D$, and hence $\mu(C_R)=R(\mu(c))=0$ for every action $R$. Thus, every eigenvalue of the
Hermitian matrix $C_R$ is among the $t_i$ and $q(C_R)=C_R^{-1/2}$. We obtain that
$$
 J_R=K_RC_R^{-1/2}=R(j)\qquad\text{for every action }R.
$$

\textbf{Step 4.} The assertions of the lemma hold. An intertwiner $T:R\to S$ satisfies $TR(g)=S(g)T$ for all $g$, and hence $TR(j)=S(j)T$. As
$j$ has real coefficients, replacing all the matrices $R(g)$ by their complex conjugates
replaces $J_R$ by its complex conjugate. The matrix $C_R^{-1/2}$ is Hermitian and commutes
with $K_R$. Thus, $J_R^*=C_R^{-1/2}K_R^*=-J_R$ by Step 1. Lastly,
$J_R^2=K_R^2C_R^{-1}$. On the fixed space, we have $K_R=0$ and so $J_R^2=0=P_R-I$ there. On
the moving part, we have $P_R=0$ and $C_R=-K_R^2$, and so $J_R^2=-I=P_R-I$ there as well.
\end{proof}

In particular, if $R$ is a real orthogonal action without nonzero fixed vectors, then $J_R$ is
a real orthogonal matrix commuting with $D$ such that $J_R^2=-I$. This is the equivariant
complex structure mentioned in the introduction.

\subsection{What \texorpdfstring{$J_R$}{J} does on an irreducible action}
The following lemma describes $J_R$ completely, as every action is an orthogonal direct sum of
irreducible ones. We do not use it in the proofs.

\begin{lemman}\label{v2 lem sign}
Let $R$ be an irreducible unitary action of $D$ with character $\chi$. If $\chi$ is principal,
then $J_R=0$. Otherwise, $K_R=\omega_\chi I$ where
$$
 \omega_\chi=\frac1{\chi(1)}\sum_{g\in D}\epsilon(g)\chi(g) \eqn{v2 omega}
$$
is a nonzero purely imaginary number, and
$$
 J_R=s(\chi)\,\mathrm i\,I,\qquad s(\chi)=\sgn(\operatorname{Im}\omega_\chi)\in\{1,-1\}.
 \eqn{v2 sign}
$$
Moreover, $s(\conj\chi)=-s(\chi)$.
\end{lemman}

\begin{proof}[\textbf{Proof.}]
If $\chi$ is principal, then $P_R=I$ and $J_R^2=P_R-I=0$. Since $J_R$ is skew-adjoint, we get
that $J_R=0$. Assume that $\chi$ is not principal. Then $P_R=0$. The matrix $K_R$ commutes with
every $R(g)$, and so $K_R=\omega I$ for a scalar $\omega$ by Schur's lemma. Taking traces gives
$\omega=\omega_\chi$. Since $\epsilon$ is real and $\epsilon(g^{-1})=-\epsilon(g)$, we have
$$
 \conj{\omega_\chi}=\frac1{\chi(1)}\sum_g\epsilon(g)\chi(g^{-1})=-\omega_\chi .
$$
Thus, $\omega_\chi$ is purely imaginary. By Lemma \ref{lem parity}, the scalar
$P_R-K_R^2=-\omega_\chi^2=|\omega_\chi|^2$ is nonzero. It follows that
$J_R=(\omega_\chi/|\omega_\chi|)I$, which is \eref{v2 sign}. Lastly,
$\omega_{\conj\chi}=\conj{\omega_\chi}=-\omega_\chi$ as $\epsilon$ is real.
\end{proof}

Thus, a choice of class signs determines a sign $s(\chi)$ for every nonprincipal irreducible
character $\chi$ of $D$, and exactly one member of each pair $\{\chi,\conj\chi\}$ has sign
$+1$. This is the selection rule asked for at the beginning of the section.

\begin{remark}\label{v2 rem mod2}
The nonvanishing of $\omega_\chi$ is the heart of the construction. In the language of
characters, Step 2 of the proof of Lemma \ref{lem parity} reads as follows. Let $\chi$ be a nonprincipal irreducible
character of $D$. Then $\sum_g\chi(g)=0$. As $\epsilon(g)-1\in\{0,-2\}$ for $g\neq1$, we have
$$
 \sum_g\epsilon(g)\chi(g)\equiv\sum_{g\neq1}\chi(g)=-\chi(1)
$$
modulo twice the ring of algebraic integers. If the left side were zero, then $\chi(1)/2$ would
be an algebraic integer. This is not the case as $\chi(1)$ divides $n$ and hence is odd. The
proof of Lemma \ref{lem parity} is the same argument carried out in the group algebra. Note that a
real-valued $\chi$ would have a real $\omega_\chi$. Thus, we also recover the classical fact
that a group of odd order has no real-valued nonprincipal irreducible character.
\end{remark}

To warm up, we compute the signs in three small groups.

\begin{example}\label{v2 ex cyclic}
Let $D=\langle g\rangle$ be cyclic of order $3$ and choose $\epsilon(g)=1$,
$\epsilon(g^{-1})=-1$. Let $\zeta=e^{2\pi\mathrm i/3}$ and let $\lambda_k$ be the linear
character with $\lambda_k(g)=\zeta^k$. By \eref{v2 omega},
$$
 \omega_{\lambda_1}=\zeta-\zeta^{-1}=\mathrm i\sqrt3,\qquad
 \omega_{\lambda_2}=\zeta^{-1}-\zeta=-\mathrm i\sqrt3 .
$$
Thus, $s(\lambda_1)=1$ and $s(\lambda_2)=-1$. It is instructive to look at the regular action
on $\R^3$, where $g$ permutes the coordinates cyclically. Here $K_R=R(g)-R(g)^{\mathsf T}$ and
$K_R^2=3P_R-3I$, so that $P_R-K_R^2=3I-2P_R$ and
$$
 J_R=\frac1{\sqrt3}\,K_R=\frac1{\sqrt3}
 \begin{pmatrix}0&-1&1\\1&0&-1\\-1&1&0\end{pmatrix}.
$$
This matrix kills the line of constant vectors and rotates the plane $x_1+x_2+x_3=0$ through a
right angle. It is the vector product with the unit vector $(1,1,1)/\sqrt3$.

Now let $D=\langle g\rangle$ be cyclic of order $7$, with $\zeta=e^{2\pi\mathrm i/7}$ and
$\lambda_k(g)=\zeta^k$. If $\epsilon(g^a)=1$ for the nonzero squares $a\in\{1,2,4\}$ modulo
$7$, then $\omega_{\lambda_k}$ is a quadratic Gauss sum, equal to $\mathrm i\sqrt7$ for
$k=1,2,4$ and to $-\mathrm i\sqrt7$ for $k=3,5,6$. Thus, the selected characters are
$\lambda_1,\lambda_2,\lambda_4$. If $\epsilon(g^a)=1$ for $a\in\{1,2,3\}$ instead, then
$\operatorname{Im}\omega_{\lambda_k}=2\sum_{a=1}^3\sin(2\pi ak/7)$ is approximately $4.38$,
$-0.48$, $1.25$ for $k=1,2,3$, and the selected characters are
$\lambda_1,\lambda_3,\lambda_5$. Thus, the selection depends on the class signs, and the
absolute values $|\omega_\chi|$ may differ from one character to another. This is why $K_R$ has
to be normalized as in \eref{polar}.
\end{example}

\begin{example}\label{v2 ex frob}
Let $F=\langle x,a\mid x^7=a^3=1,\ a^{-1}xa=x^2\rangle$ be the Frobenius group of order $21$.
Its classes are $\{1\}$, the class $\{x,x^2,x^4\}$ of $x$, the class $\{x^3,x^5,x^6\}$ of
$x^{-1}$, and the cosets $\langle x\rangle a$ and $\langle x\rangle a^{-1}$, which are the
classes of $a$ and $a^{-1}$. Thus, there are two pairs of classes and four choices of class
signs. Let $\zeta=e^{2\pi\mathrm i/7}$ and $\xi=e^{2\pi\mathrm i/3}$. The irreducible
characters are the principal character, the linear characters $\lambda,\conj\lambda$ with
$\lambda(x^ia^j)=\xi^j$, and two characters $\theta,\conj\theta$ of degree $3$ which vanish
outside $\langle x\rangle$ and satisfy
$$
 \theta(x)=\zeta+\zeta^2+\zeta^4=\frac{-1+\mathrm i\sqrt7}2 .
$$
Choose $\epsilon(x)=\epsilon(a)=1$. Counting the elements of each class, we get that
$$
 \omega_\lambda=3-3+7\xi-7\conj\xi=7\sqrt3\,\mathrm i,\qquad
 \omega_\theta=\tfrac13\big(3\theta(x)-3\conj{\theta(x)}\big)=\sqrt7\,\mathrm i .
$$
Thus, $s(\lambda)=s(\theta)=1$. In any action $R$ of $F$, the operator $J_R$ is
$\mathrm i$ on the constituents of type $\lambda$ or $\theta$ and $-\mathrm i$ on those of
type $\conj\lambda$ or $\conj\theta$. Replacing
$\epsilon(a)$ by $-1$ changes $s(\lambda)$ and leaves $s(\theta)$ unchanged, and similarly for
$\epsilon(x)$. Here the four choices of class signs give the four possible selections.
\end{example}

\subsection{The trace lattice}
We now pass from actions to their traces and fix the notation used in the rest of the article.

We write $\ZZ_D$ for the real space of class functions with
$f(g^{-1})=\conj{f(g)}$, with inner product
$\ip fh=n^{-1}\sum_g f(g)\conj{h(g)}$, which is real by inversion. In fact, replacing $g$ by
$g^{-1}$ in the sum replaces it by its complex conjugate.
We write $E_D=1$, $I_D=n\one_{\{1\}}$ and $d(f)=f(1)$. Thus, $E_D$ is the principal character,
$I_D$ is the regular character and $d(f)$ is the degree of $f$. Note that
$\ip f{I_D}=d(f)$. We call
complex conjugation \textbf{transpose}, as on these functions
it transposes the matrix $(f(xy^{-1}))_{x,y\in D}$. We say that $f\in\ZZ_D$ is
\textbf{symmetric} if $\conj f=f$ and \textbf{skew} if $\conj f=-f$. Thus, the symmetric
vectors are the real-valued functions in $\ZZ_D$. A \textbf{Fourier mode}
on an abelian group means a linear character.

The trace $\chi_R$ of an action $R$ is its character. As $R$ is unitary, we have
$\chi_R(g^{-1})=\conj{\chi_R(g)}$, that is, $\chi_R\in\ZZ_D$.
Let $\Lambda_D$ be the set of differences of traces $\chi_R$ of complex actions. Thus,
$\Lambda_D$ is the lattice of virtual characters of $D$. For actions $R$ and $S$ on spaces $V$
and $W$, consider the linear map
$$
 T\longmapsto n^{-1}\sum_g S(g)TR(g)^{*}
$$
on the space of all linear maps from $V$ to $W$. It is a projection onto the space
$\operatorname{Hom}_D(R,S)$ of intertwiners. The trace of the map $T\mapsto S(g)TR(g)^*$ is
$\chi_S(g)\conj{\chi_R(g)}$, and the trace of a projection is the dimension of its image.
Taking traces, we obtain that
$$
 \ip{\chi_S}{\chi_R}=\dim_{\C}\operatorname{Hom}_D(R,S). \eqn{hom}
$$
In particular, the inner product is integral on $\Lambda_D$, and two actions without nonzero
intertwiners have orthogonal traces. These two consequences of \eref{hom} are used throughout.

\begin{remark}\label{v2 rem dict}
We collect the dictionary to the usual language. The irreducible characters of $D$ form an
orthonormal basis of $\ZZ_D$ as a real vector space and a $\Z$-basis of $\Lambda_D$. A vector of
norm one in $\Lambda_D$ is $\pm\chi$ for an irreducible character $\chi$. In Section
\ref{sec grid}, such a vector is called a signed unit. A function $f=\sum_\chi a_\chi\chi$ in
$\ZZ_D$ is symmetric if $a_{\conj\chi}=a_\chi$ for all $\chi$, and skew if
$a_{\conj\chi}=-a_\chi$ for all $\chi$.
\end{remark}

\subsection{Two projections}
For $f=\chi_R$, let $f_\pm$ be the traces on the images of
$(I-P_R\mp\mathrm i J_R)/2$. By Lemma \ref{lem parity}, the matrix $\mathrm iJ_R$ is Hermitian,
vanishes on the fixed space and squares to the identity on the moving part. Thus, these two
matrices are the orthogonal projections onto the eigenspaces of $J_R$ for the eigenvalues
$\mathrm i$ and $-\mathrm i$, respectively. Both eigenspaces are invariant under $D$, and so
$f_+$ and $f_-$ are traces of actions. Together with the fixed space, they give
$$
 f=\ip f{E_D}E_D+f_++f_- .
$$
We call the spaces spanned by the traces of the form $f_+$ and of the form $f_-$ the two
\textbf{sign spaces}.

By Lemma \ref{lem parity}, there are no
nonzero intertwiners between spaces of different signs, or between
either of them and a fixed space. In fact, if $T$ maps an $\mathrm i$-eigenspace of $J_R$ to
a $(-\mathrm i)$-eigenspace of $J_S$ and $TJ_R=J_ST$, then $\mathrm iT=-\mathrm iT$ and so
$T=0$. The other cases are similar.
Thus, by \eref{hom} the splitting
$f=\ip f{E_D}E_D+f_++f_-$ is orthogonal even across actions and
extends linearly to the span of traces. Recall that the traces span $\ZZ_D$. Thus, $\ZZ_D$ is
the orthogonal sum of the line through $E_D$ and the two sign spaces, and $f\mapsto f_\pm$ are
the orthogonal projections onto the sign spaces. They preserve $\Lambda_D$. Note that transpose exchanges the
signs: we have $\conj{f_+}=(\conj f)_-$ and $\conj{f_-}=(\conj f)_+$, as the construction
commutes with complex conjugation and conjugation exchanges the eigenvalues $\mathrm i$ and
$-\mathrm i$. Consequently, the operator $J_D$ defined by
$$
 J_D f=\conj{f_+-f_-},\qquad
 (J_D\chi_R)(x)=\conj{\tr(-\mathrm i J_R R(x))} \eqn{orient}
$$
preserves $\Lambda_D$. The second formula holds as $-\mathrm iJ_R$ is $1$, $-1$ and $0$ on the
two eigenspaces and on the fixed space, respectively. We call the orthogonal complement of
$E_D$ in $\ZZ_D$ the moving part of $\ZZ_D$. On the moving part, $J_D$ is orthogonal and squares
to $-I$. In fact, $J_Df$ has components $-\conj{f_-}$ and $\conj{f_+}$ in the two sign spaces.
Hence, $\nm{J_Df}^2=\nm{f_+}^2+\nm{f_-}^2$ and
$J_D^2f=\conj{-\conj{f_-}-\conj{f_+}}=-(f_++f_-)$. We also have $J_DE_D=0$ and
$J_D\conj f=-\conj{J_Df}$ for $f\in\ZZ_D$. Thus, $J_D$ takes skew vectors to symmetric vectors and symmetric vectors to skew vectors.

In terms of irreducible characters, Lemma \ref{v2 lem sign} shows that $f_+$ collects the
constituents of $f$ with $s(\chi)=1$ and $f_-$ those with $s(\chi)=-1$. Hence,
$$
 J_DE_D=0,\qquad J_D\chi=s(\chi)\conj\chi\qquad(\chi\neq E_D\text{ irreducible}).
 \eqn{v2 JDirr}
$$
This is the operator $J$ of the beginning of the section for the selection rule $s(\chi)=1$.

\begin{example}\label{v2 ex frob2}
We continue Example \ref{v2 ex frob} with $\epsilon(x)=\epsilon(a)=1$. By \eref{v2 JDirr},
$$
 J_F\lambda=\conj\lambda,\qquad J_F\conj\lambda=-\lambda,\qquad
 J_F\theta=\conj\theta,\qquad J_F\conj\theta=-\theta,\qquad J_FE_F=0 .
$$
For the skew vector $\sigma=\theta-\conj\theta$, we get $J_F\sigma=\theta+\conj\theta$, and so
$\theta=(\sigma+J_F\sigma)/2$. If we choose $\epsilon(x)=-1$ instead, then
$J_F\sigma=-(\theta+\conj\theta)$ and $(\sigma+J_F\sigma)/2=-\conj\theta$. In both cases,
$\sigma$ and $J_F\sigma$ span the plane of $\theta$ and $\conj\theta$.
\end{example}

\subsection{The parity identity}
For $f\in\Lambda_D$, the symmetric part $f+\conj f$ and the skew part $f-\conj f$ are related
modulo $2$. Precisely, the function $\widehat f=J_D(f-\conj f)$ satisfies
$$
 f+\conj f-2\ip f{E_D}E_D-\widehat f=2(f_-+\conj{f_-}). \eqn{even}
$$
To see this, note that $\conj f=\ip f{E_D}E_D+\conj{f_+}+\conj{f_-}$, where $\conj{f_-}$ lies
in the first sign space and $\conj{f_+}$ in the second. Thus, the components of $f-\conj f$ in
the two sign spaces are $f_+-\conj{f_-}$ and $f_--\conj{f_+}$, and \eref{orient} gives
$$
 \widehat f=\conj{(f_+-\conj{f_-})-(f_--\conj{f_+})}=(f_++\conj{f_+})-(f_-+\conj{f_-}).
$$
Subtracting this from $f+\conj f-2\ip f{E_D}E_D=(f_++\conj{f_+})+(f_-+\conj{f_-})$ gives
\eref{even}.

In coordinates, \eref{even} says that the sum $a_\psi+a_{\conj\psi}$ and the difference
$a_\psi-a_{\conj\psi}$ of two coefficients of $f=\sum_\chi a_\chi\chi$ have the same parity.
The point is that $\widehat f$ is computed from the skew part $f-\conj f$ alone, and the skew part is
what our isometries can transport. For instance, in Example \ref{v2 ex frob2} take
$f=\theta+\conj\lambda$. Then $f_+=\theta$, $f_-=\conj\lambda$ and
$\widehat f=\theta+\conj\theta-\lambda-\conj\lambda$, and the left side of \eref{even} is
$2(\lambda+\conj\lambda)$.

For $a,b\in\Lambda_D$, the halved pairing
$\ip{a+\conj a}{b+\conj b}/2=\ip a{b+\conj b}$ is integral, as
$\ip{\conj a}{\conj b}=\ip ab$ and $\ip{\conj a}b=\ip a{\conj b}$.
Note that $\widehat f$ itself has the form $a+\conj a$ with $a=f_+-f_-$. Thus, by \eref{even} the
vectors $f+\conj f-2\ip f{E_D}E_D$ and $\widehat f$ differ by twice a vector of this form. We use this
directly in Section \ref{sec one}, where it gives the congruences \eref{Imod}. In Corollary
\ref{cor mass}, the two sign spaces contribute equally to an inner product of symmetric vectors.
The resulting congruence gives odd coefficients in Section \ref{sec final}, as the test vectors
there have principal coefficient one.

\subsection{Remarks on the choices}
We fix one choice of class signs for each group to which the construction is applied, and we
write $J_D$ without reference to $\epsilon$.

\begin{remark}\label{v2 rem indep}
The class signs of a subgroup $L$ and of $G$ are chosen independently, and nothing in our
proofs requires them to be compatible. In fact, compatibility cannot be expected. In Example
\ref{v2 ex frob}, the restriction of $\theta$ to $\langle x\rangle$ is
$\lambda_1+\lambda_2+\lambda_4$ in the notation of Example \ref{v2 ex cyclic}. For the second
choice of class signs on $\langle x\rangle$ made there, these three characters do not have the
same sign. Moreover, a nonprincipal linear character of $\langle a\rangle$ induces to
$\lambda+\theta+\conj\theta$ or to $\conj\lambda+\theta+\conj\theta$, which meets both sign
spaces of $F$ for every choice of class signs. Thus, $J$ does not commute with induction or
restriction in general. We apply $J_G$ only to vectors which are already in $\ZZ_G$, such as
the image of a skew difference under the Dade isometry.
\end{remark}

\begin{remark}\label{v2 rem use}
The operator $J_D$ is defined by \eref{orient} without choosing a basis of irreducible
characters. We use it in two places. In Section \ref{sec one}, we apply \eref{even} to
transported differences. In Theorem \ref{thm delete}, we apply $J_G$ to
$\sigma=\tau(\chi-\conj\chi)$ as in Example \ref{v2 ex frob2}. In a permutation action, we
have $(K_R)_{xy}=\sum_{gy=x}\epsilon(g)$, which is the real skew-symmetric matrix
$(\epsilon(xy^{-1}))_{x,y\in D}$ in the regular action, and the maps from a pair orbit to
either point orbit intertwine the corresponding skew matrices. The grid of Section
\ref{sec grid} uses the same mechanism with a different matrix: $(\epsilon(xy^{-1}))$ is
replaced by $(\operatorname{Im}r(xy^{-1}))$ for one skew vector $r\in\Lambda_D$ adapted to a
subgroup $W$, and the projection onto its image plays the role of $-J_R^2=I-P_R$.
\end{remark}

\section{Transport of the integral lattice}\label{sec transport}

We recall induction, restriction and lifting between the lattices $\Lambda_K$ and $\Lambda_D$
for a subgroup $K$ of $D$, and the Dade isometry $\tau$, which transports class functions
supported on a suitable subset $\Delta$ of a subgroup $M$ to class functions of $G$. It
preserves virtual characters, and it is the restriction of an operator $\widetilde\tau$ which
is integral on the whole lattice and whose adjoint is used in Section \ref{sec centre}.

\begin{propositionn}\label{prop funct}
Let $K\leq D$. Then the adjoint maps
$$
 (\ind_K^D f)(g)=\frac1{|K|}\sum_{\substack{x\in D\\g^x\in K}} f(g^x),
 \qquad \res_K^D u=u|_K \eqn{ind}
$$
take traces to traces.
For $N\lhd D$, the lift $\infla_{D/N}^D f(g)=f(gN)$ is an isometry
with the same property.
\end{propositionn}

\begin{proof}[\textbf{Proof.}]
Restriction and lifting act on the matrices themselves: we restrict an action of $D$ to $K$,
and we compose an action of $D/N$ with the natural map from $D$ to $D/N$.
Counting fibers gives isometry, as every coset of $N$ has $|N|$ elements. Interchanging sums
gives adjointness, that is,
$\ip{\ind_K^Df}u_D=\ip f{\res_K^Du}_K$. Here and below, a subscript on the bracket indicates
the ambient group. For a $K$-action $R$, we place a copy of its space at
each coset $xK$. If $gx=yk$ for chosen representatives $x,y$ and $k\in K$, then we use $R(k)$
from the copy at $xK$ to the copy at $yK$. This defines an action of $D$. Only fixed cosets
contribute to the trace of $g$. The coset $xK$ is fixed if $g^x\in K$, and its contribution is
then the trace of $R(g^x)$. Each coset is counted $|K|$ times in \eref{ind}, which gives
\eref{ind}.
\end{proof}

Thus, the usual induction, restriction and inflation of characters (see \cite[Chapter 5]{Isch})
map the lattices of virtual characters into each other.

\begin{lemman}[A cyclic projection]\label{lem cyclic}
Let $L$ and $D_2$ be the respective averages of $f\in\Lambda_D$ and
$|f|^2$ on the generators of a cyclic subgroup. Then
$D_2\geq |L|$ and either $D_2=0$ or $D_2\geq1$.
\end{lemman}

\begin{proof}[\textbf{Proof.}]
Let $x$ be a generator of order $r$. The value $f(x)$ is an integral combination of $r$th
roots of unity, as it is a difference of sums of eigenvalues. The automorphism of the $r$th
cyclotomic field raising these roots to the power $a$ takes $f(x)$ to $f(x^a)$.
Thus, the values $f(x^a)$ with $(a,r)=1$ are the
conjugates of $f(x)$ in the $r$th cyclotomic field, with multiplicity,
by the eigenvalue formula. Their product is an integer, as it is an algebraic integer fixed by
the Galois group. If it is nonzero, then the product of the numbers $|f(x^a)|^2$ is at least
one, and
the arithmetic-geometric mean inequality gives that $D_2\geq1$. By the Cauchy-Schwarz
inequality, we then have
$|L|\leq\sqrt{D_2}\leq D_2$. Otherwise, some conjugate of $f(x)$ vanishes, and so they all
vanish. Then $L=D_2=0$.
\end{proof}

We call the set of generators of a cyclic subgroup a \textbf{generator set}. We use Lemma
\ref{lem cyclic} to bound from below the mass of a virtual character on a union of generator
sets.

\subsection{The Dade isometry}
We give the form of the construction of Dade in \cite{D} needed here.
Later we will also use the adjoint of the inclusion-exclusion
operator on functions outside the domain of the isometry.

Let $G$ be a group of odd order and $M\leq G$. Let $\Delta\subseteq M\setminus\{1\}$ be stable
under inversion and $M$-conjugacy.
Assume that $G$-fusion in $\Delta$ is
$M$-fusion, that is, two elements of $\Delta$ which are conjugate in $G$ are conjugate in $M$.
Assume also that for each $x\in\Delta$ there is a subgroup $R(x)$ of $G$ such that
$$
 C_G(x)=R(x)\rtimes C_M(x),\qquad
 \gcd(|R(x)|,|C_M(y)|)=1 \quad(x,y\in\Delta). \eqn{dadehyp}
$$
We use $\pi$ for the set of primes dividing the various $|C_M(y)|$ with $y\in\Delta$. Then
$R(x)$ is the normal Hall $\pi'$-subgroup of $C_G(x)$. In particular, $R(x)$ is determined by
$x$, and $R(x^g)=R(x)^g$ whenever $x,x^g\in\Delta$.

For $f\in\ZZ_M$ supported on $\Delta$, we set
$\tau f=f(x)$ on $(xR(x))^G$ for each $x\in\Delta$, and zero elsewhere.
We write $\tau_{M,\Delta}$ for this map, or $\tau_\Delta$ when $M$ is clear.
Every element of $xR(x)$ has $\pi$-part $x$, since $x$ is a $\pi$-element
commuting with the $\pi'$-group $R(x)$. To see that $\tau$ is well defined,
suppose that $g$ lies in both $(xR(x))^G$ and
$(yR(y))^G$. The $\pi$-part of $g$ is conjugate to both $x$ and $y$. Then $x$ and $y$ are
conjugate in $M$ by the fusion hypothesis, and $f(x)=f(y)$. Thus, each class of $\Delta$ is
thickened to the set $(xR(x))^G$, and $f$ is copied onto this set.

\begin{propositionn}\label{prop dade}
The map $\tau$ is an isometry commuting with transpose.
The coefficient of $E_G$ in $\tau f$ equals that of $E_M$ in $f$.
Moreover, $\tau$ takes supported vectors of $\Lambda_M$ into $\Lambda_G$.
For a TI-set with normalizer $M$, it agrees with $\ind_M^G$.
\end{propositionn}

\begin{proof}[\textbf{Proof.}]
\textbf{Step 1.} The pairing formula \eref{pair} holds, and it gives all assertions except
integrality. An $M$-class of $x$ gives $|G|/(|C_M(x)||R(x)|)$ possible $\pi$-parts, namely the
$G$-conjugates of $x$,
each with $|R(x)|$ elements over it. A class function $u$ on $G$ has the same sum over each
of these sets of $|R(x)|$ elements. As the $M$-class of $x$ has $|M|/|C_M(x)|$ elements, we
obtain that
$$
 \ip{\tau f}u_G=\frac1{|M|}\sum_{x\in\Delta} f(x)
 \frac1{|R(x)|}\sum_{h\in R(x)}\conj{u(xh)}. \eqn{pair}
$$
Taking $u=E_G$ gives $\ip{\tau f}{E_G}_G=\ip f{E_M}_M$. Taking $u=\tau f'$ gives
$\ip{\tau f}{\tau f'}_G=\ip f{f'}_M$, as $\tau f'$ equals $f'(x)$ on $xR(x)$. These are the two
inner product assertions.
Inversion respects the construction, as $(xR(x))^{-1}=x^{-1}R(x^{-1})$. Thus, $\tau f\in\ZZ_G$
and $\tau$ commutes with transpose. On a TI-set $\Delta$ with normalizer $M$, an element of
$G$ taking some $x\in\Delta$ into $\Delta$ lies in $M$. Hence, we have $C_G(x)\leq M$ and
$R(x)=1$. Then \eref{pair} reads $\ip{\tau f}u_G=\ip f{\res_M^Gu}_M$ for all $u$, which gives
the last assertion by adjointness.

\textbf{Step 2.} The map $\tau$ takes supported vectors of $\Lambda_M$ into $\Lambda_G$.
We include the finite inclusion-exclusion argument
of \cite[(2.10)]{PF}. The idea is to write $\tau$ as an alternating sum of compositions of
restriction, lifting and induction, which preserve the lattices by Proposition
\ref{prop funct}. For nonempty $S\subseteq\Delta$, set
$R_S=\bigcap_{s\in S}R(s)$, $K_S=N_M(S)$ and $M_S=R_S\rtimes K_S$. Here $N_M(S)$ is the set of
$m\in M$ with $S^m=S$.
The product is a subgroup by equivariance and $R_S\cap M=1$. In fact, $K_S$ permutes the groups
$R(s)$ with $s\in S$ and so normalizes $R_S$, and $R(s)\cap M\leq R(s)\cap C_M(s)=1$. With one
$S$ per $M$-orbit, we claim that
$$
 \tau f=\sum_{[S]}(-1)^{|S|+1}
 \ind_{M_S}^G\infla_{M_S/R_S}^{M_S}\res_{K_S}^M f,\qquad
 M_S/R_S\simeq K_S. \eqn{inclusion}
$$
We pair the sum with $u$ and expand the $M$-orbits. By adjointness, the term of $S$ is
$$
 (-1)^{|S|+1}\frac1{|K_S|}\sum_{x\in K_S}f(x)\frac1{|R_S|}\sum_{v\in R_S}\conj{u(xv)} .
$$
The orbit of $S$ has $|M|/|K_S|$ members, all with the same term. Thus, the right side of
\eref{inclusion} paired with $u$ equals
$$
 \frac1{|M|}\sum_{x\in M}f(x)\sum_{S:\,S^x=S}(-1)^{|S|+1}
 \frac1{|R_S|}\sum_{v\in R_S}\conj{u(xv)}, \eqn{v2 expand}
$$
where $S$ runs over the nonempty subsets of $\Delta$ fixed by $x$. In \eref{pair}, this
amounts to replacing the inner average by the alternating sum of
averages over $xR_S$ for $S^x=S$.

Let $x\in\Delta$ and $S^x=S$. Then $x$ normalizes $R_S$. Since $(|x|,|R_S|)=1$, the average
of $\conj u$ over $xR_S$
equals the one over $xC_{R_S}(x)$. In fact, the conjugates of $xC_{R_S}(x)$ by $R_S$ with
distinct $\pi$-parts are disjoint and exhaust $xR_S$ by counting: there are
$|R_S:C_{R_S}(x)|$ of them, each of size $|C_{R_S}(x)|$, and they are contained in $xR_S$.
Now $C_{R_S}(x)=R_{S\cup\{x\}}$ by the normal Hall property, as a $\pi'$-subgroup of $C_G(x)$
lies in $R(x)$. Thus, $S$ and $S\cup\{x\}$ give the same average with opposite signs.
Each $S$ missing $x$ cancels with $S\cup\{x\}$, leaving $\{x\}$. The remaining term is the
average over $xR(x)$, as in \eref{pair}.
This proves \eref{inclusion}, and so Proposition \ref{prop funct} applies.
\end{proof}

We denote the operator on the right of \eref{inclusion}, now on the full
space $\ZZ_M$, by $\widetilde\tau$. It preserves the integral lattice and
commutes with transpose. It agrees with $\tau$ on the vectors supported on $\Delta$. The
expansion \eref{v2 expand} holds for every $f\in\ZZ_M$ and gives the adjoint of
$\widetilde\tau$: the value of $\widetilde\tau^*u$ at $x\in M$ is the alternating sum over the
nonempty $S\subseteq\Delta$ with $S^x=S$ of the averages of $u$ over $xR_S$. In particular,
we get for $b\in M$ centralizing $\Delta$ pointwise that
$$
 (\widetilde\tau^* u)(b)=
 \sum_{\varnothing\neq S\subseteq\Delta}
 \frac{(-1)^{|S|+1}}{|R_S|}\sum_{v\in R_S}u(bv).
 \eqn{localadj}
$$
Note that every such $b$ stabilizes every $S$, including when $b=1$.
We claim the isometry property only on the supported space.

\section{Automorphisms at small rank}\label{sec small}

We bound the prime divisors and derived groups of solvable automorphism
groups of odd order for Corollary \ref{cor tower}. We then describe
the nonabelian Sylow subgroups of rank two in \eref{black},
following \cite[Sections 4--5]{BG}.

Throughout the local analysis we work in the minimal counterexample
$G$ or in solvable groups of odd order. Let $\rank_p(L)$ be the largest
dimension of an elementary abelian $p$-subgroup of $L$ and
$\rank(L)=\max_p \rank_p(L)$. A \textbf{line} is a group of prime order and a \textbf{plane} is
an elementary abelian group of order $p^2$. We use the standard normal
subgroup results for odd $p$-groups (see \cite[Chapter 5, Section 4]{Go}).
A noncyclic $p$-group has a normal plane. In rank at least three
it has a normal elementary abelian subgroup of rank three.
In a $p$-group $R$, we write $\Omega_1(R)$ and $R^{p^i}$ for the
subgroups generated by the elements of order $p$ and by the
$p^i$th powers, respectively.
A maximal abelian normal subgroup of $R$ is self-centralizing.

We say that a $p$-group $R$ is \textbf{narrow} if $\rank(R)\leq2$ or some plane
is maximal elementary abelian in $R$. Assume that $\rank(R)\geq3$.
Then no normal plane $V$ is maximal elementary abelian. To see this, let
$B$ be a normal elementary abelian subgroup of rank three. We have
$[B,V]\leq B\cap V$. If $[B,V]=1$, then $BV$ is elementary abelian.
Otherwise, $B\cap V$ is a line and $|B:C_B(V)|\leq p$ by the
action on $V$. Thus, $VC_B(V)$ has rank at least three.

\begin{lemman}\label{lem narrow}
Let $R$ be a $p$-group with $\rank(R)\geq3$. If a line $X$ of $R$ has $\rank(C_R(X))\leq2$, then $R$ is
narrow. Assume that $R$ is narrow. Then
$Z=\Omega_1(Z(R))$ is a line and $T=C_R(\Omega_1(Z_2(R)))$
has index $p$. Moreover, every such $X$ satisfies
$$
 X\cap T=1,\qquad C_R(X)=X\times C_T(X),\qquad C_T(X)
 \text{ cyclic}.
$$
\end{lemman}

\begin{proof}[\textbf{Proof.}]
Such a line $X$ is noncentral as $\rank(R)\geq3$. Since
$X\times Z\leq C_R(X)$, the rank bound makes $Z$ a line and $XZ$
a maximal elementary abelian plane.

Now let $V$ be any maximal elementary abelian plane. Then $Z\leq V$,
and $Z$ is a line as $V$ is not normal.
Set $W=\Omega_1(Z_2(R))$. It contains a normal plane and has
exponent $p$ by the class two power formula. Since $[W,R]\leq Z$, the group
$W$ normalizes $V$. Also, $C_W(V)\leq V$ by maximality.
Equality would give $V\leq W$ and hence $[V,R]\leq Z$, which would make
$V$ normal. Thus, $C_W(V)=Z$ and $|W:Z|=p$ by the action on $V$.
Similarly, $|R:T|=p$ by the action on $W$. Taking $V=XZ$ gives
$X\nleq T$. Hence, $C_R(X)=X\times C_T(X)$, and $C_T(X)$ is
cyclic as it has rank one.
\end{proof}

\begin{lemman}\label{lem auto}
Let $R$ be a narrow $p$-group and let $A\leq\aut(R)$ be solvable of odd order.
Then $A/O_p(A)$ is an abelian $p'$-group and all primes of
$A$ are at most $p$.
\end{lemman}

\begin{proof}[\textbf{Proof.}]
We may assume that $R\neq1$. By Thompson's theorem (see \cite[Theorem 1.13]{BG}),
there is a nontrivial characteristic subgroup $H$ of exponent
$p$ with $[R,H]\leq Z(H)$ whose pointwise stabilizer in
$\aut(R)$ is a $p$-group.

First assume that $\rank(R)\leq2$. A maximal abelian normal subgroup
of $H$ has order at most $p^2$ and index at most $p$ by
self-centralization. Thus, $|H|\leq p^3$ and $\dim H/\Phi(H)\leq2$,
as equality in the order bound requires $H$ to be nonabelian.
The kernel on this quotient is a $p$-group by the basis theorem
and the choice of $H$.

Let $D\leq\operatorname{GL}_2(p)$ be solvable of odd order.
To see that $D'$ is a $p$-group, assume that $D'\neq1$.
Choose a minimal normal subgroup of $D$ in $D'\leq\operatorname{SL}_2(p)$.
It is elementary abelian. At $p$ it fixes a unique line, so $D$
is triangular. Otherwise, it has two eigenlines over the algebraic
closure, as no nonidentity scalar in $\operatorname{SL}_2(p)$ has
odd order. Both lines are invariant by oddness, giving $D'=1$.
The prime bound follows as the odd primes dividing $p^2-1$ are
smaller than $p$.

Now assume that $\rank(R)\geq3$. Take a maximal elementary abelian plane $XZ$ as
in Lemma \ref{lem narrow}. Note that $Z\leq H$ as $1\neq H\lhd R$.
If $X\leq H$, then $X Z(H)$ is normal in $R$ as $[R,H]\leq Z(H)$.
It is elementary abelian and contains $XZ$. By maximality it
equals $XZ$, which is not normal. Thus, $X\nleq H$. Every element of $C_H(X)$
has order dividing $p$ and centralizes $XZ$. Hence,
$C_H(X)=H\cap XZ=Z$ by maximality.
In the characteristic series $H_0=H$, $H_{i+1}=[R,H_i]$,
each nontrivial term has index $p$ over the next. In fact, the
commutators with a generator of $X$ alone have at least $|H_i|/p$
distinct values, and $H_{i+1}<H_i$ by nilpotence.
Thus, $A$ acts on the factors through a product of groups of order
$p-1$. The kernel is a $p$-group by the automorphism theorem for a
series and the choice of $H$. In both cases, $A'\leq O_p(A)$.
The abelian quotient has trivial $p$-core, and so it is a $p'$-group.
\end{proof}

\begin{corollaryn}\label{cor tower}
Let $L$ be a solvable group of odd order.
\begin{enumerate}[label=(\alph*)]
\item If $\rank_p(L)\leq2$, or if a Sylow $p$-subgroup of $L$ is narrow
and $L$ has $p$-length one, then $L/O_{p',p}(L)$ is an
abelian $p'$-group. In particular, $L$ has $p$-length at most
one, $L'$ has a normal $p$-complement and for $p\mid |L|$
the largest prime of $L/O_{p'}(L)$ is $p$.
\item If $D\lhd L$ has rank at most two, then $L'$ centralizes
all chief factors below $D$. If $\rank(F(L))\leq2$, then
$L'\leq F(L)$ and for each $p$ the primes larger than $p$ give
a characteristic Hall subgroup of $L$.
\end{enumerate}
\end{corollaryn}

\begin{proof}[\textbf{Proof.}]
For part (a), factor out $O_{p'}(L)$. Then $R=O_p(L)$ is
narrow, as it is a Sylow subgroup in the length one case.
Since $C_L(R)\leq R$, the preimage in $L$ of the $p$-core
of the induced automorphism group is $R$. Thus, Lemma \ref{lem auto}
gives both assertions about $L/R$ and the prime bound.

For part (b), take an $L$-chief factor at $p$ below $D$.
Factoring out $O_{p'}(D)$ preserves it up to $L$-isomorphism.
Now $O_p(D)$ is a Sylow subgroup of $D$ by part (a), and so
the factor is a section of $O_p(D)$. By Lemma \ref{lem auto},
the image of $L'$ on this section is a normal $p$-group.
It is trivial as its nonzero fixed space is $L$-invariant.

Now take $D=F(L)$ of rank at most two and set $K_0=L'\cap F(L)$.
Assume that $K_0<L'$ and choose an $L$-chief factor $N/K_0$ with $N\leq L'$.
It is abelian by solvability. Since $N$ centralizes every $L$-chief
factor below $K_0$, an $L$-chief series through $K_0$ and $N$ restricts
to a central series of $N$. Thus, $N\leq F(L)$, contrary to $N>K_0$.
Hence, $L'\leq F(L)$.

For the least prime $s$ of $L$, take the preimage
$K$ of the Hall $s'$-subgroup of $L/F(L)$. Its Sylow $s$-subgroup
lies in $F(L)$ and has rank at most two. Thus, $K/O_{s'}(K)$
is an $s$-group by the prime bound in part (a). Hence, $O_{s'}(K)$
is a Hall subgroup characteristic in $L$. We continue inside it,
as $F(O_{s'}(L))\leq F(L)$.
\end{proof}

\subsection{The nonabelian Sylow case}
Here is the special case of Blackburn's theorem needed below
(see \cite[Theorem 4.16]{BG}). We avoid the metacyclicity test by passing
a bound on elements of order $p$ to quotients. Let $R$ be a nonabelian $p$-group of rank two
and assume that
$R=[R,A]$ for a solvable $p'$-group $A$ of odd order acting
faithfully. Then $p\geq5$ by the proof of Lemma \ref{lem auto}.
We claim that
$$
 R=S C_R(S),\qquad S=\Omega_1(R)\text{ extraspecial of order }p^3
 \text{ and exponent }p,\qquad C_R(S)\text{ cyclic}. \eqn{black}
$$
For this $p\geq5$ and any $p$-group $Y$ of rank at most two,
$\Omega_1(Y)$ has exponent dividing $p$ and order at most $p^3$.
The exponent bound implies the order bound as in Lemma \ref{lem auto}.
In a minimal counterexample to the exponent bound the elements of
order dividing $p$ are not closed under multiplication. Thus,
$Y=\langle x,y\rangle$ with $x^p=y^p=1$ and $(xy)^p\neq1$.
Take a maximal subgroup $D$ containing $x$. Then $y\notin D$ and
$Y=\Omega_1(D)\langle y\rangle$ as $\Omega_1(D)\lhd Y$. By minimality,
$|\Omega_1(D)|\leq p^3$, and so $|Y|\leq p^4$ and its class is at most three.
Triple commutators have exponent dividing $p$ by multilinearity.
Collecting $[x^p,y]$ for generators gives the same bound for
the abelian group $Y'$. By the Hall--Petrescu formula
(see \cite[Appendix A]{DDMS}), in class at most three the correction
factors in $(xy)^p$ are powers of elements of $Y'$ with exponents
$\binom p2$ and $\binom p3$. Both exponents are divisible by $p$
as $p\geq5$. Hence, $(xy)^p=x^py^p$, a contradiction.

Assume that $|S|\leq p^2$. We claim that this bound on $\Omega_1$ passes to
every quotient of $R$. It suffices to factor out a central
line $Z$. An elementary abelian group of order $p^3$ in
$R/Z$ would lift to a group of order $p^4$ of class at most
two, on which the $p$th power map into $Z$ is a homomorphism
with kernel in $S$, which is not possible. Thus, $R/Z$ has rank at most
two. By the preceding paragraph, the preimage $D$ of
$\Omega_1(R/Z)$ has $D^p\leq Z$ and class at most three.
Since $\gamma_3(D)\leq Z$, collecting $[x^p,y]=1$ gives
$[x,y]^p=1$ for $x,y\in D$. As $D'$ is abelian, the same
Hall--Petrescu formula gives $(xy)^p=x^p y^p$. Thus, $|D|\leq p|S|$,
which proves the bound. We iterate through a central series inside
the kernel of any quotient.

Still assuming $|S|\leq p^2$, apply the bound to $R/\Phi(R)$
and $R/R^p$. The first has dimension two as $R$ is noncyclic.
The second has order at most $p^2$, and hence $R'\leq R^p$. Set
$B=R/[R',R](R')^p$. The commutator pairing on
$V=B/B^p$ maps $\bigwedge^2 V$ onto $B'\neq1$,
where nontriviality follows from $[R',R]<R'$ by nilpotence
and the basis theorem applied to $R'$.
Take $i$ largest with $B'\leq B^{p^i}$. The power map
$V\to B^{p^i}/B^{p^{i+1}}$ is an equivariant surjection
by the class two power formula. The image of $B'$ in the target
has order $p$ by the choice of $i$. Thus, $V$ contains its
determinant as a summand by complete reducibility. The other
summand is trivial, contrary to $[R,A]=R$.

Thus, $|S|=p^3$, and $S$ is nonabelian as it has exponent $p$
and rank two. For $C=C_R(S)$, we have $\Omega_1(C)=Z(S)=S'$,
and so $C$ is cyclic.
If $[R,S]\leq S'$, then the action on $S$ is inner by the nondegenerate
commutator pairing, which proves \eref{black}. Otherwise,
$T=[R,S]$ is a plane, as $S'<T<S$. The action on $T$ gives
$R=S C_R(T)$, as $S$ already induces a group of order $p$.
The group $C_R(T)/C$ is elementary abelian. In fact, its elements
fix $T$ pointwise and multiply a chosen generator modulo $T$ by
elements of $T$. Choose an $A$-invariant complement $X/C$ to
$TC/C$ there. Since $\Omega_1(C_R(T))=T$, we get that
$\Omega_1(X)=T\cap X=S'$. Thus, $X$ is cyclic and $R=SX$.

We write $\lambda,\mu,\nu$ for the actions of $A$ on
$S/T,T/S',X/X^p$, respectively. The action on $S'$ is
$\lambda\mu$ by commutation in $S$, and also $\nu$ by cyclicity
of $X$. Commutation of $X$ with $S$ induces a nonzero pairing
$X/X^p\times S/T\to T/S'$, and so $\nu\lambda=\mu$.
Thus, $\lambda^2=1$ and $\lambda=1$ by oddness. This contradicts
$[R,A]=R$ on $R/C_R(T)\simeq S/T$, which proves \eref{black}.

\section{Fixed spaces and length one}\label{sec length}

We bound the $p$-length of $[H,B]$ to apply Corollary \ref{cor tower}
in higher rank. We count endomorphisms when the fixed space is zero
and orbits of weights when it is a line.

All groups here are solvable of odd order. For an abelian group
acting in coprime characteristic, a \textbf{weight} is a simultaneous
eigenvalue homomorphism. We extend scalars to an algebraic closure,
which preserves fixed dimensions, and use complete reducibility in
coprime characteristic and Schur's lemma. For a direct sum of spaces
permuted regularly, summing translates identifies any one space
with the fixed space.

\begin{lemman}\label{lem motion}
Let a group $B$ act coprimely on a $q$-group $Q$ and let
$D\lhd B$. Assume that $D$ moves $Q$ but centralizes every proper $B$-invariant
subgroup. Then $Q$ has exponent $q$ and class at most two,
$Q=[Q,D]$, and $Q/Q'$ is irreducible for $B$, with no
nonzero $D$-fixed vector. If $Q$ is nonabelian, then $Q'=Z(Q)$.
\end{lemman}

\begin{proof}[\textbf{Proof.}]
Thompson's characteristic subgroup (see \cite[Theorem 1.13]{BG}) must be $Q$,
as its pointwise stabilizer in $\aut(Q)$ is a $q$-group.
Thus, $Q$ has exponent $q$ and class at most two, and $\Phi(Q)=Q'$.
By the basis theorem, $D$ acts nontrivially on $Q/Q'$.
It centralizes each proper $B$-submodule by hypothesis.
Thus, $Q/Q'$ is irreducible by complete reducibility.
The $D$-fixed space is $B$-invariant and hence zero.
It follows that $[Q,D]=Q$ by the basis theorem. If $Q$ is
nonabelian, then $D$ centralizes $Z(Q)$, and so $Z(Q)\leq Q'$.
\end{proof}

\begin{lemman}\label{lem zero}
Let $R$ be a group of prime order $r$ acting coprimely on $K$, and assume that
$K\rtimes R$ acts on a vector space $V$ in characteristic
prime to $|K|r$. If $C_V(R)=0$, then $[K,R]$ acts trivially.
\end{lemman}

\begin{proof}[\textbf{Proof.}]
Pass to the image of $K$. If $R$ moves this image, it moves
some $R$-invariant Sylow subgroup, as one such subgroup for each
prime generates the image. Inside it choose a minimal $R$-invariant
subgroup $Q$ moved by $R$. Apply Lemma \ref{lem motion} with $B=D=R$.
If $Q$ is abelian, a nontrivial weight has $r$ translates as
$[Q,R]=Q$. Summing translates of a weight vector gives a nonzero
fixed vector, which is not possible.

Now let $Q$ be nonabelian. Take an irreducible $Q\rtimes R$-submodule
$U$ on which $Z=Q'$ acts nontrivially, hence by scalars as $R$ fixes
$Z$ pointwise. The $Q$-isotypic components form one $R$-orbit.
It cannot be free by the fixed vector argument. Thus, there is one
type $W$. For a generator $x$ of $R$ take an intertwiner $T$ on $W$
implementing $x$. An eigenvector of $f\mapsto x f T^{-1}$ on
$\operatorname{Hom}_Q(W,U)$ has $x$-invariant image, hence maps
$W$ onto $U$. Thus, $U$ is irreducible on restriction to $Q$.

Set $d=\dim U$. In $\operatorname{End}(U)$, conjugation by $Q$
factors through $Q/Z$. Each weight space has dimension at most
one by Schur's lemma, as its elements intertwine $U$ and a
scalar twist. The matrices of representatives of $Q/Z$ occupy
distinct weight spaces. In fact, evaluate the commutator pairing
under the scalar action of $Z$. Its radical is $R$-invariant and
proper as $Z=Q'$ acts nontrivially. Thus, the radical is zero by
irreducibility of $Q/Z$. These matrices now account for all
$|Q/Z|$ possible weights, and so they form a basis and $d^2=|Q/Z|$.

Conjugation by $x$ fixes the scalar line and permutes the other
lines in cycles of length $r$. Each cycle contributes one fixed
dimension. On the other hand, an endomorphism commutes with $x$
if and only if it preserves each eigenspace. Writing $m_0,\ldots,m_{r-1}$
for the eigenvalue multiplicities of $x$ on $U$, starting at $1$, we get that
$$
 \sum_i m_i^2=1+(d^2-1)/r,\qquad
 \sum_{i<j}(m_i-m_j)^2=r-1. \eqn{endvariance}
$$
Here the second equality follows from $\sum_i m_i=d$.
Since $m_0=0$, the number $k$ of positive entries satisfies
$1\leq k\leq r-1$. The pairs with just one positive entry give
$r-1\geq k(r-k)\geq r-1$. Hence, $k=1$ or $r-1$ and each positive
entry is one. This gives $d=1$ or $r-1$, whereas
$d>1$ is odd. This contradiction completes the proof.
\end{proof}

\begin{corollaryn}\label{cor nil}
Let $1\neq A$ act coprimely on $K$ with $C_{F(K)}(A)=1$
and $C_K(a)=C_K(A)$ for every $a\in A^\#$. Then $[K,A]\leq F(K)$. In particular,
if a group of prime order acts freely on $K^\#$, then $K$ is
nilpotent.
\end{corollaryn}

\begin{proof}[\textbf{Proof.}]
Set $L=K/F(K)$ and take a line $R\leq A$. We show that $R$
centralizes $F(L)$. For each prime $q$, lift $O_q(L)$ to an
$R$-invariant Sylow $q$-subgroup $Q$ of its preimage.
On any chief factor of $K\rtimes R$ below $F(K)$ at a prime
$p\neq q$, the group $R$ has zero fixed space by coprime lifting, and so
$[Q,R]$ acts trivially by Lemma \ref{lem zero}. At $p=q$, the
image of $Q$ is a normal $q$-group as $F(K)$ centralizes
the factor, and so it is trivial. Thus, $[Q,R]$ centralizes every
chief factor below $F(K)$. The common centralizer in $K$ is
$F(K)$. Otherwise, a chief factor immediately above $F(K)$ inside
this centralizer would have nilpotent preimage, as in the proof
of Corollary \ref{cor tower}. Thus, $[Q,R]\leq F(K)$.

Hence, $R$ centralizes $F(L)$. Then $[L,R]\leq C_L(F(L))\leq F(L)$,
and so $[L,R]=[L,R,R]=1$ by coprime action. Now
$C_K(A)=C_K(R)$ maps onto $L$ by coprime lifting, as required.
For a free action of prime order, coprimality follows by counting,
and $K=[K,A]$.
\end{proof}

\begin{lemman}\label{lem frobspace}
Let $A\neq1$ act freely on $K^\#$ for a nontrivial nilpotent group
$K$, and let $K\rtimes A$ act coprimely on a nontrivial
nilpotent group $D$ with $C_D(K)=1$ and $C_D(a)=C_D(A)$ for every
$a\in A^\#$. Then $|A|$ is prime. If $C_D(A)$ is cyclic, then
$[D,K']=1$.
\end{lemman}

\begin{proof}[\textbf{Proof.}]
We pass to the Frattini quotient of any nontrivial Sylow factor of
$D$. Both fixed group hypotheses descend by coprime lifting.
Replace $K$ by its image there. This image is nontrivial as
$C_D(K)=1$, and $A$ still acts freely off the identity.
A nontrivial weight of $Z(K)$ occurs by faithfulness.
Its stabilizer in $A$ is trivial as $[Z(K),a]=Z(K)$ for $a\in A^\#$.
On the sum of its translates, the fixed dimension of $1\neq B\leq A$
is $|A:B|$ times the dimension of one weight space. Since
$C_D(B)=C_D(A)$, we get that $B=A$. Thus, $|A|$ is prime.

If $C_D(A)$ is cyclic, the fixed dimension is at most one.
Each nontrivial central weight space is then a $K$-invariant line,
on which $K'$ acts trivially. Hence, $Z(K)\cap K'$ acts trivially
on the whole module and is trivial by faithfulness.
The image is abelian by nilpotence. Applying the basis theorem
on each Sylow factor completes the proof.
\end{proof}

\begin{theoremn}\label{thm length}
Let $B$ act coprimely on $H$ and let $R\leq B$ be of prime order
$r$. Assume that every Sylow subgroup of $C_H(R)$ is cyclic.
Then $[H,B]$ has $p$-length at most one for each prime $p$.
\end{theoremn}

\begin{proof}[\textbf{Proof.}]
This is \cite[Theorem 3.6]{BG}. Fix $p$ and let $H\rtimes B$ be a counterexample with
$|H||B|$ minimal. We have $H=[H,B]$ as $[H,B,B]=[H,B]$.
Every quotient by a nontrivial $B$-invariant normal subgroup
has $p$-length at most one by coprime lifting. Consequently,
$O_{p'}(H)=1$ and $H$ contains a unique minimal normal subgroup
of $H\rtimes B$, as groups of $p$-length at most one are
closed under subgroups and direct products.

Set $V=F(H)=O_p(H)$. The $p'$-core of $H/\Phi(V)$ centralizes
$V/\Phi(V)$. Thus, every $p'$-element in its preimage centralizes
$V$ by the basis theorem, and so this core is trivial as $C_H(V)\leq V$.
If $\Phi(V)\neq1$, minimality makes $V/\Phi(V)$ a Sylow subgroup
of $H/\Phi(V)$, contrary to the choice of $H$. Thus, $V$ is elementary abelian.

Since $O_p(H/V)=1$, the group $F(H/V)$ is a nontrivial $p'$-group.
Take a $B$-invariant complement $K$ to $V$ in its preimage.
Then $H=V N_H(K)$ by the Frattini argument. Thus, the decomposition
$V=C_V(K)\oplus[V,K]$ is invariant under $H\rtimes B$.
As $K$ acts faithfully, $[V,K]\neq0$. Hence, $C_V(K)=0$ by
uniqueness of the minimal normal subgroup. Since $N_V(K)=C_V(K)$,
we have $L=N_H(K)\simeq H/V$, $K=F(L)$ and $L=[L,B]$.
Take a $B$-invariant Sylow $p$-subgroup $P$ of $L$. We have
$P\neq1$ and $C_P(K)=1$. If $R$ centralized $K$, then $K$
would be cyclic by hypothesis. As $\aut(K)$ would be abelian,
$L=[L,B]$ would centralize $K$, contrary to $C_P(K)=1$.
Thus, $[K,R]\neq1$, and Lemma \ref{lem zero} gives $C_V(R)\neq0$.
Since the Sylow $p$-subgroups of $C_H(R)$ are cyclic, we obtain that
$$
 \dim C_V(R)=1,\qquad C_P(R)=1,\qquad P=[P,R].
 \eqn{twofixed}
$$
In fact, $C_V(R)C_P(R)$ is cyclic and the factors meet trivially.
The last equality follows by coprime action.

Let $X\leq K$ be $PR$-invariant such that $(VXP)R$ is proper in
$H\rtimes B$. Then $[VXP,R]$ is of $p$-length at
most one by minimality. Its $p'$-core is characteristic in
$[VXP,R]\lhd VXP$, and so it is normal in $VXP$. Hence, it
centralizes $V$, and so it is trivial. The normal Sylow $p$-subgroup
of $[VXP,R]$ contains $P$ by \eref{twofixed} and is normal in $VXP$.
Modulo $V$ its image centralizes the normal $p'$-subgroup $XV/V$.
Thus, $[X,P]\leq X\cap V=1$, as $P$ normalizes $X$.

Since $[K,P]\neq1$, taking $X=K$ forces $B=R$ and $H=VKP$.
Taking the Sylow factors of $K$ in turn shows that $K$ is a
$q$-group for one prime $q$. Apply Lemma \ref{lem motion}
with $B,D,Q$ there replaced by $PR,P,K$. Thus,
$W=K/K'$ is irreducible for $PR$ with $C_W(P)=0$ and $K$
has exponent $q$.

On $W$, Lemma \ref{lem zero} applied to $P\rtimes R$
gives $C_W(R)\neq0$, as $P=[P,R]$ acts nontrivially.
As $C_K(R)$ is cyclic of exponent $q$, lifting now gives
$C_{K'}(R)=1$. If $K'\neq1$, then it is central in $K$.
On $V$, a nontrivial weight of $K'$ occurs by faithfulness
and has $r$ translates. Its space has dimension one by
\eref{twofixed}, and is preserved by $K$ as $K'\leq Z(K)$.
This is not possible as $K'$ acts trivially on every
$K$-invariant line. Hence, $K=W$ is elementary abelian.

Lastly, choose a nontrivial weight of $K$ on $V$ and let
$\mathcal O$ be its $P$-orbit. We have $|\mathcal O|>1$
as $[K,P]=K$. If the orbit had $r$ distinct $R$-translates, then
the associated weight spaces would contribute at least
$|\mathcal O|$ dimensions to $C_V(R)$. Thus, $\mathcal O$ is
$R$-invariant. Since $|R|=r$ is prime and $r\neq p$, every
$R$-set of $p$-power size has a fixed point. We apply this first to
$\mathcal O$ and then, for two fixed weights, to the coset of
elements of $P$ carrying one to the other. A fixed representative
must be $1$ by \eref{twofixed}, and so exactly one weight is fixed.
Each remaining orbit contributes at least one fixed dimension.
Thus, there is just one such orbit by \eref{twofixed} and
$|\mathcal O|>1$. Now $|\mathcal O|=1+r$ is even, contrary to
the odd order of $P$.
\end{proof}

\section{Transitivity for invariant subgroups}\label{sec trans}

We prove transitivity on maximal $A$-invariant $q$-subgroups
and pass from $A$ to larger nilpotent groups of operators.
We use both results in Section \ref{sec unique}.

Maximal subgroups are taken in $G$. By simplicity they are
self-normalizing and $N_G(X)=M$ for $1<X\lhd M$ with $M$ maximal.
A proper subgroup is \textbf{unique} if it lies in just one maximal
subgroup. Write $O_{p',p}(L)$ for the preimage of $O_p(L/O_{p'}(L))$.

We use Hall conjugacy and coprime action (see \cite[Chapter 3]{Isc}
and \cite[Section 1]{BG}). In particular, each invariant $p$-subgroup
lies in an invariant Sylow $p$-subgroup, and the latter are conjugate
by elements fixed by the operators.

\subsection{Three consequences of coprime action}
We record the reductions used below (see \cite[1.10--1.15 and
6.3--6.7]{BG}). Let $L=KU$ be a solvable group where $K\lhd L$, and let $T\leq U$ with
$(|K|,|T|)=1$. Then
$$
 T\cap L'=T\cap U',\qquad N_L(T)=C_K(T)N_U(T). \eqn{factor}
$$
To see this, note that $L'\leq KU'$ and $(U\cap KU')/U'$ has order dividing
$|K|$. For the second equality, write a normalizing element as
$ku$. Then $T^k\leq U$, and $T^k,T$ are complements in
$(K\cap U)T$. By Hall conjugacy, we can adjust $k$ by an element
of $K\cap U$ to normalize $T$. It then centralizes $T$ as
$K\cap T=1$. If $K$ is a Hall subgroup with complement $U$ and
$K\leq L'$, then we also have
$$
 [K,U]=K,\qquad C_K(U)\leq K'. \eqn{fullcomm}
$$
In fact, $K/[K,U]$ is solvable and perfect, and $U$ has no fixed
points off the identity on $K/K'$ by coprime decomposition.

Let $B$ be a coprime group of operators on a nilpotent group $T$. If $B$
centralizes a subgroup $D$ with $C_T(D)\leq D$, then it centralizes
$T$. To see this, set $C=C_T(B)$. Then $[N_T(C),B]\leq C_T(C)\leq C$,
and so $B$ centralizes $N_T(C)$ by coprimality. Thus, $C=T$.
For an odd $p$-group $T$, it suffices that $B$ fixes all elements
of order $p$ in $C_T(D)$ for an elementary abelian $D$.
Then $D\leq C$ and $C_T(C)\leq C_T(D)$. Hence, $B$ centralizes
$C_T(C)$ by the coprime automorphism theorem on $\Omega_1$.
This follows at once from Thompson's theorem (see \cite[Theorem 1.13]{BG})
applied to $C_T(C)$ when it is nontrivial. Thus, $C_T(C)\leq C$
and the first argument applies. We call both forms the \textbf{centralizer criterion}.

Let $R$ be a $p$-subgroup of a solvable group $L$. Then we have
$$
 O_{p'}(C_L(R))\leq O_{p'}(L). \eqn{gold}
$$
Write $K=O_{p'}(L)$. If $g$ centralizes $R$ modulo $K$,
then $R^g$ and $R$ are Sylow subgroups of $RK$, and so $gk$ normalizes $R$
for some $k\in K$. It centralizes $R$ as $R\cap K=1$.
Hence, centralizers map onto centralizers modulo $K$ and
we may assume that $O_{p'}(L)=1$. Set $T=R O_p(L)$ and
$B=O_{p'}(C_L(R))$. Then $B$ normalizes $T$ and centralizes
$C_T(R)$ as the two subgroups normalize one another.
As $B$ also centralizes $R$, the criterion applied to
$D=R C_T(R)$ gives $[B,T]=1$.
Thus, $B\leq C_L(F(L))\leq F(L)=O_p(L)$, as required.

For $1<A<G$, set $\pi=\pi(A)$ and $K_A=O_{\pi'}(C_G(A))$.
Consider the condition
$$
 A\leq X<G,\quad Y\leq X\text{ an }A\text{-invariant }\pi'
 \text{-subgroup}\quad\Longrightarrow\quad Y\leq O_{\pi'}(X).
 \eqn{balance}
$$
Apply this with $X=A C_G(A)$ when $X<G$. Then every
$\pi'$-element centralizing $A$ lies in $O_{\pi'}(X)$, and hence
in $K_A$. We use the condition only for nilpotent $A$, when
$A C_G(A)\leq N_G(A)<G$. For $q\notin\pi$, we write $\mathcal Q(A,q)$
for the set of maximal $A$-invariant $q$-subgroups under inclusion.

\begin{lemman}\label{lem trans}
Assume that \eref{balance} holds where $A$ is nilpotent. Two members of
$\mathcal Q(A,q)$ are $K_A$-conjugate if some proper overgroup of
$A$ meets both nontrivially. In particular, the action is transitive
if $\rank(Z(A))\geq3$, or if $\rank(Z(A))\geq2$ and $q\mid |C_G(A)|$.
If the action is transitive and $A\leq P$ for a nilpotent
$\pi$-subgroup $P$, then $\mathcal Q(P,q)\subseteq\mathcal Q(A,q)$,
$K_P$ acts transitively there, and for $Q\in\mathcal Q(P,q)$,
$$
 P\cap N_G(P)'\leq N_G(Q)'.
$$
\end{lemman}

\begin{proof}[\textbf{Proof.}]
First suppose that $T=Q_1\cap Q_2\neq1$ and choose a
counterexample with $|T|$ largest. Set $X=N_G(T)$. Both
$N_{Q_i}(T)$ strictly contain $T$ by maximality of the $Q_i$
and the normalizer condition. They lie in $O_{\pi'}(X)$ by
\eref{balance}. Extend them to invariant Sylow subgroups there
and conjugate the first to the second by $k\in K_A\cap O_{\pi'}(X)$.
A member of $\mathcal Q(A,q)$ containing the second Sylow subgroup
meets both $Q_1^k$ and $Q_2$ in more than $|T|$ elements.
Thus, it is $K_A$-conjugate to both, a contradiction.

Now let $X$ be any proper overgroup as in the statement.
Repeat the construction with $X\cap Q_i$ in place of $N_{Q_i}(T)$.
Both new intersections are nontrivial, and so the first case applies.

For a central elementary abelian group of rank three, some plane
fixes a nontrivial element of $Q_1\neq1$ by generation by
hyperplane centralizers. A line in this plane fixes a nontrivial
element of $Q_2$. We use the centralizer of the line as $X$.
In rank two, we use one member containing a Sylow $q$-subgroup of
$C_G(A)$ and compare every other member to it by the same argument.

Lastly, if $\mathcal Q(A,q)=\{1\}$, then $\mathcal Q(P,q)=\{1\}$ and
$N_G(1)=G$. Otherwise, ascend from $A$ to $P$ by normal steps of
prime index. Condition \eref{balance} persists as the prime set is
unchanged. For one step $A\lhd P$, the action of $P/A$ on the
$K_A$-orbit fixes a member by coprimality. Thus, $Q\in\mathcal Q(P,q)$
is nontrivial. Extend it to $R\in\mathcal Q(A,q)$. By \eref{balance},
$N_R(Q)\leq O_{\pi'}(N_G(Q))$ as $N_G(Q)<G$. A $P$-invariant
Sylow $q$-subgroup of this core containing $Q$ equals $Q$ by
maximality. Hence, $N_R(Q)=Q$ and $R=Q$ by the normalizer condition.

If $Q_1^k=Q_2$ for $k\in K_A$ and both are
$P$-invariant, then we conjugate $P^k$ to $P$ inside $N_{K_AP}(Q_2)$
by an element of $K_A\cap N_G(Q_2)$ using Hall conjugacy.
The adjusted conjugator lies in $C_{K_A}(P)=K_P$.
Lastly, $N_G(P)=K_P(N_G(P)\cap N_G(Q))$ by transitivity, and so
\eref{factor} gives the inclusion.
\end{proof}

\subsection{Normal self-centralizing abelian subgroups}
Let $P$ be a Sylow $p$-subgroup of $G$ and let $A\lhd P$ be abelian
with $C_P(A)=A$ and $\rank(A)\geq3$. Such $A$ exist when $\rank(P)\geq3$
by Section \ref{sec small}. We verify \eref{balance} for $A$.
Choose a $P$-invariant plane $B\leq\Omega_1(A)$ containing a central
line of $P$. We consider the lines of $B$ in turn.

First let $Z\leq B$ be central in $P$. Set $L=C_G(Z)$ and let
$Y\leq L$ be an $A$-invariant $p'$-group. We use the Hall-Higman
theorem (see \cite[Theorem 6.1]{BG}). In a solvable group $L$ of
odd order, every abelian normal subgroup of a Sylow $p$-subgroup
lies in $O_{p',p}(L)$. Here $P$ is a Sylow subgroup of $L$.
Thus, modulo $O_{p'}(L)$, $A$ embeds in $O_p(\bar L)$ and
remains self-centralizing in $\bar P$.
Thus, $\bar Y$ centralizes $\bar A$ by normality of $O_p(\bar L)$
and $A$-invariance of $Y$. It centralizes $O_p(\bar L)$ by the
centralizer criterion, as
$C_{O_p(\bar L)}(\bar A)\leq\bar A$. Thus, $\bar Y=1$ by
self-centralization of the Fitting subgroup.

For a noncentral line $U\leq B$, set $L=C_G(U)$. The group
$P_1=C_P(U)$ has index $p$ in $P$ by the action on $B$.
It is normal in a Sylow $p$-subgroup of $L$ containing it,
as its index there is at most $p$.
Hence, $Z\leq Z(P_1)\leq O_{p',p}(L)$ by \cite[Theorem 6.1]{BG}.
For $Y\leq L$ as above, we have $[Y,Z]\leq O_{p'}(L)$.
Also, $C_Y(Z)\leq O_{p'}(C_G(Z))$ by the central case,
and so $C_Y(Z)\leq O_{p'}(C_L(Z))\leq O_{p'}(L)$ by \eref{gold}.
Thus, $Y=[Y,Z]C_Y(Z)\leq O_{p'}(L)$.

Finally, let $A\leq X<G$ and let $Y\leq X$ be an $A$-invariant
$p'$-group. For each line $U\leq B$, the two cases give
$C_Y(U)\leq O_{p'}(C_G(U))$. Intersecting with $C_X(U)$ and
applying \eref{gold} in $X$ gives $C_Y(U)\leq O_{p'}(X)$.
These centralizers generate $Y$, as required.

\section{Uniqueness}\label{sec unique}

We prove uniqueness first in Fitting subgroups of large rank and
then for every proper subgroup of rank at least three. This will
locate the Sylow normalizers needed for fusion.

Bender treated the rank-three case in \cite{B}. We follow
\cite[Sections 8--9]{BG}. We use the $ZJ$-theorem for solvable groups of
odd order as in \cite[Theorem 6.2]{BG}. In particular, if $O_{p'}(L)=1$
and $P$ is a nontrivial Sylow $p$-subgroup of $L$, then
$1<Z(J(P))\lhd L$, where $J(P)$ is generated by the abelian
subgroups of $P$ of largest order.

\subsection{Large Fitting subgroups}
Let $F=F(M)$ for a maximal subgroup $M$ with $\rank_p(F)\geq3$, and set
$\pi=\pi(F)$. We produce a unique subgroup of $F$ centralizing
an elementary abelian group of order $p^3$ in $F$.
First assume that $|\pi|\geq2$. Take a maximal elementary abelian
$p$-subgroup $A_0$ of $F$ of rank at least three and set
$A=C_F(A_0)$. Write $F_q=O_q(F)$, $A_q=O_q(A)$.
For every $q\in\pi$, we have
$$
 Z(F_q)\leq A_q,\qquad C_G(A_q)\leq N_G(Z(F_q))=M .
$$
In particular, $C_G(A)\leq M$. Any $\pi'$-element there
centralizes $F$ by the centralizer criterion, as $C_F(A)\leq A$.
It lies in $F$ and hence is trivial. Thus, $C_G(A)$ is a $\pi$-group.

For $A\leq X<G$ and distinct $q,r\in\pi$, we have
$$
 A_r\leq O_{q'}(C_X(Z(F_q)))\leq O_{q'}(X). \eqn{mixedcore}
$$
In fact, $C_X(Z(F_q))\leq M$, so its intersection with $F_r$
is normal there and contains $A_r$. The second inclusion follows
from \eref{gold}. For an $A$-invariant $\pi'$-subgroup $Y\leq X$,
we have $C_Y(A_r)\leq M$. Thus, $[C_Y(A_r),A]\leq F\cap Y=1$,
and so $C_Y(A_r)=1$. Hence, $Y=[Y,A_r]\leq O_{q'}(X)$.
Intersecting over $q$ proves \eref{balance}.

In the other case, $F$ is a $p$-group. Then $O_{p'}(M)=1$,
and so the $ZJ$-theorem gives $N_G(P)\leq N_G(Z(J(P)))=M$
for $P\in \Syl_p(M)$. Thus, $P$ is a Sylow subgroup of $G$.
Choose $A\lhd P$ as in Section \ref{sec trans}. We have $A\leq F$
by \cite[Theorem 6.1]{BG}. Hence, $Z(F)\leq A$ and $C_G(A)\leq M$.
Again $K_A=1$ by the centralizer criterion, and \eref{balance}
holds by Section \ref{sec trans}.

In both cases, $\rank(Z(A))\geq3$ and $K_A=1$. Thus, for $q\notin\pi$,
$\mathcal Q(A,q)$ has just one member $Q$ by Lemma \ref{lem trans}.
By the same lemma, $Q$ is the only member for $F$, and so $M$
normalizes $Q$. If $Q\neq1$, then $N_G(Q)=M$ and $Q\leq F$,
contrary to $q\notin\pi$. Thus, for any maximal subgroup $L$
containing $A$, we have $\pi(D)\subseteq\pi$ where $D=F(L)$.

Assume that $F$ is a $p$-group and $L\neq M$. Maximize $|M\cap L|_p$
and let $R$ be a Sylow $p$-subgroup of $M\cap L$ containing $A$.
If $R$ is a Sylow subgroup of $M$, then it is one of $G$.
Otherwise, $N_M(R)>R$, and so $N_G(R)\leq M$ by the maximal choice.
Then $N_L(R)\leq M\cap L$. Thus, $R\in \Syl_p(L)$ in either case
by the normalizer condition.
Since $O_{p'}(L)=1$, the $ZJ$-theorem gives $N_G(R)\leq L$.
Thus, $R$ is a Sylow subgroup of $G$ by the normalizer condition.
Now $M=N_G(Z(J(R)))=L$, a contradiction.

Now assume that $|\pi|\geq2$. For $q\in\pi$, \eref{mixedcore} gives
$O_{q'}(A)\leq O_{q'}(L)$. Thus, $D_q=O_q(D)$ centralizes
$O_{q'}(A)$, which contains some $A_r$ with $r\neq q$.
Hence, $D\leq M$. Also, $\pi(D)=\pi$. Otherwise, intersecting
\eref{mixedcore} over $q\in\pi(D)$ gives
$1<O_{\pi(D)'}(A)\leq O_{\pi(D)'}(L)$, whereas the latter group
has trivial Fitting subgroup.

Now $A_p$ centralizes $O_{p'}(D)=F(O_{p'}(L))$, and hence
$O_{p'}(L)$ by the coprime action argument at the end of
Corollary \ref{cor nil}. Thus, $O_{p'}(L)\leq M$. As $D_p\neq1$
and $N_G(D_p)=L$, this gives
$$
 O_{p'}(L)\leq O_{p'}(C_M(D_p))\leq O_{p'}(M)
$$
by \eref{gold}. Conversely, $D_p$ centralizes $O_{p'}(A)=O_{p'}(F)$,
and hence $O_{p'}(M)$ by the same argument. Thus, $O_{p'}(M)\leq L$.
Using $Z(F_p)$ in place of $D_p$ now gives the reverse inclusion.
The common
nontrivial normal subgroup forces $M=L$. This proves uniqueness
of $A$ in both cases.

\subsection{Propagation}
Let $B$ be a noncyclic elementary abelian $p$-subgroup. We claim
that $B$ is unique if a maximal subgroup $M$ over $B$ contains
every $B$-invariant $p'$-subgroup. Take $P\in \Syl_p(M)$ over $B$.
Every $P$-invariant $p'$-subgroup lies in $M$. Modulo $O_{p'}(M)$
its image is normalized by the $p$-core, hence centralizes it and
is trivial. Thus, $N_G(P)$ normalizes $O_{p'}(M)$ and lies in $M$
if this core is nontrivial. Otherwise, use the $ZJ$-theorem.

Suppose that $L\neq M$ is maximal over $B$ with $|M\cap L|_p$
largest. Take $R\in \Syl_p(M\cap L)$ containing $B$ and choose $P$
containing $R$. As before, $R\in \Syl_p(L)$ and $N_G(R)\leq M$.
Now $F(L)\leq RO_{p'}(L)\leq M$ by the hypothesis on $B$.
Thus, $\rank(F(L))\leq2$, as otherwise $F(L)$ would contain a unique
subgroup by the preceding paragraphs. Hence, $L'\leq F(L)$ by
Corollary \ref{cor tower}. It follows that $RO_{p'}(L)\lhd L$,
and so $L=O_{p'}(L)N_L(R)\leq M$, a contradiction.

By coprime generation it suffices that $C_G(b)\leq M$ for all
$b\in B^\#$. Thus, a noncyclic abelian $p$-subgroup centralizing
a unique subgroup is unique, by taking a plane in it. This gives
uniqueness of $A_0$ above when $|\pi|\geq2$, as $C_F(A_0)$ is unique.

Suppose that an abelian $p$-subgroup $A$ of rank at least three is
unique. Put $A$ and any elementary abelian $B$ of rank three at $p$
in a common Sylow subgroup by conjugacy. Take a normal plane $V$
there as in Section \ref{sec small}. Both images on $V$ have order
at most $p$, so $C_A(V)$ and $C_B(V)$ have rank at least two.
Uniqueness passes from $A$ to $C_A(V)$, then to $V$, $C_B(V)$
and $B$. Thus, $\rank_p(F(M))\geq3$ for any maximal subgroup $M$
gives uniqueness of every such $B$ by the construction above.

\begin{theoremn}\label{thm uniq}
A proper subgroup of rank at least three is unique, as is a plane
whose centralizer has rank at least three.
\end{theoremn}

\begin{proof}[\textbf{Proof.}]
A plane centralizing a unique subgroup is unique by propagation.
Thus, it suffices, for each $P\in \Syl_p(G)$ of rank at least three,
to prove uniqueness for one abelian $A\lhd P$ of rank at least
three with $C_P(A)=A$. Assume that this fails.

For every maximal subgroup $M$ over $C_G(A)$, set
$F=F(M)$. Then $\rank_p(F)\leq2$. If $\rank(F)\geq3$, take $q$ with
$\rank_q(F)\geq3$. Otherwise, take the largest prime $q$ of $M$.
In the latter case, $O_q(M)$ is a Sylow subgroup of $M$ by
Corollary \ref{cor tower} and hence of $G$ by normality in $M$.
Thus, $q\neq p$ in both cases, as $\rank(P)\geq3$ and $\rank_p(F)\leq2$.
Every $q$-subgroup containing $O_q(M)$ has normalizer in $M$,
by propagation in the first case and maximality in the second.

For $A\leq R\leq P\cap M$, extend $O_q(M)$ to a member of
$\mathcal Q(R,q)$. By Lemma \ref{lem trans}, $K_R\leq C_G(A)\leq M$
acts transitively on this set. The chosen member $Q$ contains
$O_q(M)$, and so $N_G(Q)\leq M$. Transitivity gives
$N_G(R)=K_R(N_G(R)\cap N_G(Q))\leq M$. Taking $R=A$
first gives $P\leq M$, then $R=P$ gives $N_G(P)\leq M$.
Set $P_0=[P,N_G(P)]$. Then $P_0\neq1$ by Burnside's normal $p$-complement
theorem (see \cite[Theorem 5.13]{Isc}) and simplicity.

We claim that $[P_0,D]=1$ for $D=O_{p'}(F)$. Let $B$ be any
hyperplane of $\Omega_1(A)$. It is noncyclic and cannot be unique
as $A$ is not. By propagation, choose $b\in B^\#$ with
$C_G(b)\nleq M$ and a maximal subgroup $L$ over $C_G(b)$.
Since $C_G(A)\leq L$, the same argument gives $N_G(P)\leq L$.
Now $D\cap L$ is normal in $M\cap L$ and has rank at most two,
as otherwise some elementary abelian subgroup of rank three in
$F$ would be unique by propagation. By Corollary \ref{cor tower},
$P_0\leq(M\cap L)'$ centralizes the chief factors below $D\cap L$,
and hence centralizes $D\cap L$ by coprimality. These intersections
contain $C_D(B)$, which together generate $D$. This proves the claim.

If $\rank(F)\geq3$, then $N_G(P_0)$ contains the unique subgroup
$O_q(M)$ by the claim. Otherwise, $M'\leq F$, and so $DP\lhd M$.
Thus, $M=D N_G(P)$ by the Frattini argument and $P_0\lhd M$
by the claim. In either case, $M$ is the only maximal subgroup
over $N_G(P_0)$. Applying this to $L$ as well gives $M=L$,
a contradiction.
\end{proof}

\section{Normal Hall subgroups and fusion}\label{sec hall}

We use uniqueness to control fusion at a single prime and obtain
two normal Hall subgroups. The length bound gives a third.
Their prime sets $\beta(M)\subseteq\alpha(M)\subseteq\sigma(M)$
will allow us to compare maximal subgroups.

\subsection{Fusion at a single prime}
Fix a maximal subgroup $M$, write $\sigma=\sigma(M)$, $H=H_M$, and set
$\alpha=\alpha(M)=\{p:\rank_p(M)\geq3\}$. For $p\in\sigma$, a Sylow $p$-subgroup
$S$ of $M$ is a Sylow subgroup of $G$ by the normalizer condition.
Only $M$ among its conjugates contains $S$, by Sylow conjugacy in $M$
and $N_G(S)\leq M$. Also, $\alpha\subseteq\sigma$ by Theorem \ref{thm uniq}.

\begin{lemman}\label{lem pfuse}
Let $p\in\sigma$ and $1<X\leq S$. Then $C_G(X)$ acts transitively on
the conjugates of $M$ containing $X$. In particular,
$N_G(X)=N_M(X)C_G(X)$, and $X^g\leq M$ implies that $g\in C_G(X)M$.
\end{lemman}

\begin{proof}[\textbf{Proof.}]
We proceed by downward induction on $|X|$. The case $X=S$ was
just proved. Let $X<S$, set $L=N_G(X)$ and take $P\in \Syl_p(L)$.
Every conjugate of $M$ containing $X$ contains a strictly larger
$p$-subgroup of $L$ by the normalizer condition. This subgroup
lies in some $P^t$ with $t\in L$. Each $P^t$ lies in a conjugate
of $M$ by Sylow conjugacy in $G$. Thus, by induction we need only
compare conjugates containing Sylow subgroups of $L$.
Choose one, say $M_0$, containing $P$. If $\rank(P)\geq3$, then $L\leq M_0$
by uniqueness. Otherwise, $L=O_{p'}(L)N_L(P)$ by Corollary \ref{cor tower}
and the Frattini argument. Here $O_{p'}(L)$ centralizes $X$.
In either case, each $P^t$ lies in a $C_G(X)$-conjugate of $M_0$.
Induction applied to $P^t$ gives transitivity. If $X^g\leq M$,
then $X\leq M^{g^{-1}}$, and so $g\in C_G(X)M$ as $N_G(M)=M$.
Taking $g\in N_G(X)$ gives the normalizer formula.
\end{proof}

\subsection{The two normal Hall subgroups}
As $G$ is perfect, the focal subgroup theorem
(see \cite[Theorem 5.21]{Isc}) and Lemma \ref{lem pfuse} give
$S\leq M'$ for $p\in\sigma$.
Set $D=O_\alpha(M)$. Then $D\leq M'$, and $F(M/D)$ is an
$\alpha'$-group by the choice of $D$. It lifts to an isomorphic
subgroup by Hall's theorem and hence has rank at most two.
Thus, $M'/D$ is nilpotent by Corollary \ref{cor tower}. Its order
is prime to $\alpha$, as a Sylow subgroup at a prime in $\alpha$
would be normal in $M/D$ and enlarge $D$.
Since $M'$ contains the Sylow subgroups at all primes in $\sigma$,
$D$ is Hall for $\alpha$. The Hall $\sigma$-subgroup of $M'/D$ is
normal in $M/D$. We have proved that
$$
 D\leq H\leq M',\quad H\text{ is Hall for }\sigma\text{ in }G,\quad
 M=H\rtimes E,\quad \rank(E)\leq2,\quad E'\text{ nilpotent}.
 \eqn{hall}
$$
If $\sigma$ were empty, then $\rank(M)\leq2$ and the Sylow subgroup for
the largest prime of $M$ would be normal by Corollary \ref{cor tower}, which is not possible.

\subsection{Length and ideal primes}
Let $K$ be an $\alpha'$-subgroup of $M$ with $\rank(C_D(K))\geq2$.
Then $C_M(K)$ is unique. In fact, choose a plane $V$ in $C_D(K)$
and a $K$-invariant Sylow subgroup $S_0$ of $D$ containing $V$.
If $V$ is unique, we are done. Otherwise, writing $|V|=r^2$,
every element of order $r$ in $C_{S_0}(V)$ lies in $V$ by
Theorem \ref{thm uniq}. Thus, $K$ centralizes $S_0$ by the
centralizer criterion, and $\rank(S_0)\geq3$ as $r\in\alpha$.

We now show that every proper subgroup of $G$ has $p$-length
at most one for each $p$. It suffices to consider $M$.
For $p\notin\alpha$ use Corollary \ref{cor tower}.
For $p\in\alpha$, let $K$ complement $D$. Choose a prime $q$
dividing $|K/K'|$, as $1\neq K$ is solvable. Then $q\notin\sigma$
as $H\leq M'$. For $Q\in \Syl_q(K)$ take $g\in N_G(Q)\setminus M$.

For some line $X\leq Z(Q)$, $C_M(X)$ is not unique.
Otherwise, $C_M(X)$ and $C_M(X^g)$ would both be unique for
any such $X$. Then $C_G(X^g)$ would contain the unique subgroups
$C_M(X)^g$ and $C_M(X^g)$, forcing $M^g=M$.
Thus, $C_D(X)$ has cyclic Sylow subgroups by the preceding paragraph.
Apply Theorem \ref{thm length} to the action of $K$ on $D$.
It gives the bound for $D=[D,K]$ by \eref{fullcomm}, and hence
for $M$ as $p\nmid |K|$.

We call $p$ \textbf{ideal} if a Sylow $p$-subgroup of $G$ is not
narrow. Thus, it has rank at least three and every plane extends
to rank three. Set $\beta=\beta(M)=\{p\in\alpha:p\text{ ideal}\}$
and $F_M=O_\beta(M)$. Locally we write $F$ for $F_M$, reserving
$F(M)$ for the Fitting subgroup.
For $p\notin\sigma$, every plane of $M$ at $p$ is maximal elementary
abelian in $G$. Otherwise, it and any Sylow $p$-subgroup of $M$
over it would be unique, putting the Sylow normalizer in $M$.

Thus, for $p\in\pi(M)\setminus\beta$ the Sylow $p$-subgroups
of $M$ are narrow. By the length bound and Corollary \ref{cor tower},
$M'$ has a normal $p$-complement and $p$ is the largest prime of
$M/O_{p'}(M)$.
Intersecting the complements gives
$$
 F\text{ is Hall for }\beta,\qquad M'/F\text{ is nilpotent}.
 \eqn{idealhall}
$$
In fact, the intersection is characteristic in $M'$, has order
divisible only by primes in $\beta$ and contains all $\beta$-subgroups
of $M$. The quotient embeds in a product of $p$-groups.

For an ideal $p$, every noncyclic $p$-subgroup is unique. Also,
$N_G(Y)\leq M$ for $1\neq Y\leq F$. Choose $p$ with $X=O_p(Y)\neq1$
by solvability, and take $S\in \Syl_p(M)$ containing $X$.
If $N_S(X)$ were cyclic, $X$ would be characteristic in it.
Then $N_S(X)$ would be self-normalizing in $S$, forcing $S$ to
be cyclic. Hence, $N_S(X)$ is noncyclic and unique, and so
$N_G(Y)\leq N_G(X)\leq M$.

\subsection{Two comparisons}
If $p,q\in\pi(M)\setminus\beta$ are distinct and $Q\leq M$ is
a $q$-group, then
$$
 Q\leq M'\ \text{or}\ p<q\quad\Longrightarrow\quad
 Q\text{ centralizes some Sylow }p\text{-subgroup of }H .
 \eqn{compare}
$$
Take a Hall $\{p,q\}$-subgroup of $QM'$ containing $Q$.
Its intersection with $M'$ is nilpotent by \eref{idealhall}
and contains a Sylow $p$-subgroup of $H$. This proves \eref{compare}
if $Q\leq M'$. If $p<q$, the Sylow $q$-subgroup is normal as well,
as it is the intersection with $O_{p'}(M)$ by the prime bound.
Thus, the two Sylow subgroups commute. Also, $E'$ centralizes a Hall
$\beta'$-subgroup of $H$, as a Hall $\beta'$-subgroup of $M'$
containing $E'$ is nilpotent.

Let $M,L$ be nonconjugate maximal subgroups and $q\in\sigma(M)\cap\sigma(L)$.
By conjugation we take a common Sylow $q$-subgroup $S$.
Then $N_G(S)\leq M\cap L$, and so $q\notin\alpha(M)$ by uniqueness.
Also, $H$ cannot be nilpotent, as otherwise $S\lhd M$ and $M\leq L$.
By \eref{idealhall}, $FS\lhd M$, and so $M=F\cdot(M\cap L)$
by the Frattini argument. If $p\in\alpha\setminus\beta$,
\eref{compare} would put a subgroup of rank three in
$C_M(S)\leq L$, contrary to uniqueness. Thus,
$$
 M=F\cdot(M\cap L),\qquad D=F\neq1. \eqn{shared}
$$
In particular, $\alpha(M)\cap\sigma(L)=\varnothing$ without
any alignment. The same reasoning gives \eref{shared} whenever
$N_G(S)\leq M\cap L$ for a Sylow subgroup $S$ of $G$ and $M\neq L$.

\subsection{Sylow groups and planes}
For any $S\in \Syl_p(G)$, take a maximal subgroup $M$ over $N_G(S)$.
In $M$, the subgroup $SO_{p'}(M)$ is normal by length one.
Thus, $M=O_{p'}(M)N_M(S)$ and \eref{hall}, \eref{factor} give
$S\leq N_G(S)'$.
It follows that $S=[S,V]$ for a complement $V$ in $N_G(S)$ by \eref{fullcomm}.
If $S$ is nonabelian of rank two, then \eref{black} applied to the image
of $V$ makes it a central
product of an extraspecial group of order $p^3$ and exponent $p$
with a cyclic group. In particular, $S'\leq Z(S)$.

We use the following consequence of transitivity. Let $A$ be a
plane at $p$, maximal elementary abelian in $G$, and let $q\neq p$
divide $|C_G(A)|$. If $Q$ is maximal among $A$-invariant
$q$-subgroups of $G$, then
$$
 S\leq N_G(Q)'\text{ for some }S\in \Syl_p(G)
 \text{ containing }A. \eqn{transplane}
$$
First, we show that \eref{balance} holds for $A$. In any proper $X\geq A$,
modulo $O_{p'}(X)$ a Sylow $p$-subgroup containing $A$ becomes
normal by length one. Every $A$-invariant $p'$-subgroup then
centralizes the image of $A$, which remains maximal elementary
abelian in this Sylow subgroup. By the centralizer criterion, it
centralizes the Sylow subgroup, and hence has trivial image as
the latter is the Fitting subgroup.

By Lemma \ref{lem trans}, the $p'$-core of $C_G(A)$ acts transitively
on the possible $Q$. Start with $S\in \Syl_p(G)$ containing $A$
and take a maximal $S$-invariant $q$-subgroup. By the same lemma,
it is maximal for $A$ and the derived group of its normalizer
contains $S$, as $S\leq N_G(S)'$. Conjugating now gives \eref{transplane}.
If $Q$ is narrow, then $[S,Q]=1$ by Lemma \ref{lem auto}, applied to the
action of $N_G(Q)$ on $Q$.

No plane in $E$ centralizes $H$. Otherwise, take such a plane $A$
at $p$ and a Sylow $q$-subgroup $Q$ of $H$. Then $Q$ is a Sylow
subgroup of $G$ and $N_G(Q)\leq M$. Thus, \eref{transplane} gives
$S\leq M'$. Since $H\leq C_G(A)$ and $A$ is not unique, $\rank(H)\leq2$
and $D=1$. Then $M'$ is nilpotent, and so $S\lhd M$, contrary to
$p\notin\sigma$.

It follows that the normal $\sigma'$-part $Z$ of $F(M)$ is cyclic,
as it centralizes $H$. Since $M'$ centralizes $Z$, every
$\sigma'$-subgroup of $M'$ centralizing $H$ centralizes $F(M)$
and hence lies in $Z$. Thus, if a line $X$ in $E$ acts freely
on $H^\#$ and normalizes an abelian subgroup $V$ of $E$ of order prime to $|X|$, then
$$
 [V,X]\text{ is cyclic and normal in }M. \eqn{freecomm}
$$
In fact, $C_{[V,X]}(X)=1$ by coprime decomposition. Thus, $X$
acts freely on the nonidentity elements of $H[V,X]$, and so this
group is nilpotent by Corollary \ref{cor nil}. Hence, $[V,X]\leq Z$
and the assertion follows by cyclicity.

\section{The planes of the complement}\label{sec planes}

We show that the Sylow subgroups of rank two in $E$ are abelian
and their planes are normal in $E$. To control fusion later, we
determine which maximal subgroups over a plane meet $H$ nontrivially.

We keep $D=D_M=O_{\alpha(M)}(M)$ and $F=F_M$. In $E$, the primes
of rank two form $\tau_2(M)$.
The remaining Sylow subgroups are cyclic by oddness. Their primes
form $\tau_1(M)$ or $\tau_3(M)$ according as they do not or do
divide $|E'|$. We write $E_j$ for Hall subgroups for these sets.
Then $E_1$ is cyclic, $E_3$ is cyclic normal in $E$ and contained
in $E'$, and $C_{E_3}(E)=1$. To see this, note that $E_1$ embeds in $E/E'$.
Let $S$ be a cyclic Sylow $p$-subgroup meeting $E'$ nontrivially.
Then $SO_{p'}(E')\lhd E$ as it contains $E'$ by nilpotence of $E'$.
Modulo $O_{p'}(E')$, $S$ is normal and its complement acts
nontrivially on it, as otherwise $S\cap E'=1$. Thus,
$S=[S,N_E(S)]\leq E'$ by cyclicity and the Frattini argument.
This proves the assertions, including $E_2E_3\lhd E$.

We use repeatedly the following observation. If a maximal subgroup $L$
contains $N_G(X)$ for a nontrivial $p$-subgroup $X$ of $M$, then
$p\in\sigma(L)\cup\tau_2(L)$, as a cyclic Sylow subgroup
containing $X$ normalizes it. If $p\in\sigma(M)$ and $L\neq M$,
then $L$ is not conjugate to $M$, by Lemma \ref{lem pfuse} applied
in $L$ if they are conjugate. The same nonconjugacy follows for
$p\in\tau_1(M)\cup\tau_3(M)$ from the prime assertion.

\subsection{A plane having a line with local normalizer}
Let $A$ be a plane in $P\in \Syl_p(E)$ with
$N_G(X)\leq M$ for some line $X\leq A$. Then $C_G(A)\leq M$.
For $g\notin M$ with $A\leq M^g$, take $A$-invariant Sylow
$q$-subgroups $Q_1,Q_2$ of $H,H^g$, respectively, where $q\in\sigma$.
They are Sylow subgroups of $G$. We claim that $Q_1\cap Q_2=1$
and that no line in $A$ fixes nonidentity elements on both sides.
In fact, \eref{balance} holds for $A$ by the proof of \eref{transplane}.
If the intersection is nontrivial, apply Lemma \ref{lem trans}
with its normalizer. If a line has fixed points on both sides,
use its centralizer. Either case conjugates $Q_1$ to $Q_2$ by
an element of $C_G(A)\leq M$, contrary to the Sylow case of
Lemma \ref{lem pfuse}.

It follows that $H\cap M^g=1$. Otherwise, we could extend a
nontrivial invariant Sylow subgroup of $H\cap H^g$ on both sides.
Take $g\in N_G(P)\setminus M$, which exists as $p\notin\sigma$.
Then $A\leq P\leq M^g$ and $C_G(X^g)\leq M^g$.
Thus, $X^g$ acts freely on $H^\#$ and $H$ is nilpotent by
Corollary \ref{cor nil}.

We show that $P$ is abelian. Assume the contrary and take
$S\in \Syl_p(G)$ containing $P$. Then $Z_0=\Omega_1(Z(S))\leq A$
by maximality of $A$. If $\rank(S)=2$, the central product in
Section \ref{sec hall} gives that $Z_0$ is a line and $C_S(A)$
is abelian. If $\rank(S)\geq3$, $Z_0$ is a line by Lemma \ref{lem narrow}.
For a line $Y\leq A$ different from $Z_0$, $C_S(Y)=C_S(A)$ has
rank two by maximality of $A$. Thus, $C_S(A)$ is again abelian by
the same lemma. Hence, $C_P(A)<P$. Also, $\Omega_1(Z(P))\leq A$
by maximality of $A$. Equality would give $C_P(A)=P$.
Thus, $Z_0=\Omega_1(Z(P))$.
The normalizer of $C_P(A)$ in $P$ normalizes $A=\Omega_1(C_P(A))$,
and so some element acts as a nontrivial transvection on $A$, transitively
on the lines other than $Z_0$. Take $g\in N_G(P)\setminus M$ and
a Sylow factor $Q_1$ of $H$, and set $Q_2=Q_1^g$. The line $Z_0$
is $g$-invariant. Thus, it has no nonidentity fixed point on either
factor, as otherwise it would have one on both. But each $Q_i$
is generated by the centralizers of lines of $A$. The transvection
normalizes both factors as it comes from $P\leq M\cap M^g$.
Hence, every other line has nontrivial fixed points on both,
a contradiction.

Now $A=\Omega_1(P)$. Since $N_G(X)\leq M$ and
$|N_G(P):N_M(P)|\geq3$, the conjugates $X^g$ above supply at least
two distinct lines of $A$ acting freely on $H^\#$.

Take $E$ containing $P$. By Corollary \ref{cor tower}, the primes larger than $p$
give a normal Hall subgroup $K$ of $E$ with $KP\lhd E$.
If $A$ centralizes $K$, then it is the characteristic subgroup of
$KP$ generated by its elements of order $p$, and so $A\lhd E$.
Otherwise, take an $A$-invariant Sylow $q$-subgroup $Q$ of $K$
moved by $A$. If $Q$ is cyclic, then $C_Q(A)=1$ by coprimality.
Otherwise, $Q$ contains a plane maximal elementary abelian in $G$
as $q\notin\sigma$. Thus, any maximal $A$-invariant $q$-subgroup
containing $Q$ is narrow. If $C_Q(A)\neq1$, \eref{transplane} and
Lemma \ref{lem auto} would force $A$ to centralize $Q$.
In either case, $Z(Q)=[Z(Q),A]$ is the product of its commutators
with the two free lines, as they generate $A$. Thus, $Z(Q)\lhd M$
by \eref{freecomm}, contrary to $N_G(Q)\nleq M$. Hence, $A\lhd E$
and $HA\lhd M$.

\subsection{All planes}
Let $A\leq M$ be any plane at $p$. We claim that $C_G(A)\leq M$ and that,
if $p\notin\sigma$ or $D\neq1$, some line of $A$ has its
normalizer in no maximal subgroup other than $M$.
If some $N_G(X)$ lies only in $M$, then $C_G(A)\leq N_G(X)\leq M$.
Thus, assume that for each line $X\leq A$ we can choose a maximal
subgroup $L\neq M$ over $N_G(X)$. Then $\rank(C_M(X))\leq2$ by uniqueness.
If $p\in\sigma$, take $S\in \Syl_p(M)$ containing $A$.
The rank bound gives $\Omega_1(Z(S))\leq A$. Taking $X$ there
gives $\rank(S)\leq2$, and so $p\notin\alpha$.

Set $K=H$ if $p\notin\sigma$ and $K=D$ otherwise. Thus, $K$
is a $p'$-group. For each chosen $L$, either $A\leq H_L$ or
$H_L A\lhd L$ by the preceding argument in $L$. In the latter
case use a complement containing $A$ and the line $X$ with
$N_G(X)\leq L$. As $A$ normalizes $K\cap L$, the image of
$[K\cap L,A]$ modulo $H_L$ is both a $p'$-group and a $p$-group.
Thus, $[K\cap L,A]\leq H_L$. We show that it is trivial.

If $p\in\sigma$, then $D\cap H_L=1$ by nonconjugacy and \eref{shared}.

If $p\notin\sigma$ and $p\notin\sigma(L)$, then $H_L$ is nilpotent.
Thus, $H\cap H_L=1$ by the shared-prime argument for nonconjugates
and by the plane intersection above for conjugates.

Lastly, let $p\notin\sigma$ and $p\in\sigma(L)$. The image of $A$
in $L/D_L$ lies in the normal Sylow $p$-subgroup of $L'/D_L$.
Thus, $[H\cap L,A]\leq D_L\cap H=1$ by the same coprimality
argument, nonconjugacy and \eref{shared}.

Hence, $A$ centralizes each $C_K(X)\leq K\cap L$. These centralizers
generate $K$. For $K=H$ with $p\notin\sigma$, this contradicts
Section \ref{sec hall}. Otherwise, $D=1$ by the rank bound, and
$H$ is nilpotent by \eref{idealhall}. Then $S\lhd M$ and
$C_G(A)\leq N_G(\Omega_1(Z(S)))=M$, which proves the claim.

Consequently, the preceding analysis applies at every
$r\in\tau_2(M)$. With $A_r=\Omega_1(P)$ for a Sylow $r$-subgroup
$P$ of $E$, we have $A_r\lhd E$ and $N_G(A_r)\nleq M$ as
$N_G(P)\nleq M$. Also, $C_H(A_r)=1$ by the free lines, and so
$N_M(A_r)=E$. No other maximal subgroup containing $A_r$ meets
$H$ nontrivially. For conjugates this was proved above.
For a nonconjugate $L$ over $A_r$, nilpotence of $H$ excludes
any overlap of $\sigma$-sets by \eref{shared} and its proof.
Since $A_r\leq H_L$ or
$A_r H_L\lhd L$, we get that $[H\cap L,A_r]\leq H\cap H_L=1$ and
$H\cap L=1$ as $C_H(A_r)=1$. Thus, if a line $X\leq A_r$ fixes
a nonidentity element of $H$, only $M$ is maximal over $C_G(X)$.

Also, let $Y\leq M$ be a noncyclic $p$-subgroup with $p\in\sigma$.
A plane in $Y$ gives $C_G(Y)\leq M$, and hence $N_G(Y)\leq M$
by Lemma \ref{lem pfuse}.

\subsection{Shared subgroups}
A nonabelian $p$-subgroup cannot lie in two distinct maximal subgroups
$M,L$. Otherwise, enlarge it to a Sylow subgroup $S$ of $M\cap L$.
Then $p\in\sigma(M)\cap\sigma(L)$ by the abelian result above,
and $N_G(S)\leq M\cap L$. Thus, $S$ is a Sylow subgroup of $G$ by the
normalizer condition, and $M,L$ are nonconjugate.
By \eref{shared}, $M=D\cdot(M\cap L)$ with $D\neq1$.
Uniqueness forces $S$ to have rank two. Take its extraspecial
subgroup $Q$ of order $p^3$ as in \eref{black} and set $Z=Q'$.
The plane $Q/Z$ acts coprimely on $C_D(Z)$, as $p\notin\alpha$.
Thus, $C_D(Z)=\langle C_D(V):Z<V<Q\rangle\leq L$ by the plane
centralizer result in $L$. Now $N_M(Z)\leq L$ by \eref{factor}.
In particular, if $N_G(Z)\leq M$, then $N_G(Z)\leq L$ as well.

Take any plane $V\leq Q$. Since $D\neq1$, the claim above gives
a line in $V$ whose normalizer lies only in $M$. It cannot be $Z$.
Interchanging $M,L$ gives another line different from $Z$ whose
normalizer lies only in $L$. But $Q$ conjugates any two such
noncentral lines of $V$, a contradiction.

Let $X\leq H$ be of prime order $p$ where $p$ is ideal or $X\leq H'$.
Then only $M$ is maximal over $C_G(X)$. Take $X\leq S\in \Syl_p(H)$.
We may assume that $\rank(C_S(X))\leq2$ by uniqueness.
Then $p$ is nonideal by Lemma \ref{lem narrow}, and so $X\leq H'$.
Since $H$ has a normal $p$-complement by \eref{idealhall},
$X\leq S'$. If $\rank(S)\geq3$, then $S'\leq T$ for the subgroup
of index $p$ in Lemma \ref{lem narrow}, contrary to $X\cap T=1$.
Thus, $X\leq Z(S)$ by \eref{black}, and the nonabelian subgroup
$S$ is unique as just proved.

\section{Excluding the case of Type I alone}\label{sec one}

We prove that some maximal subgroup is of Type P.
Our fusion lemma, also used in Section \ref{sec partners}, gives
a partition of $G^\#$ if all maximal subgroups are of Type I.
Two projections then give incompatible bounds on the sizes of the parts.

\subsection{Rank two}
Recall from Section \ref{sec planes} that for $r\in\tau_2(M)$
the unique plane $A_r$ at $r$ in $E$ is normal there and
$$
 C_{H_M}(A_r)=1,\quad N_G(A_r)\nleq M,\quad
 H_M\cap L=1\ \text{if }A_r\leq L\neq M\text{ with }L\text{ maximal}.
 \eqn{rankfacts}
$$
If a line $X$ of $A_r$ fixes a nonidentity element of $H_M$, then
$M$ is the unique maximal subgroup containing $C_G(X)$,
and so $N_G(X)\leq M$.

\begin{lemman}\label{lem escape}
Assume that the $\sigma$-sets of nonconjugate maximal subgroups
are disjoint. Then for any maximal subgroup $L$, fusion in $H_L^\#$ is controlled
by $L$. If $x\in H_L^\#$, $X\leq\langle x\rangle$ has prime
order, and $N_G(X)\leq D$ for a maximal subgroup $D\neq L$, then
$$
 |X|\in\tau_2(D),\qquad D=H_D\rtimes(D\cap L),\qquad
 C_G(x)=C_{H_D}(x)\rtimes C_L(x). \eqn{escape}
$$
\end{lemman}

\begin{proof}[\textbf{Proof.}]
Fix $x\in H_L^\#$ and a prime order subgroup $X\leq\langle x\rangle$.
First assume that such a $D$ exists. Then $D$ is not conjugate to
$L$ by Section \ref{sec planes}. Thus, $r=|X|\in\tau_2(D)$ by
disjointness of the $\sigma$-sets. Take $S\in \Syl_r(D\cap L)$
containing $X$. If $S$ were cyclic, then $N_G(S)\leq N_G(X)\leq D$.
By the normalizer condition, $S$ would be a Sylow subgroup of $L$
and hence of $G$. This gives $r\in\sigma(D)$, a contradiction.

Thus, $S$ is noncyclic. Choose a complement $E$ to $H_D$ in $D$
containing $S$. Its unique plane $A_r$ at $r$ lies in $S$, and
hence in $H_L$. Thus, $E\leq N_G(A_r)\leq L$ by Section \ref{sec planes},
and $D\cap L=E$ by \eref{rankfacts}. Since $C_G(x)\leq D$,
we have $x\in E$. Taking centralizers in $D=H_D\rtimes E$ gives
the formula for $x$, and similarly for $X$.

By Lemma \ref{lem pfuse} applied to $X$, every conjugate of $L$
containing $x$ is $L^h$ with $h\in C_{H_D}(X)$, as
$C_G(X)=C_L(X)C_{H_D}(X)$. Then $x,x^{h^{-1}}\in E$ have the same
image modulo $H_D$, and so $h$ centralizes $x$.

If no such $D$ exists, then $C_G(X)\leq L$. Thus, only $L$ among
its conjugates contains $X$ by Lemma \ref{lem pfuse}. In both cases,
$C_G(x)$ is transitive on the conjugates of $L$ containing $x$.
This proves fusion control as $N_G(L)=L$.
\end{proof}

For $M$ of Type I, $H_M$ is nilpotent by Section \ref{sec planes}
if $\tau_2(M)\neq\varnothing$. Otherwise, $E$ acts freely on
$H_M^\#$ by the definition of $\kappa$, so Corollary \ref{cor nil}
applies. Thus, $M=N_G(P)$ for each Sylow factor $P\neq1$ of $H_M$
as $P$ is characteristic there.

Assume for the rest of this section that all maximal subgroups
are of Type I. The sets $\sigma(M)$ for class representatives
partition $\pi(G)$, as each Sylow normalizer lies in a maximal
subgroup and the equality above gives uniqueness up to conjugacy.

\subsection{Intersections}
Take $r\in\tau_2(M)$ and a maximal subgroup $L$ containing $N_G(A_r)$.
Then $E\leq L$, $M\cap L=E$ by \eref{rankfacts}, and
$$
 \tau_2(M)\subseteq\sigma(L),\qquad
 s<r\quad(s\in\tau_2(L)). \eqn{descent}
$$
In fact, if $r\notin\sigma(L)$, then $r\in\tau_2(L)$.
Choose a complement in $L$ containing $A_r$ by Hall's theorem.
Then \eref{rankfacts} in $L$ gives $N_G(A_r)\nleq L$, a contradiction.
For $t\neq r$ in $\tau_2(M)$, the normal subgroups $A_t,A_r$ of
$E$ commute. As $A_r\leq H_L$, \eref{rankfacts} excludes
$t\in\tau_2(L)$. This proves the inclusion.

Both $r,s$ are nonideal by Section \ref{sec hall}.
If $r<s$, then \eref{compare} in $L$ makes a Sylow $s$-subgroup centralize
a Sylow $r$-subgroup of $H_L$, which is again not possible by \eref{rankfacts}
applied to the elementary abelian subgroup of order $s^2$.
The same comparison holds whenever $r$ is a nonideal prime in
$\sigma(L)$ and $s\in\tau_2(L)$.

Conversely, if $X$ has prime order $r$ in $H_L$ and
$N_G(X)\leq M\neq L$, then the proof of Lemma \ref{lem escape}
with $D=M$ gives $A_r\leq H_L$ and $N_G(A_r)\leq L$. In particular,
$$
 M\cap L=E,\qquad \sigma(M)\cap\tau_2(L)=\varnothing . \eqn{nocycle}
$$
In fact, a prime $s$ in this intersection would give $s<r$
in $L$ and $r<s$ in $M$ by the last comparison in \eref{descent}.

\subsection{Fusion and transport}
For $x\in H_L^\#$, set $R_L(x)=1$ if $C_G(x)\leq L$ and
$R_L(x)=C_{H_M}(x)$ otherwise, with $M$ as in \eref{nocycle}
for a prime order subgroup of $\langle x\rangle$.
Every prime of $C_L(y)$ for $y\in H_L^\#$ lies in
$\sigma(L)\cup\tau_2(L)$ by the Type I condition. Thus,
\eref{escape} and \eref{nocycle} give \eref{dadehyp}.

We claim that the sets $\mathcal A_L=\bigcup_{x\in H_L^\#}(xR_L(x))^G$
partition $G^\#$ for representatives $L$. Only products $xz$
with $1\neq z\in R_L(x)$ could belong to two parts, corresponding
to $\sigma(L)$ and $\sigma(M)$. The primes of $x$ lie in $\tau_2(M)$
as $x$ fixes $z$. The reverse assignment would put the primes
of $z$ in $\tau_2(L)$, contrary to \eref{nocycle}.

For coverage, first take $g\in L$ with nontrivial $\sigma(L)$-part
$y$. Its remaining part $z$ centralizes $y$. If $z\neq1$, conjugate
it into a complement in $L$. Its primes lie in $\tau_2(L)$.
By \eref{descent} with $L$ as source, some maximal subgroup $N$
contains this complement with $z\in H_N$. A prime order subgroup
of $\langle z\rangle$ fixes $y$, and so its normalizer lies in $L$
by Section \ref{sec planes}. Thus, $y\in R_N(z)$ by \eref{escape}.

For arbitrary $g\neq1$, take a line $X\leq\langle g\rangle$ and
$L$ with $X\leq H_L$. We may assume $g\notin L$. Take $M$ over $N_G(X)$.
The preceding case applies in $M$ unless $g$ is a $\sigma(M)'$-element.
Then conjugate $g$ into $M\cap L$ by Hall's theorem in $M$ and apply
that case in $L$ as $|X|\in\sigma(L)$.

\begin{lemman}\label{lem minorbit}
Let $m$ be the minimum of $|M:H_M|$ over all maximal subgroups $M$ of $G$.
Let $M=H_M\rtimes E$ be any maximal subgroup. If $|E|=m$, then $E$ acts
freely on $H_M^\#$. In all cases, each nonprincipal $E$-orbit on the dual
of the Frattini quotient of any nontrivial Sylow factor of $H_M$ has
length at least $m$, with strict inequality if $|E|>m$.
\end{lemman}

\begin{proof}[\textbf{Proof.}]
A complement with empty $\tau_2$ acts freely, also on the nonprincipal
modes by coprime lifting and duality. For $r\in\tau_2(M)$, $A_r$
has zero fixed space on the indicated Frattini quotient by
\eref{rankfacts} and coprime lifting. The same holds on its dual
by averaging. Thus, each nonprincipal orbit under $A_r$ has length
at least $r$. It suffices to show that $m<r$ for the least prime
in any $\tau_2(M)$, if there is one.

Take $M,A_r,L$ as in \eref{descent} for the least $r$. Then
$\tau_2(L)$ is empty, and so a complement $F$ in $L$ acts freely.
By coprime generation, some line $X\leq A_r$ satisfies
$C_{H_M}(X)\neq1$. Hence, $N_G(X)\leq M$ by Section \ref{sec planes}.
For the Sylow $r$-subgroup $P$ of $H_L$, we have
$$
 1<\Omega_1(Z(P))\leq C_P(X)\leq H_L\cap M\leq E.
$$
Thus, $\Omega_1(Z(P))\leq A_r$. If it is a line, then $|F|$
divides $r-1$ by freeness, giving $m\leq|F|<r$. We may therefore
assume that $\Omega_1(Z(P))=A_r$, so that $F$ normalizes $A_r$.

Suppose that a prime order element $b\in F$ stabilizes $X$.
Then $b\in L\cap M=E$ and $b$ acts freely on $A_r^\#$.
If $C_{H_M}(b)=1$, then $b$ acts freely off the identity on
$H_M\rtimes A_r$, as it normalizes both factors. By Corollary
\ref{cor nil} this group would be nilpotent, so its factors of
coprime orders would commute, contrary to $C_{H_M}(A_r)=1$.
Thus, $C_{H_M}(b)\neq1$. Since $M$ is of Type I, we get
$|b|\in\tau_2(M)\subseteq\sigma(L)$ by \eref{descent}, contrary to $b\in F$.
Hence, the orbit of $X$ has length $|F|\leq r+1$. As $|F|$ is odd
and $r\nmid |F|$, we have $m\leq |F|<r$.
\end{proof}

\begin{propositionn}\label{prop typeP}
Some maximal subgroup of $G$ is of Type P.
\end{propositionn}

\begin{proof}[\textbf{Proof.}]
Assume as above that all maximal subgroups are of Type I.
For representatives $M_j=H_j\rtimes U_j$, set $H_j=H_{M_j}$,
$n_j=|H_j|$, $m_j=|U_j|$, $c_j=(n_j-1)/(m_j n_j)$ and $N=|G|$.
Applying \eref{pair} to the indicators of the partition gives
$$
 1=N^{-1}+\sum_j c_j. \eqn{partitionI}
$$
Choose $i$ with $m_i=m$ minimal. Then $m\geq3$ as $H_i\leq M_i'<M_i$.

\textbf{Step 1.} For each $j$, choose a Sylow factor
$P_j\neq1$ of $H_j$ and set $q_j=|P_j/\Phi(P_j)|$.
Lift the nonprincipal modes to $H_j$. Choose two $U_j$-orbits of
transpose pairs if possible, otherwise one. Label the chosen orbits
in block $j$ by a set $I_j$, with the sets $I_j$ pairwise disjoint.
For $v\in I_j$, write $j(v)=j$, choose a mode $\lambda_v$ from
the orbit labelled by $v$ and put $s_v=|(U_j)_{\lambda_v}|$. Set
$$
 l_j=\sum_{v\in I_j}m_j/s_v,\qquad a_j=1+2l_j. \eqn{Iorbits}
$$
No group element interchanges a mode and its inverse. Each summand
is odd and at least $m$ by Lemma \ref{lem minorbit}. Thus, $l_j\geq m$,
with $a_j=q_j$ if $|I_j|=1$. In block $i$, all $s_v=1$.

For $v\in I_j$, set $g_v=\tau_{M_j,H_j^\#}\ind_{H_j}^{M_j}(E_{H_j}-\lambda_v)$,
$S_v=g_v+\conj{g_v}$ and $F_v=J_G(g_v-\conj{g_v})$.
The induced difference is supported on $H_j^\#$ and has principal
coefficient one. Restricting an induced mode gives its orbit sum
with multiplicity $s_v$. Each $g_v-\conj{g_v}$ lies in the moving part,
where $J_G$ is orthogonal with $J_G^2=-I$ by Section \ref{sec p}.
With $(X,Y)=\ip XY/2$, adjointness and disjoint supports now give
$$
 (F_v,F_w)=s_v\delta_{vw},\qquad
 (S_v,S_w)=s_v\delta_{vw}+2m_{j(v)}\one_{j(v)=j(w)}. \eqn{Igram}
$$
By \eref{even}, $S_v-2E_G-F_v=2(a+\conj a)$ with $a\in\Lambda_G$.
Also, $F_v=b+\conj b$ with $b\in\Lambda_G$ by \eref{orient}.
For $x_{vw}=(S_v,F_w)$, integrality of the halved pairing gives
$$
 x_{vw}\equiv\delta_{vw}\pmod2,\qquad
 x_{vw}+x_{wv}\equiv2\pmod4\quad\text{across blocks}. \eqn{Imod}
$$
For the first congruence use \eref{Igram} and oddness of $s_v$.
Across blocks, expanding $(S_v-2E_G-F_v,S_w-2E_G-F_w)$ gives
$-2-x_{vw}-x_{wv}$, which is divisible by four.

Fix $u\in I_i$. For $v$ in block $j(v)\neq i$, exactly one of
$x_{uv},x_{vu}$ is two modulo four. Put $v$ in $\mathcal O$ in
the first case and in $\mathcal I$ in the second. We claim that
$$
 \sum_{v\in\mathcal O}\frac2{s_v}\leq m-1,\qquad
 \sum_{v\in\mathcal I}\frac2{s_va_{j(v)}}\leq\frac m{a_i}.
 \eqn{Icost}
$$
To see this, note that $S_u-2E_G$ has squared norm $2m-1$ in this metric.
Its projection onto the span of the $F_v$ has squared norm at
least $1+4\sum_{\mathcal O}1/s_v$, as $x_{uu}$ is odd. This
gives the first bound.

For the second, project the unit $F_u$ onto each of the mutually
orthogonal spans of $\{S_v:v\in I_j\}$.
Let $y=(x_{vu})_{v\in I_j}$. The squared norm of the projection is
$y^{\mathsf T}G_j^{-1}y$, where
$G_j=\diag(s_v)+2m_j\one\one^{\mathsf T}\preceq a_j\diag(s_v)$
by the Cauchy-Schwarz inequality. Thus, for $j\neq i$ the squared norm is at least
$\sum_{v\in I_j}x_{vu}^2/(s_va_j)$. For $j=i$, the lower bound is $1-2m/a_i$.
For a singleton this is $1/a_i$, as $y_u=x_{uu}$ is odd.
If $I_i=\{u,w\}$, then $y_u$ and $y_w$ have opposite parity by \eref{Imod}.
The squared norm is $(y_u-y_w)^2/2+(y_u+y_w)^2/(2a_i)\geq1-2m/a_i$.
Thus, at most $2m/a_i$
remains for the other blocks, proving \eref{Icost}.

\textbf{Step 2.} To compare with the partition, give $v\in I_j$
the share $c_j(m_j/s_v)/l_j<1/(s_v l_j)$.
The ratios of this upper bound to the two weights in \eref{Icost} are
$1/(2l_j)$ and $1+1/(2l_j)$, respectively.
Also, $N^{-1}+c_i\leq1/m$ as $N\geq mn_i$.
If $l_{j(v)}\geq k$ on $\mathcal O$ and $l_{j(v)}\geq r$ on
$\mathcal I$, then \eref{partitionI} and \eref{Icost} give
$$
 1\leq\frac1m+\frac{m-1}{2k}
    +\left(1+\frac1{2r}\right)\frac m{a_i}. \eqn{Icount}
$$
If $|I_i|=2$, take $k=r=m$ and $a_i=4m+1$. The right side is at
most $2/3+7/24<1$. Thus, every minimum has $q_i=2m+1$ by
\eref{Iorbits}. There is only one such block as the $q_j$ are
pairwise coprime by the prime partition.

For $j\neq i$, we have $l_j\geq m+2$ by Lemma \ref{lem minorbit}
and oddness of the orbit lengths. Only a singleton with $q_j=2m+5$
can have $l_j<m+4$, and again there is at most one. Hence, we may
take $k,r$ to be $m+2,m+4$ in some order. The larger bound has
$k=m+2$ as $m-1>m/a_i$. Even this falls short of one by
$$
 \frac{2m^3+5m^2-24m-16}{2m(m+2)(m+4)(2m+1)}>0\qquad(m\geq3).
$$
This contradicts \eref{Icount}, and the proof is complete.
\end{proof}

\section{Prime action and the prime partition}\label{sec prime}

We now drop the Type I assumption. Comparing two Sylow normalizers,
we show that the $\sigma$-sets partition $\pi(G)$ up to conjugacy.
We then determine the action of a Hall $\kappa(M)$-subgroup needed
for the pairing, following \cite[Sections 12--14]{BG}.

\subsection{A normalizer comparison}
Let $Y$ be a nontrivial $q$-subgroup of $H=H_M$ and let
$L\neq M$ be maximal over $N_G(Y)$. Take a Sylow $q$-subgroup $S$ of
$M\cap L$ containing $Y$. If $S$ is noncyclic, then $N_G(S)\leq M$
by Section \ref{sec planes}. If $S$ is cyclic, then $N_G(S)\leq N_G(Y)\leq L$.
Thus, $S$ is a Sylow subgroup of $M$ by the normalizer condition,
and again $N_G(S)\leq M$ as $q\in\sigma(M)$. In either case,
$N_L(S)\leq M\cap L$, and so $S$ is a Sylow subgroup of $L$.

First assume that $q\in\sigma(L)$. Then \eref{shared} holds on both sides.
In particular, $\tau_1(L)\setminus\alpha(M)\subseteq\tau_1(M)$.
In fact, at such a prime, a Sylow subgroup of $L$ can be chosen
in $M\cap L$ as $L=F_L\cdot(M\cap L)$. It is cyclic and disjoint
from $L'$. It remains a Sylow subgroup in $M$ by
$M=F_M\cdot(M\cap L)$, and is disjoint from $M'$ by \eref{factor}.

Now assume that $q\notin\sigma(L)$. Then $q\in\tau_2(L)$, as
$L$ contains $N_G(Y)$. Take a complement to $H_L$ containing $S$.
It normalizes the plane of $S$, whose normalizer lies in $M$ by
Section \ref{sec planes}. Also, $H_L\cap M=1$ by \eref{rankfacts}.
Thus, $M\cap L$ is this complement.

We claim that every $p\in\pi(M)\cap\sigma(L)$ is ideal.
Suppose otherwise. Then $p\notin\sigma(M)$ as $H_L$ is nilpotent.
The centralizer of the plane of $S$ lies in $M\cap L$ and is
a $p'$-group. Also, $q$ is nonideal. If $p<q$, \eref{compare}
in $L$ gives a Sylow $p$-subgroup centralized by $S$. If $p>q$,
\eref{compare} in $M$ makes a Sylow $p$-subgroup centralize a
Sylow $q$-subgroup containing a conjugate of the plane.
Both are impossible.

Thus, $L=(M\cap L)K$ with $K=F_L$ or $H_L$, respectively.
In either case, $K$ has order prime to $\sigma(M)$ and to every
nonideal $p\in\pi(E)$.

It follows that any $\sigma(M)$-subgroup of $G$ is conjugate into
$H$. In fact, $\sigma(M)\neq\pi(G)$ as $H<G$ is Hall.
Thus, a nontrivial $\sigma(M)$-subgroup is solvable. Conjugate
a nontrivial characteristic primary subgroup $Y$ of it into $H$.
If $N_G(Y)\leq M$, we are done. Otherwise, take $L$ as above.
By Hall conjugacy in $L$, our subgroup is conjugate into $M\cap L$
as $|K|$ is prime to $\sigma(M)$. Thus, it is conjugate into $H$.

\begin{lemman}\label{lem compare}
Let $L$ be a maximal subgroup which is not conjugate to $M$ and set $J=H_M\cap L$.
Assume that $[J,M\cap L]\neq1$. Then for $p\in\pi(E)\cap\pi(L)$
outside $\tau_1(L)$, we have $p\notin\tau_2(L)$, every $p$-subgroup
of $M\cap L$ centralizes $J$, and $p$ is ideal if $p\in\tau_1(M)$.
\end{lemman}

\begin{proof}[\textbf{Proof.}]
Choose $q$ dividing $|[J,M\cap L]|$, so that
$q\in\sigma(M)\cap\pi(L')$. Take $Y\in \Syl_q(L')$.
Since $q\notin\alpha(L)$ by \eref{shared}, $F_LY\lhd L$
by \eref{idealhall}. Thus, $L=F_L N_L(Y)$.

For nonideal $p\in\pi(E)\cap\pi(L)$, we claim that $N_L(Y)$
has $p$-rank at most one and that $p\nmid|N_L(Y)'|$ if
$p\in\tau_1(M)$. For this claim alone, conjugate $M$ so that
$Y\leq H_M$. If $N_G(Y)\leq M$, a plane at $p$ in $M\cap L$
would give $H_M\cap L=1$ by Section \ref{sec planes}, contrary
to $Y\leq H_M\cap L$. Also, $N_L(Y)'\leq M'$ in this case.
Otherwise, take a maximal subgroup $L_0\neq M$ over $N_G(Y)$.
The same plane argument applies to $M\cap L_0$. Now use the
factorization of $L_0$ above with $p'$-kernel and
$(M\cap L_0)'\leq M'$.

For $p\in\tau_2(L)$, $p$ is nonideal, and so the rank bound
contradicts $L=F_L N_L(Y)$. Outside $\tau_1(L)\cup\tau_2(L)$,
all $p$-subgroups of $L$ lie in $L'$. As $L'=F_L N_L(Y)'$
by \eref{hall}, the claim also proves ideality if $p\in\tau_1(M)$.

Return to the original $M$. Let $T$ be the preimage in $L'$ of the
Sylow $p$-subgroup of $L'/F_L$. Then $T\lhd L$ by \eref{idealhall}
and $|T|$ is prime to $\sigma(M)$ by \eref{shared} as $p\in\pi(E)$.
Now $T\cap M$ contains all $p$-subgroups of $M\cap L$. It centralizes
$J$, as $T\cap M$ and $J$ are normal in $M\cap L$ and have coprime
orders.
\end{proof}

\subsection{A fixed point test}
Let $P$ be a line at $p\in\tau_1(M)$ and let $Q\neq1$ be a $P$-invariant
$q$-subgroup of $M$ with $C_Q(P)=1$. Assume that some maximal subgroup
other than $M$ contains $N_G(Q)$. If $D=D_M\neq1$ and
$q\notin\alpha(M)$, then
$$
 C_D(P)\neq1,\qquad C_D(PQ)=1. \eqn{fixedtest}
$$
Both $C_D(Q)$ and $C_D(P)$ have rank at most one by the
centralizer observation in Section \ref{sec hall}. In fact,
$N_G(Q)$ lies in another maximal subgroup by hypothesis, and
$N_G(P)\nleq M$ as a cyclic Sylow $p$-subgroup of $M$ containing
$P$ has normalizer outside $M$.

Take a $PQ$-invariant Sylow $r$-subgroup $R$ of $D$. Then $Q$
cannot centralize $R$ as $\rank(R)\geq3$. Thus, $Q$ acts nontrivially
on the characteristic exponent $r$ subgroup $V$ of
\cite[Theorem 1.13]{BG}. If $C_V(P)=1$, then $P$ acts freely on
$(VQ)^\#$, forcing $VQ$ to be nilpotent by Corollary \ref{cor nil}.
Thus, $C_V(P)$ is the unique line of $C_R(P)$.

If $C_D(PQ)\neq1$, choose $R$ containing a fixed line.
It must be $C_V(P)$, and so $V_0=C_V(Q)=C_V(P)$ by the two rank
bounds. Now $P$ acts freely off the identity on
$(N_V(V_0)/V_0)\rtimes Q$ by coprime lifting.
But $N_V(V_0)>V_0$, and $Q$ has no nonidentity fixed point on
this quotient, again contradicting Corollary \ref{cor nil}.

If $Q$ is a Sylow subgroup of $M$, then the extra hypotheses hold and $D=F_M$.
In fact, $Q=[Q,P]\leq M'$ and $Q$ cannot be normal in $M$.
Hence, $M'$ is not nilpotent and $D\neq1$. Uniqueness gives
$q\notin\alpha(M)$. Any prime in $\alpha(M)\setminus\beta(M)$
would give rank at least three in $C_M(Q)$ by \eref{compare},
contrary to the hypothesis on $N_G(Q)$.

\begin{lemman}\label{lem primeaction}
Let $P\leq E_1$ be a line. Then for any line $R\leq C_E(P)$, we have
$C_H(P)\leq C_H(R)$. All nonidentity elements of $E_1$ have
the same fixed subgroup on $H$. For every line $X$ in this
fixed subgroup, only $M$ is maximal over $C_G(X)$ and over a
Sylow subgroup of $H$ at the prime of $X$.
\end{lemman}

\begin{proof}[\textbf{Proof.}]
First take any line $P$ in a cyclic Sylow subgroup of $E$.
Let $L$ be maximal over $N_G(P)$. Then $L$ is not conjugate to
$M$ and $|P|\notin\tau_1(L)$ by Section \ref{sec planes}.
The whole Sylow subgroup lies in $M\cap L$, and it centralizes
$C_H(P)\leq H\cap L$ by Lemma \ref{lem compare}. If $H\cap L$
is central in $M\cap L$, this is immediate. For $P\leq E_3$,
we have $E\leq L$ and $E_3\leq L'$. Thus, the same argument for
each prime in $E_3$ gives $C_H(P)=C_H(E_3)=H\cap L$.

Now take $P\leq E_1$ and suppose that $C_H(P)\nleq C_H(R)$.
Then $|R|\neq|P|$ by cyclicity of the Sylow subgroup.
Choose an $R$-invariant Sylow $q$-subgroup $S$ of $C_H(P)$
with $Q=[S,R]\neq1$. Since $S\leq M\cap L$, it is abelian by
Section \ref{sec planes}. Thus, $C_Q(R)=1$ by coprime action.

Since $R$ moves $S\leq H\cap L$, Lemma \ref{lem compare} gives
$|R|\in\tau_1(L)$. It also gives $|P|\in\beta(L)$ as
$|P|\in\sigma(L)\cup\tau_2(L)$. Now $q\notin\alpha(L)$ and
$1<P\leq C_{D_L}(RQ)$. Thus, \eref{fixedtest} in $L$ forces $L$
to be the only maximal subgroup over $N_G(Q)$. Apply the normalizer
comparison to $Q\leq H$. Its second case is impossible as
$P\leq M\cap H_L$. Hence, $q\in\sigma(L)$, $q\notin\alpha(M)$
and $D_M\neq1$ by \eref{shared}. As $R$ lies in $E$, the first
case of the comparison also gives $|R|\in\tau_1(M)$.

We have shown that every moved Sylow subgroup of $C_H(P)$
chosen as above has prime outside $\alpha(M)$. Choosing invariant
Sylow subgroups at the primes in $\alpha(M)$ now gives
$C_{D_M}(P)\leq C_{D_M}(R)$. We may conjugate the commuting lines
together into $E_1$ by Hall conjugacy. Interchanging $P,R$ in
the same argument gives equality. This common subgroup is
normalized by $S$ and centralized by $R$, and so it is centralized
by $Q=[S,R]$. This contradicts \eref{fixedtest} for $R,Q$ in $M$.

Applying the inclusion to pairs of lines of $E_1$ and using the
cyclic Sylow case above gives the fixed subgroup assertion.
For the last claim, take a line $X\leq C_H(E_1)$ of nonideal prime
order $q$. On the $q$-part of $H/H'$, $E'$ acts trivially by
\eref{compare}. If $\tau_2(M)$ is empty, then $E=E_1 E'$,
and so the image of $X$ is fixed by $E$ and is trivial by
$[H,E]=H$ and coprime action. Otherwise, for $A=A_r$ with
$r\in\tau_2(M)$, we have $A=C_A(E_1)[A,E_1]$. The first factor
centralizes $X$ by the inclusion just proved and the second
acts trivially on the $q$-part as it lies in $E'$. Since
$C_H(A)=1$, coprime lifting again gives $X\leq H'$.
The last paragraph of Section \ref{sec planes} gives uniqueness
over $C_G(X)$, also for ideal $q$. A Sylow $q$-subgroup of $H$
is unique as it is nonabelian or its prime is ideal.
\end{proof}

\subsection{Two normalizers}
Let $M,L$ be nonconjugate maximal subgroups and assume that a line $P\leq M\cap L$
has prime in both $\tau_1$-sets. We rule out $P$-invariant
Sylow subgroups $Q,T$ of $M\cap L$, possibly equal, with
$$
 C_Q(P)=C_T(P)=1,\qquad N_G(Q)\leq L,\quad N_G(T)\leq M.
 \eqn{twonorm}
$$
By the normalizer condition, $Q$ is a Sylow subgroup of $M$.
Also, $Q=[Q,P]\leq M'\cap L'$. The Sylow case of \eref{fixedtest}
gives $D_M=F_M$, $C_{F_M}(P)\neq1$ and $C_{F_M}(PQ)=1$.
Interchanging $M,L$ gives the same conclusions for $T$ in $L$.

Take a Hall $\beta(M)\cup\beta(L)$-subgroup $V$ of $C_G(P)$.
It is nontrivial by the preceding paragraph. Interchange the
sides so that $O_s(V)\neq1$ for some $s\in\beta(M)$, and conjugate
$V$ in $C_G(P)$ to contain $C_{F_M}(P)$. Then $V\leq M^g$ for
some $g$, as $O_s(V)$ lies in such a conjugate and its normalizer
lies there by ideality. Take a line in $C_{F_M}(P)$. Its centralizer
lies in $M$, and so $M^g=M$ by Lemma \ref{lem pfuse}.

Choose $r\in\beta(L)\cap\pi(V)$, as $C_{F_L}(P)\neq1$.
Then $r\notin\sigma(M)$ by \eref{shared}. Since the prime of $Q$
lies outside $\alpha(M)$, $F_M Q\lhd M$ by \eref{idealhall}.
Thus, $M=F_M N_M(Q)$. Applying \eref{factor} to $P$ gives a line
$R$ at $r$ in $C_{N_M(Q)}(P)$, as $r\nmid |F_M|$ and
$V\leq C_M(P)$. It lies in $L$, and so $C_G(R)\leq L$ by ideality.
Lemma \ref{lem primeaction}
applied to $PR$ in a complement gives
$$
 1<C_{F_M}(P)\leq C_M(R)\leq L.
$$
But $Q\leq L'$ and $L'/F_L$ is nilpotent, and so the commutator
of $C_{F_M}(P)$ with $Q$ lies in $F_L$. In fact, modulo $F_L$
the commutator lies in the normal Sylow subgroup of $L'/F_L$
at the prime of $Q$, whereas it lies in $F_M$ of coprime order.
As $F_M\cap F_L=1$, this contradicts $C_{F_M}(PQ)=1$.

\begin{propositionn}\label{prop primepartition}
The sets $\sigma(M)$ for representatives of the maximal subgroups
partition $\pi(G)$.
\end{propositionn}

\begin{proof}[\textbf{Proof.}]
Each Sylow normalizer lies in a maximal subgroup. Suppose that
$\sigma(M)$ and $\sigma(L)$ overlap for nonconjugate $M,L$.
At a common prime choose an $E$-invariant Sylow subgroup $S$
of $H_M$. Conjugate $L$ so that $E\leq N_G(S)\leq M\cap L$.
By \eref{shared} and its proof, $H_M$ is not nilpotent.
Thus, $\tau_2(M)$ is empty by Section \ref{sec planes}, and
$E_1\neq1$ as $E'<E$. Take a line $P\leq E_1$. Since $S$ is
not unique, $C_S(P)=1$ by Lemma \ref{lem primeaction}.
Hence, $|P|\in\tau_1(L)$ by Lemma \ref{lem compare}. This gives
the excluded configuration \eref{twonorm} with $Q=T=S$.
\end{proof}

\subsection{The cyclic normal part of the complement}
Assume that $E_3$ does not act freely on $H^\#$. Then
$B_3=C_H(E_3)\neq1$ by the first paragraph of the proof of
Lemma \ref{lem primeaction}. If $r\in\tau_2(M)$, then $E_3$
centralizes $A_r$ by normality. For a line $X\leq E_3$, a maximal
subgroup over $N_G(X)$ differs from $M$, contains $A_r$ and meets
$H$ in at least $B_3$. This contradicts \eref{rankfacts}.
Thus, $\tau_2(M)$ is empty and $E=E_3E_1$.

Assume that a line $P\leq E_1$ moves a Sylow subgroup $Q$ of $E_3$.
Then $C_Q(P)=1$ by cyclicity. Take $L$ maximal over $N_G(Q)$.
Since $Q$ is a Sylow subgroup of $M$ at a prime in $\tau_3(M)$,
$L$ is not conjugate to $M$ by Section \ref{sec planes}.
Now $E\leq L$ and $Q=[Q,P]\leq L'$. Thus, Lemma \ref{lem compare}
gives $H\cap L=C_H(Q)=B_3$. Choose a $P$-invariant Sylow subgroup
$T$ of $B_3$ at any prime $t$ dividing its order. It is a Sylow
subgroup of $M\cap L$ as $H$ is Hall in $M$.

If $t$ is ideal, then $N_G(T)\leq M$. Also, $T\leq D_M$ and
$Q$ centralizes $T$, and so $C_T(P)=1$ by \eref{fixedtest} for $Q$.
Otherwise, $T$ is a Sylow subgroup of $H$, as $E_3\leq E'$
centralizes a Hall $\beta'$-subgroup of $H$. Thus, $N_G(T)\leq M$
and $C_T(P)=1$ by Lemma \ref{lem primeaction} as $T\leq L$.
In either case, $P$ moves $T$, and so $|P|\in\tau_1(L)$ by
Lemma \ref{lem compare}. This contradicts \eref{twonorm}.

Thus, every line in $E_1$ centralizes $E_3$, and $C_H(E_1)\leq B_3$
by Lemma \ref{lem primeaction}. If the inclusion were strict,
take $L$ maximal over the normalizer of a line $X\leq E_3$.
Then $E\leq L$, $H\cap L=B_3$ and every line of $E_1$ acts
nontrivially on $B_3$. Lemma \ref{lem compare} gives
$\pi(E_1)\subseteq\tau_1(L)$. Also, $|X|\in\sigma(L)\cup\tau_2(L)$
as $N_G(X)\leq L$, and the same lemma excludes $\tau_2(L)$.
Thus, $X\leq H_L$. In $L$, the cyclic group $E_1$ lies in a Hall
$\tau_1(L)$-subgroup. Since its lines centralize $X$, so does
$E_1$ by Lemma \ref{lem primeaction}. This contradicts
$C_{E_3}(E)=1$. Hence, $C_H(E_1)=B_3$.
All lines of $E$ are normal, as those in $E_1$ centralize $E_3$
and every line is conjugate into $E_1$ or $E_3$.

\subsection{The two lines of a plane}
We need only the following test in place of the case analysis
of \cite[Theorem 12.7, Lemma 12.8 and Corollary 12.9]{BG}.
Let $A=A_r$ and let $Y\leq E$ be a line of prime order
$q\in\tau_1(M)$ acting nontrivially on $A$.
Set $X=C_A(Y)$ and assume that $X\neq1$. Then
$$
 C_H(Y)=1\quad\Longrightarrow\quad N_G(X)\nleq M. \eqn{line}
$$
Assume that $C_H(Y)=1$. Then $A=X\times Z$ where $Z=[A,Y]$
is a line normal in $M$ by \eref{freecomm}. Note that
$C_G(Z)\leq M$ is a $q'$-group. In fact, the Sylow $q$-subgroups
of $M$ are cyclic and $Y$ does not centralize $Z$. Since
$Y\leq C_G(X)$, the lines $X,Z$ are not conjugate in $G$.

Suppose that $N_G(X)\leq M$. In $N=N_G(A)$, the stabilizers of
both lines lie in $N_M(A)=E$, whose $r$-elements centralize $A$.
An $r$-element acting nontrivially induces a transvection.
It fixes neither of the two lines, and so some power conjugates
one to the other. Thus, every $r$-element of $N$ centralizes $A$.
The other Sylow factors of $F(N)$ centralize $A$ by normality.
Hence, $F(N)\leq C_G(A)\leq E$ and $N'\leq F(N)$ by
Corollary \ref{cor tower}. The image of $N$ on $A$ is abelian,
and so $N$ normalizes $Z=[A,Y]$, contrary to $N\nleq M$.

If $P\leq E_1$ is a line with $C_H(P)\neq1$, then $C_{A_r}(P)=1$
for each $r\in\tau_2(M)$. Otherwise, $A=A_r$ has a fixed line
$X$, and $1<C_H(P)\leq C_H(X)$ by Lemma \ref{lem primeaction}.
Only $M$ is maximal over $C_G(X)$. Choose $L$ maximal over
$N_G(A)$. Then $r\in\sigma(L)$ by the plane normalizer result
of Section \ref{sec planes}, and $E\leq L$. Since $C_H(A)=1$,
$P$ moves $A$. If $P\leq L'$, then $[A,P]\leq A\cap F_L=1$
by nilpotence of $L'/F_L$ and nonideality of $r$. Thus, $P\nleq L'$.
If $|P|\in\tau_2(L)$, then $P$ fixes $X\leq H_L$, and so
$C_G(P)\leq L$ by Section \ref{sec planes}. This contradicts
$H\cap L=1$ as $C_H(P)\neq1$. Hence, $|P|\in\tau_1(L)$.
Lemma \ref{lem primeaction} in $L$ now gives the same uniqueness
over $C_G(X)$ for $L$, a contradiction.

\begin{propositionn}\label{prop proper}
Let $M$ be of Type P. Take a Hall $\kappa(M)$-subgroup $A\leq E$ and set $B=C_H(A)$.
Then $B\neq1$ and $M=H U_M A$, where $U_M$ is an abelian Hall
subgroup of $E$ for the remaining primes and $U_M\lhd E$.
The group $A$ acts freely on $U_M^\#$. For every line $X\leq A$,
$$
 N_M(X)=N_M(A)=A\times B,\qquad
 X\leq H_L\quad\text{for every maximal }L\geq N_G(X).
$$
For a line $Y\leq B$, the only maximal subgroup over $C_G(Y)$ is $M$.
If $U_M\neq1$, then $|A|$ is prime and $H$ is nilpotent and TI.
\end{propositionn}

\begin{proof}[\textbf{Proof.}]
If $E_3$ does not act freely on $H^\#$, then $A=E$ and $U_M=1$
by the preceding analysis. All lines are normal in $A$ and have
fixed subgroup $B=C_H(E_1)\neq1$.

Otherwise, $A=E_1$ by Lemma \ref{lem primeaction}, choosing $E_1$
accordingly. Set $U_M=E_2E_3$, which is normal in $E$ by
Section \ref{sec planes}. For each line $X\leq A$ we have
$C_{U_M}(X)=1$. In fact, a line in this centralizer at
$r\in\tau_2(M)$ would lie in $A_r$, contrary to the plane argument
above. A line $Y$ at a prime of $\tau_3(M)$ would give
$1<C_H(X)\leq C_H(Y)=1$ by Lemma \ref{lem primeaction}.
Thus, $U_M=[U_M,A]\leq E'$ is abelian, as its Sylow subgroups
are abelian and $E'$ is nilpotent.

In both cases, $X\lhd A$ and $C_H(X)=B$ for each line $X\leq A$.
Hence, $N_E(X)=A$ and $N_M(X)=A\times B$ by \eref{factor}.
This is also $N_M(A)$ as $X$ is the only line of its prime in $A$.
Uniqueness for $Y$ follows from Lemma \ref{lem primeaction}.

Take $L$ as in the statement and suppose that $p=|X|\in\tau_2(L)$.
Choose a line $Y\leq B$. Then $XY\leq L$ and $|Y|\notin\sigma(L)$
by Proposition \ref{prop primepartition}. Take a complement to $H_L$
containing $XY$. For each $s\in\tau_2(L)$, write $V_s$ for the unique
plane at $s$ in this complement, as in \eref{rankfacts}.
The line $Y$ cannot centralize $V_p$, as $C_G(Y)\leq M$ and
$\rank_p(M)=1$. The normal Hall $\tau_3(L)$-subgroup of the complement
centralizes $V_p$. For $r\in\tau_2(L)\setminus\{p\}$, every line of
order $r$ in the complement lies in the normal plane $V_r$, which
also centralizes $V_p$. Thus, $|Y|\in\tau_1(L)$ and $C_{V_p}(Y)=X$.
The preceding paragraph on moving lines gives $C_{H_L}(Y)=1$,
and \eref{line} in $L$ contradicts $N_G(X)\leq L$.
This proves that $p\in\sigma(L)$.

Lastly, if $U_M\neq1$, then $H$ is nilpotent by the plane result
or Corollary \ref{cor nil} applied to a free line of $E_3$.
The same alternatives give $C_H(U_M)=1$. Thus, Lemma \ref{lem frobspace}
applied to $U_M\rtimes A$ on $H$ gives that $|A|$ is prime.
Since $U_M\leq E'$ centralizes a Hall $\beta'$-subgroup of $H$,
this subgroup is trivial and $H=F_M$. A line in $H\cap H^g$
would then force $g\in M$ by ideality and Lemma \ref{lem pfuse}.
\end{proof}

Two transporter facts will be useful. If $B\cap M^g\neq1$, then
$g\in M$ by the same fusion lemma and uniqueness for its lines.
If $A\cap A^g\neq1$ with $g\in M$, then $g\in A\times B$.
In fact, each line of $A$ is the unique one of its prime in $A$,
by normality and cyclic Sylow subgroups. Hence, a common line
forces $g$ to normalize it. Also, every $\sigma(M)$-subgroup
meeting $B$ nontrivially lies in $H$, by the normalizer comparison
and the first transporter fact.

\section{The local data for the two partners}\label{sec partners}

We pair the two Type P classes. Their representatives meet in the
cyclic group $W$ used for the grid. We also determine the domains
of the local isometries.

Some maximal subgroup is of Type P by Proposition \ref{prop typeP}.
By Proposition \ref{prop primepartition}, Lemma \ref{lem escape}
now applies in general. For $x\in H_L^\#$ set $R_L(x)=1$ if
$C_G(x)\leq L$, and $R_L(x)=C_{H_D}(x)$ otherwise with $D$ as in
\eref{escape}. Each element order in $\AAset_L=\bigcup_{x\in H_L^\#}(xR_L(x))^G$
has a prime in $\sigma(L)$. Any primes outside $\sigma(L)$ lie
in one $\sigma(D)$ with $\tau_2(D)\neq\varnothing$.
We use these sets only under \eref{dadehyp}.

For Type P, we write $A$ for a Hall $\kappa(M)$-subgroup,
$B=C_{H_M}(A)$ and $W=A\times B$. By Proposition \ref{prop proper},
$B\neq1$ and $M=H_M U_M A$ where $U_M$ is an abelian Hall subgroup
for the remaining primes, normalized by $A$ acting freely on
$U_M^\#$. We say that $M$ is of \textbf{Type II} if $U_M\neq1$, in which case $|A|$ is prime and
$H_M$ is nilpotent and TI.
For every prime order subgroup $X\leq A$, we have $N_M(X)=N_M(A)=W$.
We call the elements of $A^\#B^\#$ \textbf{mixed}. For each such $t$, we have
$$
 t^g\in W\ \Longrightarrow\ g\in W,\qquad
 |(A^\#B^\#)^G|/|G|=(1-|A|^{-1})(1-|B|^{-1})>1/2. \eqn{largeW}
$$
In fact, the $B$-part first forces $g\in M$. Then the $A$-part
forces $g\in W$ by the transporter facts in Section \ref{sec prime}.
Thus, distinct $W$-cosets give disjoint conjugates of $A^\#B^\#$.
The two orders are coprime and odd, and so the density is at least $8/15$.

The following is the pairing assertion of \cite[Theorem 14.7]{BG}.
The projection in \eref{paircost} records the total size of a
disjoint family of conjugacy sets.

\begin{propositionn}\label{prop partners}
There are precisely two Type P classes, at least one of which is of Type II.
Representatives $M,N$ can be chosen with $M\cap N=W$ cyclic
and with $A,B$ interchanged for $N$.
\end{propositionn}

\begin{proof}[\textbf{Proof.}]
Choose $M$ maximizing $w=|W|$. For each prime dividing $|A|$,
choose $X\leq A$ of that order and a maximal subgroup $L\geq N_G(X)$.
By Proposition \ref{prop proper}, $W\leq L$ and $X\leq H_L$,
and so $L$ is not conjugate to $M$. Let $Y\leq B$ have prime order.
Then only $M$ is maximal over $C_G(Y)$ by the same proposition.
Now $|Y|\notin\sigma(L)$ by the prime partition, and $Y$ fixes
$X\leq H_L$. If $|Y|\in\tau_2(L)$, Section \ref{sec planes} applied
in a complement containing $Y$ would give $L$ as that unique
maximal subgroup. Hence, $\pi(B)\subseteq\kappa(L)$.
Choose $A_L$ containing $B$. Then $W\leq N_L(Y)=A_L\times B_L$
as $A$ centralizes $Y$ and $B\leq A_L$. Maximality of $w$ gives
equality.

Index $M$ and the distinct $L$ so obtained by $M_1,\ldots,M_s$,
writing $A_i,B_i,U_i$ for their subgroups.
Each $B_i=W\cap H_{M_i}$ is the normal Hall $\sigma(M_i)$-subgroup
of $W$. Equal $\sigma$-sets give equal $B_i$, and a line in this
common subgroup gives the same maximal subgroup by
Proposition \ref{prop proper}. Thus, the sets are pairwise disjoint.
They cover $\pi(W)$ by construction, and so
$$
 W=\prod_i B_i,\qquad A_i=\prod_{j\neq i}B_j,\qquad s\geq2.
$$
Set $T=W\setminus\bigcup_i B_i$. Each $t\in T$ belongs to
$A_i^\#B_i^\#$ for some $i$, and so $t^g\in W$ implies that $g\in W$
by \eref{largeW}.

Assume that every $U_i=1$. Write $h_i=|H_{M_i}|$, $b_i=|B_i|$.
Each $\tau_2(M_j)$ is empty, whereas $\tau_2(D)$ in \eref{escape}
is not. Thus, $\sigma(D)$ misses $\bigcup_j\sigma(M_j)$ by the
prime partition. This union contains $\pi(M_i)$ for every $i$.
Hence, \eref{dadehyp} holds and
$u_i=\tau_{M_i,H_{M_i}^\#}\one_{H_{M_i}^\#}=\one_{\AAset_{M_i}}$.

Set $u_0=\ind_W^G\one_T=\one_{T^G}$. Among the selected
$\sigma$-sets, the order of an element in the support of $u_i$
for $i>0$ meets only $\sigma(M_i)$. On $T^G$ it meets at least two.
Thus, the matrix $C$ with these columns has diagonal Gram matrix.
For $P=C(C^*C)^{-1}C^*$, we have $PE_G=\sum_{i=0}^s u_i$ as
the columns are indicators. By \eref{pair}, $w\nm{u_0}^2=|T|$
and $w\nm{u_i}^2=w(h_i-1)/|M_i|=b_i(1-1/h_i)$ for $i>0$.
Hence,
$$
 w\nm{(I-P)E_G}^2
 =w-|T|-\sum_{i=1}^s b_i(1-1/h_i)
 =1-\sum_{i=1}^s(1-b_i/h_i)<0. \eqn{paircost}
$$
Here $|T|=w-1-\sum_i(b_i-1)$, and $B_i\leq H_{M_i}'<H_{M_i}$
by \eref{fullcomm} and solvability, and so $b_i/h_i\leq1/3$. This is a contradiction.

Thus, some $M_i$ is of Type II. Since $|A_i|$ is prime, the product
formula forces $s=2$. Its $B_i$ is nilpotent as it lies in $H_{M_i}$.
It has cyclic Sylow subgroups as it equals the other $A_j$.
Hence, $W$ is cyclic. A third Type P class would have a mixed set
meeting $T^G$ by \eref{largeW}, although its $B$-part has primes
outside $\pi(W)$.

Write $M,N$ for the pair. Then $H_M\cap N$ and $H_N\cap M$
commute as they are normal subgroups of $M\cap N$ of coprime
orders. The former contains $B$ and centralizes $A$, and so equals
$B$. Thus, $W\leq M\cap N\leq N_N(B)=W$.
\end{proof}

For either partner $M$, we now have
$$
 M=K\rtimes A,\qquad K=H_M U_M=M',\qquad C_K(a)=B\quad(a\in A^\#).
$$
In fact, $H_M\leq M'$, $U_M=[U_M,A]$, and $C_M(a)=W$ by taking a
prime order subgroup of $\langle a\rangle$. Also, $K=[K,A]$
and $B\leq K'$ by \eref{fullcomm}. By \eref{largeW},
$\VV=A^\#B^\#$ is TI with normalizer $W=C_G(ab)$ for
$a\in A^\#$ and $b\in B^\#$.

By Hall conjugacy, this covers every Type P maximal subgroup with
a specified Hall $\kappa$-subgroup. By Proposition \ref{prop proper} in $N$, only $N$ is
maximal over $C_G(X)$ for $X\leq A$ of prime order. By the transporter facts in Section
\ref{sec prime},
$\VV$ misses $M^g$ for $g\notin M$. A Hall $\sigma(M)$-subgroup
of $N$ containing $B$ lies in $H_M$ by Section \ref{sec prime}, and hence equals
$B$. Lastly, $\kappa(M)=\tau_1(M)$ in the notation of \cite{BG} as
$M'=H_M U_M$ and $A$ is cyclic.

\subsection{Type II}
Here $P=H_M$, $U=U_M$ and $K=P\rtimes U$. We have $C_P(U)=1$.
In fact, $U$ contains a subgroup $U_0$ acting freely on $P^\#$
with $|U_0|^2\geq |U|$. Take a Sylow factor $R$ of $U$.
If $R$ is cyclic, then it acts freely by the definition of $\kappa(M)$.
Otherwise, $R$ is abelian of rank two and Section \ref{sec planes}
supplies a free line in $\Omega_1(R)$.

For equal cyclic factor orders, the free line extends to a cyclic
direct factor. Otherwise, the line of the larger factor is
characteristic in $R$. Its normalizer contains $N_G(R)\nleq M$,
so it acts freely by the observation after \eref{rankfacts}.
Take the product of the chosen cyclic groups. Each has order at
least $\sqrt{|R|}$, and every line of the product acts freely.

\subsection{The other possibility}
Here $K=H_M$ and $|B|=p$ is prime by the partner of Type II.
If $K$ is nilpotent, we say that $M$ is of \textbf{Type V}. Otherwise, set $P=O_p(K)$.
By Corollary \ref{cor nil}, $C_{F(K)}(A)\neq1$ as $[K,A]=K$
is not nilpotent. Since $|B|=p$, this gives $B\leq P$.
Now $A$ acts freely on $(K/P)^\#$ by coprime lifting.
Thus, $K/P$ is nilpotent by Corollary \ref{cor nil}, and hence
a $p'$-group by the choice of $P$. Intersecting $K$ with a Hall
$p'$-subgroup of $M$ containing $A$ gives an $A$-invariant
complement $U$ to $P$ in $K$. We have $[P,U]\neq1$ by
nonnilpotence, and $P$ is a Sylow subgroup of $G$.

We adapt the argument of \cite[Theorem 15.2]{BG} to the
Frattini quotient of $P$. By the basis theorem,
$D=[P/\Phi(P),U]\neq0$, and $C_D(U)=0$
by averaging. The group $U\rtimes A$ is a Frobenius group by freeness on
$(K/P)^\#$. For each $a\in A^\#$, the fixed space on
$P/\Phi(P)$ is the image of $B$, and so $C_D(a)=C_D(A)$ is cyclic.
Lemma \ref{lem frobspace} gives $|A|$ prime and $[D,U']=1$.
As $U$ centralizes the complementary fixed space, $U'$ centralizes
$P/\Phi(P)$ and hence $P$ by coprimality. The prime $p$ is ideal.
Otherwise, Lemma \ref{lem auto} makes the odd $p'$-image of
$U\rtimes A$ on $P$ abelian, whereas $[U,A]=U$ acts nontrivially.
We say that $M$ is of \textbf{Type III} if $U$ is abelian
and of \textbf{Type IV} otherwise.

\subsection{Transfer on the normal Hall subgroup}
For a Frobenius maximal subgroup $L$ with kernel $H_L$,
\eref{dadehyp} holds on $H_L^\#$ by \eref{escape}, as
$C_L(y)\leq H_L$ for $y\in H_L^\#$. For a partner $M$ of
Type II, we have $R_M(x)=1$ by TI. For the other types,
$\pi(M)=\sigma(M)\cup\pi(A)$ with $\pi(A)\subseteq\sigma(N)$.
A subgroup $D$ occurring in \eref{escape} for $M$ is not conjugate
to $M$. Suppose that it is conjugate to $N$. Since $\tau_2(D)$
is nonempty, $D$ is of Type II. Its complement $M\cap D$ contains
a Hall $\kappa(D)$-subgroup, say $B^g$ with $D=N^g$ by Hall
conjugacy. Then $g\in M$ by the transporter facts in Section
\ref{sec prime}. Thus, $M\cap D=W^g$. But $A\leq H_N$, so
$1\neq A^g\leq W^g\cap H_D$, contrary to $M\cap D$ being a
complement to $H_D$. Hence, $\sigma(D)$ misses $\pi(M)$,
proving \eref{dadehyp} on $H_M^\#$.
If $M$ has $U_M=1$, then the support $\AAset_M$ misses $\AAset_L$
for a nonconjugate Frobenius $L$ as above. In fact, no second part
of an element of $\AAset_L$ can come from $\sigma(M)$ as
$\tau_2(M)=\varnothing$.

\subsection{The domains needed below}
Set $\Delta(M)=\bigcup_{t\in H_M^\#}C_K(t)^\#$.
It equals $K^\#$ in Types III--V. In Type II, each element of
$\Delta(M)\setminus P$ has a power of prime order outside $P$ fixing a
nonidentity element of $P$. Its prime lies in $\tau_2(M)$ as
$K/P\simeq U$ and the cyclic Sylow factors of $U$ act freely.
Conjugate the prime order subgroup into a complement of $P$.
By Section \ref{sec planes}, only $M$ is maximal over its centralizer.
Thus, a conjugator taking an element of $\Delta(M)\setminus P$ back into
this set normalizes $M$ and lies in $M$. Together with TI of $P$
and separation by orders, this proves the transport hypotheses
with trivial complements.

For Types II--IV, set $X=P\times C_U(P)$, which is normal in $M$ as
$C_U(P)$ is normal in $UA$ and centralizes $P$. Then
$X^\#\subseteq\Delta(M)$, and $X$ is TI with normalizer $M$.
For Type II, this follows from the preceding paragraph, as $X$
is normal in $M$ and a conjugator taking an element of $X^\#$ back
there belongs to $M$.

In Types III and IV, $X\leq H_M$. Suppose that $x\in X^\#$ and
$C_G(x)\nleq M$. Take a line $X_0\leq\langle x\rangle$ and a
maximal subgroup $D$ over $N_G(X_0)$. If $p\mid |x|$, choose
$|X_0|=p$. Then $p\in\tau_2(D)$ by \eref{escape}, contrary to
ideality and Section \ref{sec hall}. If $p\nmid |x|$, then
$x\in C_U(P)$, and so $P\leq D$. This gives $p\in\sigma(D)$
by the rank of $P$, contrary to the prime partition.
Thus, $C_G(x)\leq M$ throughout $X^\#$. For $x,x^g\in X^\#$,
fusion control gives $x^g=x^m$ for some $m\in M$, and so $g\in M$.

\section{The grid from one skew matrix}\label{sec grid}

In this section, $D$ is a group of odd order with an abelian subgroup $W=A\times B$, where
$A$ and $B$ have coprime orders greater than one and $A^\#B^\#$ is a TI-set with normalizer $W$.
We show that the irreducible characters of $D$ which do not vanish on this set form, up to
sign, a grid indexed by the linear characters of $W$, as in \cite[Lemma 13.1]{FT}. The new
point is the proof: from one virtual character $r$ we build a real skew-symmetric matrix $K$,
as the class signs gave $K_R$ in Section \ref{sec p}, and the projection $Q$ onto the image of
$K$ preserves $\Lambda_D$ and separates the two edges of the grid.

\subsection{Signed units}
We call a vector of norm one in $\Lambda_D$ a \textbf{signed unit}, and we call it nonprincipal
if it is orthogonal to $E_D$. Two signed units are equal up to sign or orthogonal, as their
inner product is an integer of absolute value at most one. By Remark \ref{v2 rem dict}, the
signed units are the vectors $\pm\chi$ with $\chi$ irreducible.

For $v\in\Lambda_D$, cancel equivalent summands in its two actions
until there are no intertwiners between them. In fact, write
$v=\chi_R-\chi_S$ and let $T:R\to S$ be a nonzero intertwiner. The polar decomposition of $T$
gives an isometry commuting with $D$ from the orthogonal complement of $\ker T$ onto the image
of $T$, and removing these two summands does not change $v$.
By \eref{hom}, we then have
$\nm v^2=\nm{\chi_R}^2+\nm{\chi_S}^2$, and $\nm{\chi_R}^2$ is the dimension of the endomorphism
algebra of $R$. Thus, a signed unit is a
trace up to sign and has nonzero degree. If $0<\nm v^2\leq3$, then there
is a signed unit $U$ with $\ip vU=1$. To see this, note that if a remaining action has
endomorphism algebra of dimension one, then its trace with the appropriate sign serves as $U$.
If neither remaining
action has endomorphism algebra of dimension one, then only one action
remains, as $2+2>3$. Split it by a nonscalar Hermitian endomorphism into two orthogonal
invariant summands with traces $u_1,u_2$. Since
$\nm{u_1}^2+\nm{u_2}^2+2\ip{u_1}{u_2}\leq3$, we get $\ip{u_1}{u_2}=0$ and one of the two norms
is one. Thus, one summand
has endomorphism algebra of dimension one, and its multiplicity is
one as $\nm v<2$.

\subsection{The setting}
Let $W=A\times B\leq D$ be abelian of coprime factor orders
$e>p>1$, interchanging factors as needed. As $|D|$ is odd, we have $p\geq3$ and $e\geq5$.
We write $F_{ij}=\alpha_i\beta_j$
for the Fourier modes of $W$, with the duals indexed additively. Thus, $\alpha_0$ and $\beta_0$
are principal and $\alpha_{-i}=\conj{\alpha_i}$. Assume that
$\VV=A^\#B^\#$ is TI with normalizer $W$. In the application,
$W$ is cyclic, as in \cite[Lemma 13.1]{FT} and \cite[(3.2)]{PF}.

We shall use the following facts without further mention. We have $\sum_i\alpha_i=0$ on
$A^\#$, and this is the only linear relation among the $\alpha_i$ on $A^\#$ up to scalars.
The same holds for the $\beta_j$ on $B^\#$. In particular, the restrictions $F_{ij}|_\VV$ are
distinct even up to sign. As $\VV$ is TI with normalizer $W$, it has $|D:W|$ conjugates and
they are pairwise disjoint. Thus, if $\phi\in\ZZ_W$ is supported on $\VV$, then
$\ind_W^D\phi$ agrees with $\phi$ on $\VV$ and vanishes outside $\VV^D$. By adjointness, for
every class function $u$ of $D$ we have
$$
 \ip u{\ind_W^D\phi}_D=\frac1{|W|}\sum_{x\in\VV}u(x)\conj{\phi(x)} . \eqn{v2 adj}
$$
Hence, this pairing depends only on $u|_\VV$. If $u|_\VV=F_{ab}|_\VV$, then it equals the
coefficient of $F_{ab}$ in $\phi$, as the sum may be extended to $W$ and the inner product on
$\ZZ_W$ is real.

The first lemma limits the possible restrictions of a signed unit to $\VV$.

\begin{lemman}\label{lem mode}
A signed unit which is nonzero on $\VV$ agrees there with some $\pm F_{ij}$.
At most one signed unit has prescribed values $F_{ij}$ there.
\end{lemman}

\begin{proof}[\textbf{Proof.}]
We use norms with denominators $ep$ on $\VV$ and $p$ on $B^\#$, that is,
$$
 \nm g_\VV^2=\frac1{ep}\sum_{x\in\VV}|g(x)|^2,\qquad
 \nm h_{B^\#}^2=\frac1p\sum_{b\in B^\#}|h(b)|^2 .
$$
By TI, the former measures the contribution of $\VV^D$ to the
global squared norm, and so $\nm{U|_\VV}^2<1$ for a signed unit $U$ by the degree, as
$U(1)\neq0$. Let $U$ be a signed unit which is nonzero on $\VV$.
Write $U|_\VV=\sum_i\alpha_i h_i$ with $h_i$ integral combinations
of the $\beta_j$ on $B^\#$ by restriction. Fourier orthogonality gives
$$
 \nm{U|_\VV}^2=\frac1e\sum_{i<k}\nm{h_i-h_k}_{B^\#}^2,\qquad
 \nm{\sum_j b_j\beta_j}_{B^\#}^2
      =\frac1p\sum_{j<l}(b_j-b_l)^2 . \eqn{modevariance}
$$
In fact, for complex numbers $z_i$ the sum of $|\sum_iz_i\alpha_i(a)|^2$ over $a\in A$ is
$e\sum_i|z_i|^2$, and the term of $a=1$ is $|\sum_iz_i|^2$. Their difference is
$\sum_{i<k}|z_i-z_k|^2$. The second formula is proved in the same way.

For integral $b_j$, the least nonzero value on the right is $(p-1)/p$. It is attained only if
all the $b_j$ but one are equal and the exceptional one differs from them by $\pm1$, that is,
only by $\pm\beta_j$ on $B^\#$. Larger values are at least $2(p-2)/p$
(at least $2$ for $p=3$), by counting unequal pairs of integers. Here we use that $m\geq3$
integers, no $m-1$ of which are equal, form at least $2(m-2)$ unequal pairs.

Not all the $h_i$ agree on $B^\#$, as $U$ is nonzero on $\VV$.
If all but one $h_i$ agree on $B^\#$, then subtract their common value throughout
as $\sum_i\alpha_i=0$ on $A^\#$. Then $U|_\VV=\alpha_ih$ for one index $i$ and one difference
$h$, and \eref{modevariance} gives $\nm{U|_\VV}^2=(e-1)\nm h_{B^\#}^2/e$.
Thus, $\nm h_{B^\#}^2<e/(e-1)$. Since $e\geq7$ if $p\geq5$, the bounds
above leave only the minimum nonzero value $(p-1)/p$. Hence, $h$ is
a single signed mode and $U|_\VV=\pm F_{ij}|_\VV$.

Otherwise, no $e-1$ of the $h_i$ agree, and so
at least $2(e-2)$ pairs differ. Each of them contributes at least $(p-1)/p$ to the sum in
\eref{modevariance} before division by $e$, which forces $2(e-2)(p-1)<ep$, that is,
$(e-4)(p-2)<4$.
This leaves $p=3$, $e=5,7$. Now fewer than $3e/2$ pairs differ. The largest equal block has
size
$e-2$, as blocks of size at most $e-3$ give at least $8,12$
unequal pairs, respectively. Subtract the common value as before.
Each exceptional row is compared with $e-2$ zero rows in
\eref{modevariance}, and so both have minimal nonzero norm, as otherwise the squared norm of
$U|_\VV$ would exceed one. Up to sign,
$$
 U|_\VV=\alpha_i\beta_j+\epsilon\alpha_k\beta_l,\qquad
 i\neq k,\quad \epsilon=\pm1.
$$
The functions $U_s(x)=U(x^s)$ for $s>0$ prime to $|D|$ are signed units.
In fact, powering permutes $D$, and Newton's identities express the
power sums of the eigenvalues through the traces of exterior powers. As $e$ is prime here, the
Chinese remainder theorem allows us to fix the $B$-modes and
multiply the $A$-indices by any nonzero residue modulo $e$.

If $i,k\neq0$, choose a multiplier moving $\{i,k\}$ off itself
(only $1,i/k,k/i$ are forbidden). Then $U-U_s$ involves four distinct modes of $A$ on $\VV$,
each with a coefficient of absolute value one, and it vanishes at $a=1$. Thus,
$\nm{U-U_s}^2_\VV=4e\cdot2/(3e)=8/3$
by orthogonality on $A$.
The units $U$ and $U_s$ are distinct even up to sign on $\VV$, and so they are orthogonal and
the global
value of $\nm{U-U_s}^2$ is two, which is less than $8/3$. If one index is zero, say $i=0$, then
the $e-1$ functions
with different multipliers are pairwise orthogonal
as their restrictions are distinct up to sign. Their sum has squared norm $e-1$. On
$\VV$, it is $(e-1)\beta_j-\epsilon\beta_l$, of squared norm at least
$2(e-1)(e-2)^2/(3e)>e-1$. Both cases are impossible.
Here distinctness follows from the sole relation
$\sum_i\alpha_i=0$ on $A^\#$ and $e\geq5$.

Lastly, two distinct units agreeing with $F_{ij}$ on $\VV$ would be orthogonal, and their sum
would have squared norm two. This is not possible
as $(e-1)(p-1)/(ep)>1/2$, and so their sum $2F_{ij}$ has squared norm greater
than two on $\VV$ alone.
\end{proof}

\begin{remark}\label{v2 rem Q}
For a skew $r\in\Lambda_D$, every irreducible character $\chi$ of $D$ is an eigenvector of the
matrix $K=(\operatorname{Im}r(xy^{-1}))_{x,y\in D}$ with eigenvalue
$-\mathrm i|D|\ip\chi r/\chi(1)$, and so the projection $Q$ onto the image of $K$ keeps the
irreducible constituents of $r$ and kills all other irreducible characters. In the next proof,
we choose $r$ so that the characters at one edge of the grid are constituents of $r$ and those
at the other edge are not.
\end{remark}

\begin{theoremn}\label{thm grid}
There is an orthonormal family of signed units $Z_{ij}\in\Lambda_D$
with $Z_{00}=E_D$ and $Z_{ij}|_\VV=F_{ij}|_\VV$. Its orthogonal
complement in $\ZZ_D$ vanishes on $\VV$. For $i,j\neq0$, we have
$$
 \ind_W^D\big((1-\alpha_i)(1-\beta_j)\big)
     =E_D-Z_{i0}-Z_{0j}+Z_{ij}. \eqn{rectangle}
$$
\end{theoremn}

\begin{proof}[\textbf{Proof.}]
\textbf{Step 1.} The induced rectangles have the inner products \eref{triple}.
For $i,j\neq0$, the function $(1-\alpha_i)(1-\beta_j)=F_{00}-F_{i0}-F_{0j}+F_{ij}$ vanishes on
$A\cup B$, and so it is supported on $\VV$.
We write $B_{ij}$ for the left side of \eref{rectangle} less $E_D$. It is
$(1-\alpha_i)(1-\beta_j)-1$ on $\VV$, extended by conjugacy, and $-1$ elsewhere.
By TI and adjointness, $B_{ij}\perp E_D$, $\conj{B_{ij}}=B_{-i,-j}$ and
$$
 \ip{B_{ij}}{B_{kl}}=\delta_{ik}+\delta_{jl}+\delta_{ik}\delta_{jl}.
 \eqn{triple}
$$
In fact, by \eref{v2 adj} the inner product of the inductions of two rectangles is their inner
product on $W$, which is $1+\delta_{ik}+\delta_{jl}+\delta_{ik}\delta_{jl}$, and each of them
has inner product one with $E_D$.

\textbf{Step 2.} The image projection $Q$ of one skew matrix preserves $\Lambda_D$, and it
retains a signed unit precisely when the unit pairs nontrivially with $r$.
Let $\mathcal S,\mathcal T$ be sets of representatives of the nonzero
row and column indices, respectively, modulo negation.
Choose nonzero integers $c_i$ with $\sum_{i\in \mathcal S}c_i=0$, which is possible
as $e\geq5$. On the points of $D$, set
$$
 r=\sum_{i\in \mathcal S,\,j\in \mathcal T}c_i(B_{ij}-\conj{B_{ij}}),\qquad
 K_{xy}=\operatorname{Im}r(xy^{-1}),\qquad Q=\operatorname{proj}_{\im K}.
 \eqn{oneprobe}
$$
Here $r\in\Lambda_D$ is skew, and so its values are purely imaginary and $r=\mathrm i
\operatorname{Im}r$. The matrix $K$ is real and skew-symmetric. It acts on the functions on $D$
by $(Ku)(x)=\sum_yK_{xy}u(y)$, and the space of these functions is the orthogonal sum of the
kernel and the image of $K$.
Thus, $Q=-\operatorname{polar}(K)^2$ with zero polar factor on the
kernel, and $Qr=r$ as $r$ is $\mathrm i$ times the identity column
of $K$. For $s\in\Lambda_D$, the Hermitian central matrix
$$
 H_R(s)=|D|^{-1}\sum_g\conj{s(g)}R(g) \eqn{refine}
$$
splits traces into orthogonal lattice components by \eref{hom},
as intertwiners preserve eigenvalues. In fact, the eigenspaces of $H_R(s)$
are invariant under $D$, and there are no nonzero intertwiners between eigenspaces for
different eigenvalues, also across actions.

On a trace $u$ from the $\lambda$-space for $s=r$, taking traces
gives $\ip ur=\lambda d(u)$, and convolution gives
$Ku=-\mathrm i|D|\lambda u$. In fact, if $u$ is the trace of $R$ and $H_R(r)=\lambda I$, then
$$
 (Ku)(x)=-\mathrm i\sum_g r(g)u(g^{-1}x)
        =-\mathrm i\,\tr\Big(\sum_g\conj{r(g)}R(g)R(x)\Big)=-\mathrm i|D|\lambda u(x),
$$
where we replaced $g$ by $g^{-1}$ in the middle. Thus, $Qu=u$ if $\lambda\neq0$ and $Qu=0$ if
$\lambda=0$. Hence, $Q$ preserves $\Lambda_D$: it keeps the components with nonzero eigenvalue
and removes the component with eigenvalue zero.
A signed unit survives in just one eigenspace by integrality, as the squared norms of its
components are integers with sum one. As its degree is nonzero,
$Q$ retains it precisely when it pairs nontrivially with $r$.

\textbf{Step 3.} The signed units in $\im Q$ pairing nontrivially with $B_{i,-j}$ or $B_{ij}$
have labels $(i,0)$ or $(i,j)$. Fix $i\in \mathcal S,j\in \mathcal T$ and set $m=|\mathcal T|$. Directly from \eref{triple}, we get that
$$
 \ip{B_{i,-j}}r=mc_i,\qquad \ip{B_{ij}}r=(m+1)c_i .
$$
Here we use that $\sum_kc_k=0$ and that $-j\notin \mathcal T$ and $-i\notin \mathcal S$.
Consider a signed unit in $\im Q$ pairing nontrivially with either
rectangle. It meets $\VV$ as $r$ is supported on $\VV^D$.
Choose its sign as in Lemma \ref{lem mode}, calling $(a,b)$ its
label. By adjointness, its pairing with $B_{kl}$ is the coefficient
of $F_{ab}$ in $(1-\alpha_k)(1-\beta_l)$, as $QE_D=0$. Here we use \eref{v2 adj}. This
coefficient is nonzero only for the four labels $(0,0)$, $(k,0)$, $(0,l)$ and $(k,l)$.
The labels $(0,b)$ all cancel in $r$ by the zero sum. In fact, for such a label the pairing
with $B_{kl}-\conj{B_{kl}}$ does not depend on $k$, and so the pairing with $r$ is a multiple
of $\sum_kc_k$. Such a unit is not in $\im Q$.
A unit with label $(i,-j)$ is not in $\im Q$
either, as the mode $F_{i,-j}$ does not occur in the rectangle $(1-\alpha_k)(1-\beta_l)$ or in
its transpose for any $k\in \mathcal S$ and $l\in \mathcal T$. Thus, only
$(i,0)$ is possible for $B_{i,-j}$, and only $(i,0),(i,j)$ for
$B_{ij}$. By Lemma \ref{lem mode}, there is at most one unit for each label. A unit with label
$(i,0)$ pairs to $-1$ with both rectangles and to $-mc_i$ with $r$. A unit with label $(i,j)$
pairs to $1$ with $B_{ij}$ and to $c_i$ with $r$.

\textbf{Step 4.} The units $Z_{ij}$ exist and \eref{rectangle} holds. The lists of Step 3 exhaust the respective projections. In fact, the vectors $QB_{i,-j}$ and $QB_{ij}$
lie in $\Lambda_D$ and have squared norm at most three. After removing
all unit components present, any nonzero remainder has squared norm
at most three and hence pairs with a signed unit, by the cancellation argument at the beginning
of the section. That unit must lie
in $\im Q$ and be perpendicular to the removed units. It then pairs nontrivially with the
rectangle, and so its label is in the list. This is a contradiction.
Now $QB_{i,-j}$ pairs to $mc_i\neq0$
with $r$, and so it is not zero. Hence, the unit with label $(i,0)$ exists. We call it
$Z_{i0}$. Then $QB_{ij}+Z_{i0}$ pairs to $c_i\neq0$ with $r$, and so the unit with label
$(i,j)$ exists. We call it $Z_{ij}$. We obtain that
$$
 Z_{i0}=-QB_{i,-j},\qquad QB_{ij}=-Z_{i0}+Z_{ij},\qquad
 Z_{0j}=-(I-Q)B_{ij}. \eqn{read}
$$
Here the third equation defines $Z_{0j}$.
The last vector has squared norm $3-2=1$ and values $F_{0j}$ on
$\VV$, and hence is independent of $i$ by Lemma \ref{lem mode}. Transpose supplies the other
boundary units, with indices in $-\mathcal S$ and $-\mathcal T$. Distinct labels give orthogonal units as their
modes are distinct even up to sign on $\VV$. Now let $k,l\neq0$ be arbitrary. Then
$B_{kl}+Z_{k0}+Z_{0l}$ has squared norm $3+2-4=1$ by adjointness
and restricts to $F_{kl}$. We call it $Z_{kl}$, in agreement with the units already found by
Lemma \ref{lem mode}. This completes the grid and proves \eref{rectangle}.

\textbf{Step 5.} The orthogonal complement of the grid vanishes on $\VV$. The rectangles $(1-\alpha_i)(1-\beta_j)$ form a basis of the functions on $\VV$
by their distinct mixed terms and dimension. Let $u\in\ZZ_D$ be orthogonal to all $Z_{ij}$. By
\eref{rectangle} and \eref{v2 adj}, $u|_\VV$ is orthogonal to all the rectangles. Hence, the
orthogonal
complement vanishes there by adjointness. If instead $u\in\ZZ_D$
vanishes there, then the coefficients $z_{ij}=\ip u{Z_{ij}}$ satisfy
$$
 z_{ij}=z_{i0}+z_{0j}-z_{00} \eqn{additive}
$$
by pairing $u$ with \eref{rectangle}.
\end{proof}

Later we use only the grid, the relation \eref{additive} and the following rigidity property.

\begin{corollaryn}\label{cor grid}
Let $Z,Z'$ be distinct entries in the same row or column of the grid
and let $\delta\in\{1,-1\}$. If $u\in\Lambda_D$ has squared norm two
and $u|_\VV=\delta(Z-Z')|_\VV$, then $u=\delta(Z-Z')$.
\end{corollaryn}

\begin{proof}[\textbf{Proof.}]
After transposing the array if necessary, write
$v=\delta(Z-Z')=Z_{ij}-Z_{ik}$ and let $s$ be the number of rows.
Set $w=u-v$ and $t=\ip vw$. Then $w$ vanishes on $\VV$.
By \eref{additive}, the difference $w_{aj}-w_{ak}=t$ is the same
in every row, where $w_{aj}=\ip w{Z_{aj}}$. Since $\nm u^2=\nm v^2=2$, we have
$\nm w^2=-2t$. Thus,
$$
 -2t=\nm w^2\geq\sum_a(w_{aj}^2+w_{ak}^2)\geq s|t|.
$$
The last inequality uses integral coefficients: two integers with difference $t$ have squares
adding up to at least $|t|$. As $s\geq3$, this
forces $t=0$ and $w=0$.
\end{proof}

\section{Local columns and their differences}\label{sec local}

We apply Theorem \ref{thm grid} in a maximal subgroup and in $G$.
The two choices of skew matrix need not be related. We compare
the grids by transporting differences of columns and using
Corollary \ref{cor grid}.

\subsection{Individual units}
Let $D$ be a group of odd order. As in \eref{hom}, every central
element of the group algebra of $D$ splits virtual traces orthogonally
and integrally by eigenvalue. A signed unit $U$ survives in just one
eigenspace. We use $H_R(U)$ as defined
in \eref{refine}, now for any signed unit. In its $c$-eigenspace,
every trace $v$ satisfies $\ip vU=c\,d(v)$. Taking $v=U$ on the
surviving space gives $1=c\,d(U)$. All other eigenvalues vanish by
orthogonality. Write $d=d(U)$. In the regular action,
$dH_R(U)$ is consequently a projection with trace function
$\tr(dH_R(U)R(g))=dU(g)$. In particular, $d=1$ gives a linear mode.
We say that a signed unit is \textbf{positive} if $d>0$. Thus, the positive units are the
irreducible characters, and $dH_R(U)$ is the corresponding central idempotent.

For each conjugacy class $C$ of $D$, choose $x_C\in C$. The class sum
of $C$ acts by a single scalar on the projected action, as its trace
$dU$ also survives in only one eigenspace. The scalar $|C|U(x_C)/d$
is an algebraic integer, since it is an eigenvalue of the integer
matrix of the class sum in the regular action. Thus,
$|D|/d=\sum_C(|C|U(x_C)/d)\conj{U(x_C)}$ is integral.
On the center, $|U|=|d|$, and so $d^2\leq |D:Z(D)|$.

\begin{lemman}\label{lem trace}
If an automorphism $a$ of $D$ has prime order $r$ with $r\nmid |D|$,
then it fixes at most $|C_D(a)|$ positive units.
\end{lemman}

\begin{proof}[\textbf{Proof.}]
For distinct fixed positive units $U_i$, set $v_x=(U_i(x))_i$. Then $v_{x^a}=v_x$, and the
orbits of $a$ on $D$ have length $1$ or $r$.
Modulo a prime above $r$ in the ring of algebraic integers, summing on orbits gives
$$
 |D|I=\sum_{x\in D}v_xv_x^*\equiv\sum_{x\in C_D(a)}v_xv_x^* .
$$
The left side has full rank after reduction, as $r$ does not divide $|D|$. The right side has
rank at most $|C_D(a)|$, and the result follows.
\end{proof}

\subsection{Local columns}
We work inside $M=K\rtimes A$, where $K=M'$,
$(|K|,e)=1$, $B\leq K$ and $C_K(a)=B$ for every $a\in A^\#$.
These are the local hypotheses of Section \ref{sec partners}.
For this calculation, $A,B$ need only be abelian, of coprime
orders $e,p>1$, respectively. The indices run over their dual groups, with $0$
denoting the trivial mode. Set $W=A\times B$.

\begin{propositionn}\label{prop local}
There are positive units $\mu_{ij}$ of $M$, signs $\varepsilon_j$ and
distinct positive units $\eta_j$ of $K$ such that
$$
 \begin{aligned}
 \mu_{ij}(ab)&=\varepsilon_j\alpha_i(a)\beta_j(b)
       &&(a\in A^\#,\ b\in B),\\
 \res_K^M\mu_{ij}&=\eta_j,\qquad
 \ind_K^M\eta_j=\mu_j=\sum_i\mu_{ij},\qquad
 d(\eta_j)\equiv\varepsilon_j\pmod e .
 \end{aligned} \eqn{local}
$$
We have $\eta_0=E_K$. The $\eta_j$ are fixed by $A$. All other positive
units of $K$ have trivial stabilizer in $A$.
\end{propositionn}

\begin{proof}[\textbf{Proof.}]
The larger set $A^\# B$ is TI in $M$ with normalizer $W$.
In fact, if $ab$ is conjugated back into the set, then its $A$-part
$a$ is unchanged by coprimality and reduction modulo $K$, as $M/K$ is abelian. The
conjugator lies in $C_M(a)=W$. Thus, $\VV$ also has this property.
We apply Theorem \ref{thm grid} in $M$, interchanging the factors
of $W$ if necessary. Index the resulting grid $Z^M$ by
$\alpha_i\beta_j$ in the original order. With
$\widetilde\alpha_i$ lifted from $M/K$, uniqueness and
Corollary \ref{cor grid} give
$$
 Z^M_{ij}=\widetilde\alpha_i Z^M_{0j},\qquad
 Z^M_{ij}-Z^M_{0j}=\ind_W^M((\alpha_i-1)\beta_j). \eqn{locdiff}
$$
In fact, twisting preserves signed units, and so $\widetilde\alpha_iZ^M_{0j}$ is a signed unit
with values $F_{ij}$ on $\VV$. For $i\neq0$, the function $(\alpha_i-1)\beta_j$ is supported on
$A^\#B$. Hence, the induction
has squared norm two by TI and the indicated values on $\VV$.
For $a\neq1$, choose $i$ with $\alpha_i(a)\neq1$ and cancel
$\alpha_i(a)-1$ at $ab$ in the two equations of \eref{locdiff} to obtain that
$Z^M_{0j}(ab)=\beta_j(b)$ for all $b\in B$.
Choose $\varepsilon_j$ making $\mu_{ij}=\varepsilon_j Z^M_{ij}$ positive
throughout the column. This is possible as the degree does not depend on $i$. Their
restrictions to $K$ agree, say with
$\eta_j$. Since $\sum_i\widetilde\alpha_i=e\one_K$, we have
$\ind_K^M\eta_j=\sum_i\mu_{ij}$, and so $\ip{\eta_j}{\eta_k}=\delta_{jk}$
by adjointness. Thus, the $\eta_j$ are distinct positive units of $K$. On $A$, the difference
$\mu_{0j}-\varepsilon_j$ is supported
at $1$. Its inner product with the principal mode of $A$ is the integer
$(d(\eta_j)-\varepsilon_j)/e$, which gives the degree congruence by averaging.
We apply Lemma \ref{lem trace} to a prime order power of any $a\in A^\#$. It fixes at most
$|C_K(a)|=p$ positive units of $K$.
The $p$ fixed units $\eta_j$ exhaust its bound.
\end{proof}

\subsection{Transfer between the two grids}
Take $W$ cyclic as in Type P. We write $\Gamma_j=\sum_i Z_{ij}$ for the
global columns, where $Z_{ij}$ is the grid of $G$. Section \ref{sec partners} gives the
transport hypotheses
on $\Delta=\Delta(M)$ with $B^\#\subseteq\Delta\subseteq K^\#$.
They extend to $\Delta_0=\Delta_0(M)=\Delta(M)\cup\VV^M$. In fact, mixed elements have nontrivial
$|A|$-part and cannot fuse into $K$. By TI, their fusion is
controlled by $W$ and their centralizers are $W$ up to conjugacy.
As $W\leq C_M(b)$ for $b\in B^\#$, no new prime enters $\pi$.
Take trivial complements on the added classes. Thus, $\tau_\Delta$
is the restriction of $\tau_{\Delta_0}$ and its support misses
$\VV^G$. Moreover, $\tau_{\Delta_0}f$ agrees with $f$ on $\VV$.

For Type II, set $P=H_M\lhd M$, so that $B\leq P\leq K$. For $j\neq0$,
averaging on $P$ acts by a scalar projection on the action with trace
$d(\mu_{ij})\mu_{ij}$. It is zero by the different values on $ab$
and $a$ for suitable $b\in B$. Thus, the sum of $\mu_{ij}$ over every coset of $P$ is zero. If
$t\in K$ has $C_P(t)=1$, then
$tP$ is a single $P$-orbit under conjugation, and so $\eta_j(t)=0$ by averaging.
This proves support in $\Delta\cup\{1\}$ on $K$.
The other types have $\Delta=K^\#$.

For distinct nonzero $j,k$ with equal degrees, \eref{local} gives
$\varepsilon_j=\varepsilon_k$. The difference $\mu_{ij}-\mu_{ik}$ vanishes at
$1$ and on $A^\#$. Every element outside $K$ is conjugate into
$A^\# B$ by the coset argument in Proposition \ref{prop dade}, applied
to $aK$ with $C_K(a)=B$. Thus, the difference is supported on $\Delta_0$.
Its image under $\tau_{\Delta_0}$ lies in $\Lambda_G$, has squared norm two and the prescribed
values $\varepsilon_j(F_{ij}-F_{ik})$ on $\VV$.
Corollary \ref{cor grid} and summation over $i$ give
$$
 \tau_{\Delta_0}(\mu_{ij}-\mu_{ik})=\varepsilon_j(Z_{ij}-Z_{ik}),
 \qquad
 \tau_\Delta(\mu_j-\mu_k)=\varepsilon_j(\Gamma_j-\Gamma_k). \eqn{transfer}
$$
In particular, this holds for $k=-j$ by transposition. Interchanging the
factors of $W$ gives the corresponding row assertion for the partner.

\section{Deleting a pair of conjugate characters}\label{sec centre}

We return to the supported isometry of Section \ref{sec transport}.
The divisibility argument below
plays the role of the congruences in \cite[Lemmas 7--10]{Si}.
Here the centralizer complements $R(x)$ enter the fixed point
count even when $H^\#$ is not TI. In this section, we prove Theorem \ref{thm A} and
Corollary \ref{cor B}.

Let $L=H\rtimes A\leq G$ where $H$ is a normal Hall subgroup of $L$, and let
$Z\leq Z(H)$ be normal in $L$. Write $h=|H|$, $e=|A|>1$,
$t=|H:Z|$. Assume that $L$ controls $G$-fusion in $H^\#$ and that
\eref{dadehyp} holds for $M=L$ and $\Delta=H^\#$. Let $\tau$ be the
isometry of Proposition \ref{prop dade} for these data. We write
$\mathcal A$ for the union of the sets $(xR(x))^G$ for $x\in H^\#$.
Its relative size is $(h-1)/(eh)$, as $\tau$ takes
$\one_{H^\#}$ to $\one_{\mathcal A}$.
We use $\widetilde\tau$ of Section \ref{sec transport} on the full lattice.

The plan is as follows. Let $\chi$ be as in Theorem \ref{thm A} and
$\sigma=\tau(\chi-\conj\chi)$. Then $\sigma=\Psi-\conj\Psi$ for a signed unit $\Psi$, and we
want to show that $\ip{\tau f}\Psi=\ip f\chi$ for all supported $f$. By adjointness, this means
that the function $F=\res_H^L\widetilde\tau^*\Psi$ on $H$ agrees with $\chi|_H$ up to a multiple
of $I_H$. By Lemma \ref{lem single}, the nonprincipal Fourier coefficients of $F|_Z$ are
divisible by $t$, and a norm inequality using $\sqrt h-\sqrt t>e$ then leaves no room for an
error term.

\begin{lemman}\label{lem single}
Assume that the signed unit $\Psi$
is real on $(zR(z))^G$ for each $z\in Z^\#$. Set
$f=\res_Z^L\widetilde\tau^*\Psi$. Then for every nonprincipal Fourier
mode $\lambda$ of $Z$, we have
$$
 b_\lambda=\ip f\lambda
 =\ip{\widetilde\tau\ind_Z^L\lambda}\Psi\ \in t\Z .
 \eqn{div}
$$
\end{lemman}

\begin{proof}[\textbf{Proof.}]
\textbf{Step 1.} The function $f$ is integral, $A$-invariant and symmetric.
The adjoint of \eref{inclusion} is integral, as induction and
restriction are adjoints and the adjoint of lifting takes the trace on
the fixed space of the kernel. Thus, $f$ is integral and $A$-invariant, the latter as it is
the restriction of a class function of $L$.
It is real on $Z^\#$ as the cancellation in
\eref{inclusion} reduces \eref{localadj} there to the average over
$zR(z)$. Here we use that $z\in Z^\#$ lies in $\Delta=H^\#$ and centralizes $\Delta$. At $1$,
its value is the degree of a lattice vector. Thus, $f$
is symmetric. In particular, $b_\lambda$ is an integer with $b_{\conj\lambda}=b_\lambda$, and
$b_\lambda$ is constant on $A$-orbits of modes.

\textbf{Step 2.} We prove a congruence modulo $h$.
We write $\mathcal O$ for the ring of algebraic integers. We show
that for $z,w\in Z$,
$$
 \sum_{y\in z^A}\bigl(f(wy)-f(wy^{-1})\bigr)
       \in h\mathcal O . \eqn{single}
$$
We may assume that $z\neq1$.
Set $C=(zR(z))^G$ and let $D$ be the set of all $\pi'$-elements
of $G$, including $1$. Both sets are invariant under conjugation in $G$. Since $\Psi$ is real
on $C$, the sums over
$C$ and $C^{-1}$ act by the same scalar on the action of trace
$d(\Psi)\Psi$. Multiplying by the action of $w$ and taking traces, we get that
$$
 \sum_{g\in C}\bigl(\Psi(wg)-\Psi(wg^{-1})\bigr)=0 .
$$

For every nonempty $S\subseteq H^\#$, the elements fixed under
conjugation by all of $S$ satisfy
$$
 D\cap C_G(S)=R_S,\qquad
 C\cap C_G(S)=\bigsqcup_{y\in z^A}yR_S. \eqn{fixedset}
$$
The first assertion is the normal Hall property in \eref{dadehyp}: a $\pi'$-element of
$C_G(x)$ lies in $R(x)$.
For the second, take $g\in C\cap C_G(S)$ and $x\in S$. Its $\pi$-part
is conjugate to $z$. The image $y$ of the $\pi$-part of $g$ in $C_G(x)/R(x)\simeq C_L(x)$
has order $|z|$, as $R(x)$ is a $\pi'$-group. Thus, $y\in H$
as $H$ is a normal Hall subgroup of $L$. The coset argument in
Proposition \ref{prop dade} shows that the $\pi$-part is conjugate
to $y$ by $R(x)$. Thus, $y\in z^A$ by fusion and centrality in $H$.
The $\pi'$-part of $g$ belongs to $R(x)$, and so $y^{-1}g$ is in $R(x)$
and centralizes $S$, which gives $y^{-1}g\in R_S$ by the first assertion. Conversely, $y$
normalizes
$R_S$ as $y\in Z(H)$. Every element of $yR_S$ is conjugate into
$yC_{R_S}(y)\subseteq yR(y)$, and all centralize $S$. The cosets
are disjoint as $H\cap R_S=1$.

Let $m=\varphi(h)$, where $\varphi$ is Euler's totient function. On the $H$-set
$C\times D^{m-1}$, on which $H$ acts by conjugation, we use the weight
$\Psi(wg)-\Psi(wg^{-1})$
on first coordinate $g$. Its total is zero by the displayed identity above. It is constant on
$H$-orbits as $w\in Z(H)$, and so the free orbits contribute a
multiple of $h$ in $\mathcal O$. Hence, the points fixed by some element of $H^\#$ also
contribute a multiple of $h$. By inclusion-exclusion over the
nonidentity stabilizing elements and \eref{fixedset}, we obtain that
$$
 \sum_{\varnothing\neq S\subseteq H^\#}(-1)^{|S|+1}|R_S|^{m-1}
 \sum_{y\in z^A}\sum_{v\in R_S}
     \bigl(\Psi(wyv)-\Psi(wy^{-1}v)\bigr)\in h\mathcal O .
$$
Here the points fixed by all of $S$ form the set $(C\cap C_G(S))\times R_S^{m-1}$, and
$(yR_S)^{-1}=y^{-1}R_S$. For $b\in Z(H)$, the average of
$\Psi(bv)$ over $R_S$ is an algebraic integer. It is a signed
trace on the $R_S$-fixed space, which is preserved by $b$. Each
$|R_S|$ is prime to $h$, as every prime of $H$ belongs to $\pi$.
Thus, $|R_S|^m\equiv1\pmod h$ by the choice of $m$. Replacing
each inner sum times $|R_S|^{m-1}$ by its average modulo $h\mathcal O$
now gives \eref{single} by \eref{localadj}, also when $wy=1$.

\textbf{Step 3.} The coefficient $b_\lambda$ is divisible by $t$.
Define the matrix $N$ by $N_{wz}=\sum_{a\in A}
(f(w(z^a)^{-1})-f(wz^a))$ for $w,z\in Z$. By \eref{single}, $N/h$ has algebraic
integer entries, as the sum over $a\in A$ is a multiple of the sum over $z^A$. Set
$v(z)=\sum_{a\in A}(\lambda(z^a)-\conj\lambda(z^a))$.
The two mode orbits are disjoint by oddness, and so $v\neq0$. Since $v$
is $A$-invariant and skew under inversion, we have
$$
 (Nv)(w)=2e\sum_{z\in Z}f(wz^{-1})v(z)=2e|Z|b_\lambda v(w). \eqn{spectral}
$$
In fact, replacing $z^a$ by $z$ in the definition of $N$ gives
$(Nv)(w)=e\sum_z(f(wz^{-1})-f(wz))v(z)$, and replacing $z$ by $z^{-1}$ in the second term
gives the first equality. For the second equality, recall that the convolution of $f$ with a
mode $\mu$ of $Z$ is $|Z|\ip f\mu\mu$.
Note that all modes in $v$ have the same Fourier coefficient in $f$
by symmetry and invariance, as recorded in Step 1. Thus, $2e|Z|b_\lambda/h=2eb_\lambda/t$ is an
eigenvalue of the matrix $N/h$. Hence, it is a rational
algebraic integer, which gives \eref{div} as $(2e,t)=1$.
\end{proof}

\begin{theoremn}\label{thm delete}
Assume that $\sqrt h-\sqrt t>e$. Let $\chi$ be induced to $L$ from
a linear mode of $H/H'Z$ with $A$-orbit of length $e$, lifted to $H$.
Set $\sigma=\tau(\chi-\conj\chi)$ and
$$
 \Pi=\tfrac12(\sigma\otimes\sigma+J_G\sigma\otimes J_G\sigma),
 \qquad (v\otimes v)w=\ip wv v. \eqn{plane}
$$
Then $\Pi$ projects onto a pair of transpose axes. For $f,g\in\ZZ_L$
supported on $H^\#$, we have
$$
 \ip{(I-\Pi)\tau f}{(I-\Pi)\tau g}
 =\ip fg-\ip f\chi\ip g\chi-\ip f{\conj\chi}\ip g{\conj\chi}.
 \eqn{delete}
$$
\end{theoremn}

\begin{proof}[\textbf{Proof.}]
\textbf{Step 1.} The image of $\Pi$ is spanned by two transpose signed units.
Note that $\chi|_H$ is a sum of $e$ distinct modes, disjoint from their inverses.
Hence, $\chi$ is a positive unit by adjointness and $t\geq2e+1$, as $H/Z$ has at least $2e$
nonprincipal modes. Both $\chi$ and $\conj\chi$ vanish outside $H$ and have degree $e$, and so
$\chi-\conj\chi$ is supported on $H^\#$.
The skew vector $\sigma$ has squared norm two and is orthogonal to $E_G$. As transpose
exchanges the sign spaces, we have $\sigma_-=-\conj{\sigma_+}$. Its two components
have equal norm, and so $\Psi=\sigma_+$ is a signed unit,
$\sigma=\Psi-\conj\Psi$ and $J_G\sigma=\Psi+\conj\Psi$
by \eref{orient}. The vectors $\Psi$ and $\conj\Psi$ are orthogonal, as they lie in different
sign spaces. Thus, $\sigma$ and $J_G\sigma$ are orthogonal of squared norm two, and
$$
 \Pi=\Psi\otimes\Psi+\conj\Psi\otimes\conj\Psi
$$
is the projection onto the plane spanned by the transpose axes $\Psi$ and $\conj\Psi$.
It remains to prove \eref{oneaxis} below for $\Psi$ or for $-\conj\Psi$. Both choices give the
same $\sigma$ and the same $\Pi$.

\textbf{Step 2.} We determine the skew part of the local shadow
$F=\res_H^L\widetilde\tau^*\Psi$ of $\Psi$ and bound its size. For $v\in\ZZ_H$ of degree
zero, $\ind_H^L v$ is supported on $H^\#$ and its squared norm is
at most $e\nm v^2$ by restriction, as $\res_H^L\ind_H^Lv$ is the sum of the $e$ conjugates of
$v$ under $A$. Since $\widetilde\tau$ agrees with the isometry $\tau$ on supported vectors,
we get
$$
 |\ip Fv|\leq\sqrt e\,\nm v,\qquad
 \ip{F-\conj F}v=\ip{\sigma}{\tau\ind_H^L v}
                  =\ip{(\chi-\conj\chi)|_H}v .
$$
The second equality of pairings extends to all $v$ as both
skew vectors vanish at $1$. Hence,
$$
 F-\conj F=(\chi-\conj\chi)|_H .
$$
The first gives
$\sum_{x\in H^\#}|F(x)|^2\leq eh$ by projecting off $I_H$, that is, by taking for $v$ the
function which agrees with $F$ on $H^\#$ and vanishes at $1$.

\textbf{Step 3.} Up to a multiple of $I_H$, the function $F$ is constant on $Z$.
Since $\chi$ kills $Z$, the vector $\chi-\conj\chi$ vanishes on $Z^\#$. Thus,
$\sigma=\Psi-\conj\Psi$ vanishes on $(zR(z))^G$, and $\Psi$ is real on every $(zR(z))^G$ for
$z\in Z^\#$. By Lemma \ref{lem single}, the nonprincipal coefficients
of $F|_Z$ are multiples of $t$. The squared difference of any two
is at most $2eh/|Z|=2et<t^2$ by the Cauchy-Schwarz inequality off $1$. In fact, the difference
of two modes vanishes at $1$ and has squared norm two on $Z$, and the sum of $|F|^2$ over
$Z^\#$ is at most $eh$ by Step 2. Here $2e<t$ by Step 1.
Hence, they all equal $kt$ for some integer $k$.
As $I_H|_Z=tI_Z$ and $I_Z$ is the sum of all modes of $Z$, we see that $U=F-kI_H$ is constant
on $Z$.

\textbf{Step 4.} The error term vanishes. Write $U=\chi|_H+V$. Then $V$ is symmetric and integral, as $U-\conj U=F-\conj F$.
By $A$-invariance, the two orbits in $U$ have coefficients $a,a-1$. This means that $U$ has
coefficient $a$ at each of the $e$ modes of $\chi|_H$ and $a-1$ at each of their inverses.
Replacing $\Psi$ by $-\conj\Psi$ replaces $U$ by $-\conj U$, and hence
$a$ by $1-a$. Take $a\geq1$. Then $\ip V{\chi|_H}=e(a-1)\geq0$, and so
$\nm U^2\geq e+\nm V^2$. Note that $U=F$ on $H^\#$.
Using Step 2 and constancy of $V$ on $Z$, we obtain that
$$
 h(e+\nm V^2)\leq h\nm U^2\leq eh+|U(1)|^2,\qquad
 \sqrt h\,\nm V\leq |U(1)|\leq e+\sqrt t\,\nm V.
$$
Here $U(1)=e+V(1)$, and $|Z||V(1)|^2\leq h\nm V^2$ as $V$ is constant on $Z$.
Thus, $(\sqrt h-\sqrt t)\nm V\leq e$, which gives $\nm V<1$ by hypothesis. Since $\nm V^2$ is
an integer, we get $V=0$.

\textbf{Step 5.} The identity \eref{delete} holds. We have shown that $F=\chi|_H+kI_H$. Let $f\in\ZZ_L$ be supported on $H^\#$.
Taking $v=f|_H/e$ gives
$\ind_H^L v=f$ and
$$
 \ip{\tau f}\Psi=\ip Uv=\ip f\chi. \eqn{oneaxis}
$$
Here $\ip{\tau f}\Psi=\ip vF$ by adjointness, $\ip v{I_H}=v(1)=0$ and
$\ip v{\chi|_H}=\ip{\ind_H^Lv}\chi$.
Transposing gives the other coordinate, that is, $\ip{\tau f}{\conj\Psi}=\ip f{\conj\chi}$.
As $\tau$ is an isometry and $\Pi$ is the projection onto the span of $\Psi$ and $\conj\Psi$,
this proves \eref{delete}.
\end{proof}

Theorem \ref{thm A} is the case $f=g$ of Theorem \ref{thm delete}. In the rest of this
section, $\Psi$ denotes the signed unit for which \eref{oneaxis} holds.

\begin{corollaryn}\label{cor mass}
In Theorem \ref{thm delete}, set $\rho=\ind_H^L E_H$ and
$Y=(I-\Pi)\tau(\rho-\chi)$. Then $Y$ is symmetric and integral
with principal coefficient one, and
$$
 \nm Y^2=e,\qquad \nm{Y-e\one_{\mathcal A}}^2=e/h. \eqn{massY}
$$
For $\Xi\supseteq\operatorname{supp}(Y_+-\conj{Y_+})$, we have
$$
 e/h\geq 1-(h-1)/(eh)-|\Xi|/|G|. \eqn{masslower}
$$
If $f\in\Lambda_G$ vanishes on $\mathcal A$ and $\nm f^2<h/e$,
then $\ip Yf=0$. If also $f+\xi$ is symmetric for a nonprincipal
signed unit $\xi$, then $\ip Y\xi\equiv\ip f{E_G}\pmod2$.
\end{corollaryn}

\begin{proof}[\textbf{Proof.}]
Note that $\rho-\chi$ is supported on $H^\#$, as $\rho$ and $\chi$ vanish outside $H$ and have
degree $e$. We have $\rho\perp\chi,\conj\chi$ and $\nm\rho^2=e$ by adjointness. By
\eref{oneaxis} and its transpose, we get that
$$
 Y=\tau(\rho-\chi)+\Psi .
$$
Thus, $Y$ is integral, and $Y-\conj Y=-\sigma+\Psi-\conj\Psi=0$.
Deletion kills the skew difference and preserves the principal
coefficient, which is $\ip{\rho-\chi}{E_L}=1$. As $\rho\perp\chi,\conj\chi$, \eref{delete} gives
$\nm Y^2=\nm{\rho-\chi}^2-1=e$ and $\ip Y{\tau g}=\ip\rho g$ on $H^\#$-supported
vectors. For $g=\rho-I_L/h=e\one_{H^\#}$, we have $\tau g=e\one_{\mathcal A}$ and
$\ip\rho g=\nm g^2=e-e/h$. Expanding the square, we get
$\nm{Y-e\one_{\mathcal A}}^2=e-2(e-e/h)+(e-e/h)$, which proves \eref{massY}. It determines $Y$
uniquely among integral vectors as $t>2e$, $|Z|\geq3$ and thus $\sqrt{e/h}<1/2$.

For \eref{masslower}, write $Y=E_G+Y_++\conj{Y_+}$, which holds as $Y$ is symmetric with
principal coefficient one.
Off $\Xi$, we have $Y=1+2Y_+\neq0$ by algebraic integrality, as $-1/2$ is not an algebraic
integer.
The complement of $\mathcal A$ is a union of generator sets by the
$\pi$-part description. We apply Lemma \ref{lem cyclic} on those meeting
$G\setminus\Xi$. On each of them, $Y$ does not vanish identically, and so the average of
$|Y|^2$ is at least one. Thus, the sum of $|Y|^2$ over the complement of $\mathcal A$ is at
least $|G|-|\mathcal A|-|\Xi|$. As $Y-e\one_{\mathcal A}$ agrees with $Y$ there,
\eref{massY} gives \eref{masslower}. Lastly, $\ip Yf=\ip{Y-e\one_{\mathcal A}}f$ as $f$
vanishes on $\mathcal A$, and
$|\ip Yf|^2\leq(e/h)\nm f^2<1$ gives zero by integrality. In
$\ip Y{f+\xi}$, the two signs contribute equal integers. In fact, both vectors are symmetric,
and so their components in the two sign spaces are transposes of each other. Hence,
$\ip Y{f+\xi}\equiv\ip{f+\xi}{E_G}=\ip f{E_G}$ modulo $2$, and $\ip Yf=0$.
\end{proof}

Corollary \ref{cor B} is contained in Corollary \ref{cor mass}.

\subsection{The Frobenius case and coherence}
We record how the projection argument gives the isometric extension
in \cite[(12.6)]{PF}. In this application, coherence means that the
isometry on degree-zero combinations of the indicated inductions
extends to their integral span.
Let $H$ be nilpotent with $A$ free on $H^\#$ and let $1<Z<H$ be central
and $A$-invariant. Then coprime lifting gives freeness off the identity
on $H/Z$ and its Frattini quotient, and hence on nonprincipal modes
there. Any such mode supplies $\chi$, as $|Z|,t\geq2e+1$ give
$\sqrt h-\sqrt t\geq2e+1-\sqrt{2e+1}>e$.

Under the hypotheses of \cite[(12.6)]{PF},
Lemma \ref{lem trace} applied to prime order
elements gives free orbits of nonprincipal positive units of $H$,
and so their distinct inductions are orthonormal. Positive units are
irreducible traces by \eref{hom} and the cancellation argument of
Section \ref{sec grid}.

For nonabelian $H$, take $Z=Z(H)$. Then $H'Z<H$ as $H/Z$
is nontrivial and nilpotent. For $v\in\Lambda_L$ supported on
$H$, $c=d(v)/e=\ip{\res_A^L v}{E_A}$ is integral and
$v\mapsto\tau(v-c\chi)+c\Psi$ is isometric by \eref{oneaxis}.
For abelian $H$, the inductions have equal degree. Differences from
a fixed one generate their degree-zero sublattice. The images have
degree zero and squared norm two, and hence are differences of positive
units by cancellation. Pairwise inner products one force a common
signed term (after $v-u,w-u$, all further differences contain $-u$).
Send the fixed induction to the negative of the common signed term
and the others to the remaining terms. For a single difference,
either choice of the common term works.

\section{Type V from one pair of columns}\label{sec five}

One pair of columns on the Type V side determines $Y$ in
Corollary \ref{cor mass}. We exclude Type V by bounding the support
of the corresponding differences on the other side.

Assume that $L=H\rtimes A$ is of Type V with Type II partner
$T=(Q\rtimes V)\rtimes B$.
Here $H=H_L=L'$ is a nilpotent Hall subgroup of $L$, $T'=Q\rtimes V$ with $Q=H_T$,
$C_H(a)=B\leq H'$ for $a\in A^\#$ and $C_{T'}(b')=A\leq Q$
for $b'\in B^\#$. Write $h=|H|$, $e=|A|$, $p=|B|$.
Only $p$ needs to be prime. By Section \ref{sec partners}, $V$ is
nontrivial abelian and has a subgroup $V_0$ acting freely on
$Q^\#$ with $m=|V_0|\geq\sqrt v$, where $v=|V|$.
We draw all grids with $A$ indexing rows and $B$ indexing columns.
We distinguish the positive units of $L'$ and $T'$ in Proposition
\ref{prop local} by writing $\eta^{(L)}_j$ and $\eta^{(T)}_i$, respectively.

\begin{lemman}\label{lem bad}
For $i\neq0$, consider the positive unit $\eta^{(T)}_i$ of $T'=Q\rtimes V$
corresponding to local column $i$ of $T$, that is, row $i$ of the common grid.
Then there is a subgroup $D_i=D_{-i}\leq V$ with $D_i\cap V_0=1$ such that
$\eta^{(T)}_i$ vanishes outside $QD_i$. If
$\vartheta=|V\setminus\bigcup_{i\neq0}D_i|/v$, then $e\vartheta\geq3/2$.
\end{lemman}

\begin{proof}[\textbf{Proof.}]
Let $L_i$ be the stabilizer of $\eta^{(T)}_i$ under multiplication by
Fourier modes of $V$, lifted to $T'$, and let $D_i$ be its annihilator
in $V$. Complex conjugation gives $D_{-i}=D_i$. Average
$|\eta^{(T)}_i|^2$ on each coset $Qx$ to get a function on $V$.
Its Fourier coefficient at $\lambda$ is
$\ip{\eta^{(T)}_i}{\lambda\eta^{(T)}_i}=\one_{L_i}(\lambda)$, as twisting
preserves positive units. Thus, the average on $Qx$ is
$\sum_{\lambda\in L_i}\lambda(x)=|L_i|\one_{D_i}(x)$.
A zero average gives vanishing on the whole coset.
For $x\in V_0^\#$, $C_Q(x)=1$, and so $\eta^{(T)}_i$ vanishes on
$Qx$ by Section \ref{sec local}. Hence, $D_i\cap V_0=1$.

There are at most $(e-1)/2$ distinct $D_i$, each of size at most
$v/m$ as $D_iV_0\leq V$. Their union misses $V_0^\#$.
Counting the missed elements and then the covered ones, and using
$v\leq m^2$, we get that
$$
 \vartheta\geq\max\left\{\frac{m-1}{m^2},1-\frac{e-1}{2m}\right\}.
$$
If $2m\leq e-1$, then $e\vartheta\geq(2m+1)(m-1)/m^2\geq14/9$ as $m\geq3$.
Otherwise, $2m\geq e+1$ and $e\vartheta\geq2e/(e+1)\geq3/2$.
\end{proof}

\begin{theoremn}\label{thm five}
Type V is impossible under the stated local hypotheses.
\end{theoremn}

\begin{proof}[\textbf{Proof.}]
Take $Z=Z(H)$ and $t=h/|Z|$. On the $L$ side, column $j$ consists
of $e$ units $\mu_{ij}$ restricting to $\eta^{(L)}_j$, with
$d_j=d(\eta^{(L)}_j)=\varepsilon_j+en_j$ by Proposition \ref{prop local}.
For $j\neq0$, $d_j=1$ would make $\mu_{0j}$ trivial on $L'=H$,
contrary to $\eta^{(L)}_j\neq\eta^{(L)}_0$. Thus, $n_j>0$ and $n_j$ is even
as $d_j$ and $e$ are odd. The degree bound on the center gives
$$
 t\geq d_j^2\geq(2e-1)^2>2e.
$$
Since $1<B\leq H'$ and $H$ is nilpotent, $1<Z<H$ and $H'Z<H$.
In fact, $H'Z=H$ would give $H''=H'$. For $a\in A^\#$ we have
$C_H(a)=B\leq H'$. Thus, $a$ fixes no nonzero vector on the Frattini
quotient of $H/Z$ or its dual by coprime lifting and duality.
Lift a nonprincipal mode of this quotient through $H/H'Z$ to $H$
and induce to get $\chi$ as in Theorem \ref{thm delete}.
Using $|Z|\geq3$ and projecting $I_H$ onto the orthonormal $\eta^{(L)}_j$
with coefficients $d_j$, we get
$$
 \sqrt h-\sqrt t\geq(\sqrt3-1)(2e-1)>e,\qquad
 h\geq1+(p-1)(2e-1)^2>2p(e^2-1). \eqn{smallmass}
$$
The last difference is $2(e-2)^2+1$ for $p=3$ and increases with $p$.

Section \ref{sec partners} gives \eref{dadehyp} on $H^\#$.
Apply Theorem \ref{thm delete} and take $Y$ as in Corollary \ref{cor mass}.
The deleted axes are spanned by signed units $\Psi,\conj\Psi$ with
$\Psi-\conj\Psi=\sigma=\tau(\chi-\conj\chi)$.
As the support of $\tau$ misses $\VV^G$ by Section \ref{sec local},
$\Psi$ is real on $\VV$. Every nonprincipal grid entry is nonreal
at a generator of $W$ by its Fourier values and oddness.
Thus, $\Psi,\conj\Psi$ are orthogonal to the grid and vanish on
$\VV$ by Theorem \ref{thm grid}.

Fix $j\neq0$ and set $D=(I-\Pi)\tau(\mu_j-d_j\chi)$.
Both terms are induced from $H$ with degree $ed_j$, so their
difference is supported on $H^\#$. The inducing units for
$\rho,\chi,\conj\chi,\mu_j$ lie in distinct $A$-orbits by oddness
and $d_j>1$. Thus, the four inductions are mutually orthogonal.
By \eref{oneaxis}, $D=\tau(\mu_j-d_j\chi)+d_j\Psi\in\Lambda_G$.
By \eref{delete}, the first two pairings below reduce to those
of $\mu_j$ with $\mu_j$ and $\rho$. Thus,
$$
 \nm D^2=e,\qquad \ip DY=0,\qquad
 D-\conj D=\varepsilon_j(\Gamma_j-\Gamma_{-j}).
$$
The last equality follows by canceling $d_j\sigma$ and applying
\eref{transfer} to $j,-j$.

For each $i$, the coefficients of $D$ at $Z_{ij}$ and $Z_{-i,-j}$
are integers differing by $\varepsilon_j$. Their squares sum to at
least one. These $e$ pairs exhaust $\nm D^2=e$, and so each pair
has just one nonzero coefficient and there are no others.
Both $D$ and $Y$ vanish on $\VV$, and hence satisfy \eref{additive}.
Since column zero of $D$ is empty, its coefficients are constant
down each column. Thus, $D=\varepsilon_j \Gamma_j$ or $-\varepsilon_j \Gamma_{-j}$.
As $Y$ is symmetric and $\ip DY=0$, we get that $Y\perp \Gamma_j$.

By \eref{additive}, $\ip Y{Z_{i0}-Z_{ij}}$ is independent of $i$.
Summing over $i$ gives $e\mid\ip Y{\Gamma_0}$ as $Y\perp \Gamma_j$.
This integer is odd as $Z_{00}=E_G$ has coefficient one
and the other terms occur in transpose pairs. Thus,
$$
 e\leq|\ip Y{\Gamma_0}|\leq\nm Y\,\nm{\Gamma_0}=e,
 \qquad Y=\Gamma_0 .
$$

Equality holds in Cauchy-Schwarz, with the sign fixed by the
principal coefficient. Each nonprincipal signed unit lies in
one sign space by integrality, and transpose exchanges the signs.
Thus, $Y_+-\conj{Y_+}$ is a sum of signed differences
$Z_{i0}-Z_{-i,0}$. In \eref{masslower} we may take
$\Xi=\bigcup_{i\neq0}\operatorname{supp}(Z_{i0}-Z_{-i,0})$.

By the row version of \eref{transfer}, these differences are,
up to sign, the images of $\mu^{(T)}_{0i}-\mu^{(T)}_{0,-i}$ on
$\Delta_0(T)$, with the indices in the local order for $T$.
The union of supports has the same relative size before and after
transfer, as its indicator is transported isometrically by \eref{pair}.
Outside $T'$, the local differences are supported on $\VV^T$
of relative size $(e-1)(p-1)/(ep)$. On $T'$ they are
$\eta^{(T)}_i-\eta^{(T)}_{-i}$. By Lemma \ref{lem bad} their supports there
cover at most a fraction $1-\vartheta$ of $T'$, of index $p$ in $T$.
Hence,
$$
 \frac{|\Xi|}{|G|}
 \leq\frac{(e-1)(p-1)}{ep}+\frac{1-\vartheta}{p}. \eqn{bad}
$$

By \eref{masslower} and \eref{bad}, we obtain that
$$
 \frac eh\geq\frac1{eh}+\frac{\vartheta-1/e}{p}
 \geq\frac1{eh}+\frac1{2ep},
$$
which gives $h\leq2p(e^2-1)$, contrary to \eref{smallmass}.
This proves \cite[(10.10)]{PF}.
\end{proof}

\section{The module for Types II, III and IV}\label{sec module}

On a chief factor of $P$, cyclicity of $B$ bounds the fixed space
of $A$ by a line. We obtain two possible actions to be distinguished
in Section \ref{sec field}.

Write $q=|A|$ and let $p$ be the characteristic of the factor. Take
$$
 M=K\rtimes A,\qquad K=M'=P\rtimes U,\qquad |A|=q\text{ prime}.
$$
Here $P$ and $U\neq1$ are nilpotent, $A$ normalizes $U$,
the three orders are pairwise coprime and odd, $C_K(a)=B\leq P$
is cyclic for $a\in A^\#$, $[P,U]\neq1$ and $[P,U']=1$.
These facts follow from Section \ref{sec partners}. We keep the
transport hypotheses of Section \ref{sec local} on $\Delta(M)$.
In Type II, $U$ is abelian and $C_P(U)=1$.

Choose $P_0\lhd M$ in $P$ so that $D=P/P_0$ is an elementary
abelian chief factor moved by $U$. In fact, $U$ moves some Sylow
factor of $P$, and hence its Frattini quotient by the basis theorem
and coprimality. By complete reducibility for $UA$, take an
irreducible quotient moved by $U$ and kill the other Sylow factors.

In Type II, every nonzero elementary abelian quotient $D$ of $P$
by an $M$-normal subgroup has $C_D(U)=1$ by coprime lifting.
The single orbit of weight lines below then gives irreducibility,
covering all choices in \cite[(9.4)]{PF}. Set
$$
 C=C_U(D),\qquad J_0=U/C,\qquad u=|J_0|,\qquad p=\operatorname{char}D .
$$
We distinguish the group $J_0$ from the operator $J_D$ of Section
\ref{sec p}. Here $J_0$ is nontrivial and abelian as $U'$ centralizes $P$.

\begin{lemman}\label{lem module}
We have $|D|=p^q$ and $|C_D(A)|=p$. The $p$-power Frobenius
has one of the following actions on the $q$ weights of $J_0$:
\begin{enumerate}[label=(\alph*)]
\item It fixes each weight. Then $D$ is the sum of $q$ lines $D_j$ over $\F_p$ permuted
transitively by $A$. The actions of $U$ on these lines have a common
order $a>1$ dividing $p-1$, and $u\leq a^{q-1}$.
\item It is transitive. Then $J_0$ acts freely on $D^\#$ and on the nonprincipal Fourier
modes of $D$.
\end{enumerate}
If $|B|$ is prime, then $|B|=p$ and $U$ centralizes $P_0$.
In Type II with $|B|$ prime, this gives $P_0=1$.
\end{lemman}

\begin{proof}[\textbf{Proof.}]
The action of $A$ on $U^\#$ is free, and hence also on $J_0^\#$ by
coprimality. Over a splitting field, the commuting matrices of $J_0$
are simultaneously diagonalizable as $p\nmid u$. Their nontrivial
weights have $A$-orbits of length $q$. In fact, a fixed weight kills
$[J_0,A]=J_0$. No trivial weight occurs, as $C_D(J_0)=0$ by
irreducibility or, in Type II, by coprime lifting.
Each orbit of weight spaces contributes the dimension of one
space to $\dim C_D(A)$, by summing translates. But $C_D(A)$
is the image of the cyclic group $B$ by coprime lifting.
Thus, it has dimension at most one, also after scalar extension.
Hence, there is one orbit of $q$ lines, giving $|D|=p^q$ and
$|C_D(A)|=p$. Any $UA$-submodule is a sum of weight spaces after
scalar extension, which also proves the assertion for Type II.

The $p$-power Frobenius commutes with the $q$-cycle on the weights.
Thus, it is a power of this cycle. As $q$ is prime, it fixes
each weight or acts transitively.

In the first case, the lines are defined over $\F_p$.
The weights have the same order $a\mid p-1$ by transitivity of $A$.
Their product is $A$-invariant, and hence trivial as $[J_0,A]=J_0$.
Thus, any $q-1$ weights already separate $J_0$, giving $u\leq a^{q-1}$.
In the second case, $p$th powering preserves the kernel. Thus, the
kernels coincide and are trivial by faithfulness. The reciprocal
weights on the dual have the same kernels.

If $|B|$ is prime, then $B$ maps isomorphically to $C_D(A)$ and
$C_{P_0}(A)=1$. On the Frattini quotient of each Sylow factor of
$P_0$, the action of $U$ still factors through an abelian group
because $[P,U']=1$. Any nontrivial $U$-weight there would again
give an orbit of length $q$ and a nonzero $A$-fixed vector, contrary
to coprime lifting. Thus, $U$ acts trivially on these quotients and
hence on $P_0$ by the basis theorem and coprime lifting. In Type II,
we use $C_P(U)=1$.
\end{proof}

\section{Two projections onto abelian quotients}\label{sec field}

We project an interior grid entry onto two abelian quotients.
Column and row differences determine differences of Fourier
coefficients. The bounds force both groups to act by all field
multipliers of norm one.

By Theorem \ref{thm five}, the partners have Types II--IV, with
at least one of Type II. Order the factors so that
$$
 S=(P\rtimes U)\rtimes A,\qquad T=(Q\rtimes V)\rtimes B,\qquad
 S\cap T=W=A\times B,\qquad |A|=q<p=|B|.
$$
Both orders are now prime. We use the notation of Section \ref{sec module}
for $S$, with $X=PC$, $C=C_U(P/P_0)$ and $u=|U:C|$.
For $T$, we write $Q_0,C_*,Y,v$ for the corresponding objects.
Here $Y$ denotes a subgroup. For a prime $s$, we write
$\Phi_s(r)=1+r+\cdots+r^{s-1}$.

\begin{lemman}\label{lem split}
We have $P=E\times P_0$ with $E=[P,U]\simeq P/P_0$, and
$X=P\times C$. There are $p-1$ distinct nonprincipal linear modes $\theta_j$
of $X$, killing $P_0C$, in pairwise disjoint $S$-orbits of length $u$,
such that
$$
 \mu_j=\ind_X^S\theta_j,\qquad
 \Gamma_j-\Gamma_k=\ind_X^G(\theta_j-\theta_k)\quad(j,k\neq0).
 \eqn{fieldtrans}
$$
The analogous statements hold for $T$ with rows in place of columns.
\end{lemman}

\begin{proof}[\textbf{Proof.}]
By Lemma \ref{lem module}, $[P_0,U]=1$ and $P/P_0$ is irreducible
with nontrivial $U$-action. Thus, $EP_0=P$ and $E$ centralizes $P_0$,
as $x$ and $x^t$ induce the same automorphism there for $x\in P$,
$t\in U$. Thus, $E'\leq E\cap P_0\leq Z(E)$. Commutation gives
a $U$-invariant bilinear map on $E/(E\cap P_0)\simeq P/P_0$ with
values in $E'$. The latter has exponent dividing $p$ as
$[x,y]^p=[x^p,y]=1$ in $E$.

Since $U$ fixes the values, only reciprocal weights can pair
nontrivially over a splitting field. No two weights in the single
$A$-orbit are reciprocal. Otherwise, inversion would preserve a set
of odd size without a fixed point. Thus, $E$ is abelian.
Now $[E,U]=E$ by coprime action, and so $C_E(U)=1$ by averaging.
In particular, $E\cap P_0=1$. This gives the direct
product. Consequently, $C=C_U(P)$ as required.

The dual of $P/P_0$ has an $A$-fixed line, as duality preserves
fixed dimensions for a cyclic action. Each nonzero vector there
has all weight components nonzero by transitivity, hence trivial
stabilizer in $U/C$. Two such vectors in one orbit agree, as the
unique transporter is $A$-fixed and $C_{U/C}(A)=1$.
Lift the $p-1$ modes to $X$. Each $S'$-orbit has length $u=|S':X|$.
Induction to $S'$ followed by restriction gives the orbit sum.
Thus, by adjointness the inductions are distinct $A$-fixed positive
units and exhaust the nonprincipal fixed units $\eta_j$ of
Proposition \ref{prop local}. Label the modes accordingly.
Inducing again gives $\mu_j$ by \eref{local}. Also,
$d(\eta_j)=u\equiv1\pmod q$ by freeness, so $\varepsilon_j=1$.

By Section \ref{sec partners}, $X^\#$ is TI with normalizer $S$
and lies in $\Delta(S)$. Since $X\lhd S$, the difference
$\mu_j-\mu_k$ is supported on $X^\#$. Here $C_G(x)\leq S$
gives $R(x)=1$, and so transport agrees with induction.
Thus, \eref{transfer} for these equal degrees and transitivity of
induction give the second equality of \eref{fieldtrans}.
\end{proof}

\subsection{Two orbits in a small quotient}
Set $\mathcal E(z)=|z|^2+\operatorname{Re}z$. For $\psi\in\Lambda_G$,
the sum of $\mathcal E(\psi)$ over any union of generator sets is
nonnegative by Lemma \ref{lem cyclic}. Write $X=E\times P_0\times C$
as in Lemma \ref{lem split}. If $P_0C=1$, take $K_0=1$ and $\ell=1$.
Otherwise, take $K_0\lhd P_0C$ of prime index $\ell$, possible by
nilpotence. Thus, $X/K_0$ is abelian of order $n=p^q\ell$.
The $\theta_j$ and their $S$-conjugates factor through $X/K_0$
as they kill $P_0C\lhd S$. We need no $S$-invariance of $K_0$.

For $\zeta=Z_{ij}$ with $i,j\neq0$, let $f=\zeta|_X$. Average on $K_0$-cosets
to get $\phi$ on $X/K_0$. Its Fourier coefficients $b_\lambda$ are
integers by adjointness to lifting. Convexity on cosets and the
nonnegative sum on $K_0^\#$ give
$$
 \begin{aligned}
 \frac1{|K_0|}\sum_{x\in X^\#}\mathcal E(f(x))
 &\geq\sum_{y\in(X/K_0)^\#}\mathcal E(\phi(y))\\
 &=\sum_{\{\lambda,\nu\},\ \lambda,\nu\neq1}(b_\lambda-b_\nu)^2
   +\sum_{\lambda\neq1}(b_1-b_\lambda)(b_1-b_\lambda+1).
 \end{aligned} \eqn{variance}
$$
The identity expands
$n\sum b_\lambda^2-(\sum b_\lambda)^2+nb_1-\sum b_\lambda$
using unordered pairs. The last sum in \eref{variance} is
nonnegative as each summand is a product of consecutive integers.

Pair \eref{fieldtrans} for $j,-j$ with $\zeta=Z_{ij}$. By orthonormality
and adjointness, $b_{\theta_j}-b_{\theta_{-j}}=1$.
Each coefficient is constant on the corresponding orbit of $u$
modes. In fact, $b_\lambda=\ip{\zeta|_X}{\infla_{X/K_0}^X\lambda}$,
and $\zeta|_X$ is $S$-invariant. The modes in these orbits all kill $K_0$.
Split the $n-1$ nonprincipal modes at the midpoint of the two
values. Each part contains at least $u$ modes. Thus, at least
$u(n-1-u)$ pairs contribute at least one each.
By TI the global contribution is the sum on $X^\#$ divided by
$|S|=qun|K_0|$. Hence,
$$
 \frac1{|G|}\sum_{x\in(X^\#)^G}\mathcal E(\zeta(x))
 \geq\frac1q\left(1-\frac{u+1}{n}\right). \eqn{fieldX}
$$
For $T$, the bound is $p^{-1}(1-(v+1)/n')$, $n'=q^p\ell'$.

\begin{theoremn}\label{thm field}
The groups $P,Q$ are elementary abelian and
$$
 \begin{aligned}
 P\rtimes U&\simeq\F_{p^q}^{+}\rtimes\ker N_{\F_{p^q}/\F_p},\\
 Q\rtimes V&\simeq\F_{q^p}^{+}\rtimes\ker N_{\F_{q^p}/\F_q}.
 \end{aligned}
$$
The norm kernels act by multiplication. The fixed groups $B,A$ are
the additive groups of the respective prime subfields.
\end{theoremn}

\begin{proof}[\textbf{Proof.}]
The sets $(X^\#)^G,(Y^\#)^G$ and $\VV^G$ are pairwise disjoint.
Mixed elements have order $pq$, whereas $q\nmid|X|$ and $p\nmid|Y|$.
If $S$ is of Type II, then $P_0=1$ and $P\leq Z(X)$.
For $1\neq x\in X\cap Y^g$, TI would give $P\leq C_G(x)\leq T^g$,
contrary to $|T|_p=p$. If $T$ is of Type II, the same argument
applies with the groups interchanged.

The mean of $\mathcal E(\zeta)$ on $G$ is one as $\nm \zeta=1$ and
$\zeta\perp E_G$. On $\VV$, $\zeta=\alpha_i\beta_j$ has absolute value
one and each factor sums to $-1$ on the nonidentity elements.
Thus, $\VV^G$ contributes $((p-1)(q-1)+1)/(pq)$ to the mean.
The complement of the three sets is a union of generator sets
and contributes a nonnegative amount. Adding \eref{fieldX} and
its row analogue to the mixed contribution and multiplying by $pq$ gives
$$
 2\leq \frac{u+1}{\ell p^{q-1}}+\frac{v+1}{\ell' q^{p-1}}.
 \eqn{force}
$$
In the split case of Lemma \ref{lem module}, the common weight
order is odd and divides $p-1$. Thus,
$u\leq((p-1)/2)^{q-1}<\Phi_q(p)/4$. In the transitive case the
weights are the $p$-power conjugates of a faithful weight $\lambda$.
Their product is trivial, giving $\lambda^{\Phi_q(p)}=1$ and hence
$u\mid\Phi_q(p)$. Applying the same argument on the other side,
we see that each of
$$
 a=\frac{u}{\ell\Phi_q(p)},\qquad b=\frac{v}{\ell'\Phi_p(q)}
$$
is either one or at most $1/3$ by oddness. Since $p\geq5$, $q\geq3$,
the geometric sums in \eref{force} give
$$
 2<\frac54 a+\frac32 b+\frac1{25}+\frac1{81}.
$$
If either ratio is at most $1/3$, then the right hand side is at most
$5/12+3/2+1/25+1/81<2$. Hence, both are one.
Thus, $\ell=\ell'=1$, $u=\Phi_q(p)$, $v=\Phi_p(q)$ and both
Frobenius permutations are transitive. By the choice of the
quotients, $P_0=C=1$ and $Q_0=C_*=1$. In particular, $P,Q$ are
elementary abelian by Lemma \ref{lem split}.

On $P$, the algebra generated by $U$ over $\F_p$ is commutative.
It acts irreducibly, as a submodule over $\F_p$ gives a
Frobenius-invariant set of weight lines after scalar extension.
Thus, every nonzero element has zero kernel, and the finite algebra
is a field. Each line over it is $U$-invariant. Hence, $P$ has
dimension one over this field of order $p^q$.

Choose a nonzero vector of $B=C_P(A)$ for $1$. As $A$ normalizes
$U$, it acts on the field by conjugation, and fixing $1$ makes
this its action on $P$ as well. The action is faithful as
$C_U(A)=1$ and $|A|=q$. Its fixed field is $\F_p$.
The cyclic multiplicative group has just one subgroup of order
$\Phi_q(p)$, the norm kernel. This gives $U$. On $Q$ we obtain
$\F_{q^p}$ in the same way, taking $1$ in $A=C_Q(B)$.
Here $B$ fixes $\F_q$ and $V$ is the norm kernel of order $\Phi_p(q)$.
\end{proof}

\section{Parity in the final comparison}\label{sec final}

We find a Frobenius maximal subgroup for Corollary \ref{cor mass}
and test $Y$ against differences from both partners. Parity forces
more grid entries into its support than the bound allows.

By Theorem \ref{thm field}, $U,V$ are cyclic, which excludes Type IV.
Choose $S$ of Type II, with $u\geq v$ if both partners are of Type II.
If this choice interchanges $S$ and $T$, we interchange all the associated
data, in particular $(P,U,A,p,u)$ with $(Q,V,B,q,v)$ and the rows of
the grid with its columns. We no longer assume $q<p$. Then
$$
 u=\Phi_q(p),\quad v=\Phi_p(q),\quad u\equiv v\equiv1\pmod{pq},
 \qquad n_S=(u-1)/q,\quad n_T=(v-1)/p.
 \eqn{indices}
$$
The congruences follow from the geometric sums and the free actions
of $A,B$ on $U^\#,V^\#$ respectively. In particular, $u,v\geq2pq+1$.

\subsection{A normalizer in the second partner}
We need a Type I maximal subgroup whose normal Hall subgroup
properly contains $U$. To exclude equality we prove
$$
 N_{QB}(U)=A . \eqn{intersection}
$$
By Section \ref{sec partners} and Theorem \ref{thm field}, $P,Q$
are elementary abelian Sylow subgroups. They are TI with normalizers
$S,T$ as $X=P$ and $Y=Q$ in Section \ref{sec field}. The cyclic
groups $U,V$ act freely by field multiplication.

\begin{proof}[\textbf{Proof of \eref{intersection}}]
Take $R$ of prime order in $U$. Then $C_Q(R)=1$, as otherwise
TI of $Q$ puts $R$ in $T$, contrary to $S\cap T=W$. Thus,
$N_Q(U)\leq N_Q(R)$ embeds in the cyclic group $\aut(R)$.
As $Q$ is elementary abelian, $N_Q(U)=A$.

A larger normalizer in $QB$ has order divisible by $p$, so assume
that $t=b^y$ normalizes $U$ with $b\in B^\#$ and $y\in Q$.
Then $y\notin A$ as $N_P(U)=C_P(U)=1$. We compare the actions on
$p$ conjugates of $P$, denoting one of them here by $P_0$.
Fix $x\in U^\#$ and set, with indices modulo $p$,
$$
 y_i=y^{b^i},\quad P_i=P^{y_i},\quad S_i=S^{y_i},\quad
 x_i=x^{t^i},\qquad X_{ij}=x_i^{\,b^j y_i}.
$$
The $P_i$ are distinct. In fact, $N_Q(P)=S\cap Q=A$ and
$B$ acts freely on $(Q/A)^\#$ by coprime lifting as $C_Q(B)=A$.
Conjugation by $b$ cycles the $P_i$. Since $Q$ is abelian,
$t^i b^j y_i=y^{-1}b^{i+j}y_j y_i$ gives $X_{ij}=X_{ji}$.
As $x_i\in U^\#$ acts freely on $P^\#$, we have
$a_i=X_{i1}X_{i0}^{-1}=(b^{-1}x_i b x_i^{-1})^{y_i}\in P_i^\#$.
The elements $b,x_i b x_i^{-1}$ commute in $P$, and so
$X_{ij}=a_i^jX_{i0}$. Using $X_{i0}=X_{0i}$ and writing $c=a_0$,
we obtain that
$$
 a_i^j c^i=a_j^i c^j. \eqn{array}
$$

Write $\alpha(g)=cgc^{-1}$, $d=a_1c^{-1}$ and $d_i=\alpha^i(d)$.
For $i\geq1$, the cases $j=1,2$ in \eref{array} give respectively
$$
 D_i=a_i c^{-1}=a_1^i c^{-i}=d_0\cdots d_{i-1},\qquad
 D_i\alpha(D_i)=a_2^i c^{-i}=\prod_{k=0}^{i-1}\alpha^k(D_2).
$$
Take the last product in increasing order. Compare it at $i+1$
and $i$, using $D_{i+1}=D_i d_i$ and $\alpha^i(D_2)=d_i d_{i+1}$.
Canceling $D_i$ on the left and $d_{i+1}$ on the right gives
$d_i\alpha(D_i)=\alpha(D_i)d_i$. As $\alpha(D_i)=d_1\cdots d_i$,
we get that $[d_i,d_1\cdots d_{i-1}]=1$. Shifting by powers of
$\alpha$ gives $[d_m,d_j\cdots d_{m-1}]=1$ for every $j<m$.
Comparing successive starting indices gives $[d_m,d_j]=1$.
Thus, $D=\langle d_j:j\in\Z\rangle$ is abelian.

Both $c$ and $a_1=dc$ normalize $D$, hence also its Sylow $p$-subgroup
$O_p(D)$ since $D$ is abelian. For $i=0,1$, the $p$-group $O_p(D)\langle a_i\rangle$ lies in
$P_i$, the unique Sylow $p$-subgroup containing $a_i$ by TI.
Thus, $O_p(D)\leq P_0\cap P_1=1$.
The endomorphism $z\mapsto\prod_{j=0}^{p-1}\alpha^j(z)$ kills $d$
as $(dc)^p=c^p=1$, and hence its translates $d_j$, which generate $D$.
On $C_D(c)$ it is the $p$th power map, so $C_D(c)=1$ as $O_p(D)=1$.
Thus, $z\mapsto z\alpha(z)^{-1}$ is bijective on $D$.
Write $d=z\alpha(z)^{-1}$ and set $w=zc$.
Then $w^p=1$, and expanding its powers gives
$$
 w^icw^{-i}=z\alpha^i(z)^{-1}c=D_i c=a_i\qquad(i\geq1).
$$
Since $w^p=1$, the formula holds cyclically. Thus, conjugation
by $\beta=w^{-1}$ sends $a_i$ to $a_{i+1}$ and hence $P_i$ to
$P_{i+1}$ by TI.

For $j=1,2$, set $J_j=S_0\cap S_j$. It contains $A$ and
$X_{0j}=X_{j0}$, and has no nonidentity $p$-elements by TI.
Thus, $J_j\cap(PU)^{y_0}$ embeds in $U$ and is cyclic.
It contains $X_{0j}$ and so centralizes it. Hence, it lies in
$U^{b^j y_0}$ as $C_{PU}(x)=U$. The two conjugates for $j=1,2$
meet trivially. In fact, $z\in U$, $z^b\in U$ imply
$z^{-1}z^b\in U\cap P=1$ and $C_U(b)=1$.
Thus, $S_0\cap S_1\cap S_2$ embeds in $S_0/(PU)^{y_0}$ and
equals $A$ as it contains $A$. Now $\beta b^{-1}$ normalizes
every $P_i$, and so lies in $A$. As $[A,B]=1$ and $\beta^p=1$,
we obtain that $\beta=b$.

Finally, $a_0^b=a_1$ and $y_0 b=b y_1$, together with the fact that
$b$ centralizes $b^{-1}x b x^{-1}\in P$, give
$b^{-1}x b x^{-1}=b^{-1}x_1 b x_1^{-1}$. Thus,
$x_1^{-1}x\in C_U(b)=1$. But $x=x^t$ would put $x$ in
$C_G(t)=(PA)^y$, as $C_G(b)\leq S$ by TI and $C_S(b)=PA$.
This contradicts $(|x|,pq)=1$ and $x\neq1$.
\end{proof}

\begin{lemman}\label{lem normalizer}
There is a Frobenius maximal subgroup $L=H\rtimes E$ of Type I,
$H=H_L\geq U$, with
$$
 E=A\quad\text{or}\quad E=A\times B^y\ (y\in Q).
$$
For $h=|H|$, $e=|E|$, we have $h/e>2u$.
\end{lemman}

\begin{proof}[\textbf{Proof.}]
Take a Sylow subgroup $R\neq1$ of $U$ and a maximal subgroup $L$ containing
$N_G(R)$. Then $UA\leq L$ as $U$ is cyclic. If $L$ were conjugate
to $S$, then $R$ would be a Sylow subgroup of $L$ and its prime would lie in
$\sigma(L)=\sigma(S)$, which is not possible. If $L=T^g$, then
$A\leq Q\cap Q^g$ as $Q$ is a normal Sylow subgroup of $T$, and so $L=T$ by
TI, contradicting $S\cap T=W$. Thus, $\kappa(L)$ is empty.

Set $H=H_L$ and choose a complement $E$ containing $A$, which is possible
as $q\in\sigma(T)$. The Sylow subgroups $P,Q$ are elementary
abelian of ranks $q,p\geq3$, and so $p,q$ are ideal and neither is in
$\tau_2(L)$ by Section \ref{sec hall}. Thus, $A$ acts freely on $H^\#$.
We also have $N_G(A)=QB$, as the normalizer lies in $T$ by TI of $Q$ and
only the identity multiplier in $V$ preserves the prime field
line, since $V\cap\F_q^\times=1$ by the free action of $B$.

Suppose that $r\in\tau_2(L)$ and let $A_r$ be the unique plane at $r$
in $E$ as in \eref{rankfacts}. Since $C_G(A)\leq QB$ and $r\neq p,q$,
$A$ acts freely on $A_r^\#$. Take a Sylow factor $H_s\neq1$
of the nilpotent group $H$. On $\Omega_1(Z(H_s))$, every
$A_r$-weight is nontrivial as $C_H(A_r)=1$. Thus, over a splitting
field the $A$-translates of a weight vector lie in distinct weight
spaces. Their sum is a nonzero fixed vector, contrary to freeness
of $A$. Hence, $\tau_2(L)=\varnothing$ and $E$ acts freely on $H^\#$.

Now $E'$ is nilpotent with cyclic Sylow subgroups, and hence cyclic.
If $A$ acts nontrivially on $E'$, then it acts nontrivially on a subgroup
of prime order $r\neq q$ there. To see this, note that its action on the $q$-part is
trivial as Sylow $q$-subgroups are cyclic, and the kernel of reduction
on a cyclic $r$-group is an $r$-group. The same weight argument
gives a contradiction. Thus, $A$ centralizes $E'$. Since
$A^g\leq AE'$ for $g\in E$, every conjugate of $A$ in $E$ commutes
with $A$ and equals it by cyclicity of the Sylow $q$-subgroups.
Hence, $E\leq N_G(A)=QB$. Modulo $H$, the image of $U=[U,A]$
lies in the normal image of $A$. Thus, $U\leq H$ as $q\nmid u$.
Since $E\cap Q=A$ by cyclicity, the two possibilities for $E$
follow by Sylow conjugacy.
If $H=U$, then $E=A$ gives $L\leq S$, and $E=A\times B^y$ contradicts
\eref{intersection}. Thus, $h/u>1$ is odd and congruent to $1$ modulo
$e$ by freeness and \eref{indices}. It follows that $h/u\geq2e+1$.
\end{proof}

\subsection{The Frobenius projection}
Apply Theorem \ref{thm delete} to $L=H\rtimes E$ of Lemma \ref{lem normalizer}.
Here $H$ is nilpotent by Section \ref{sec one}. We need a central
$E$-invariant subgroup $1<Z<H$. Use $Z(H)$ if $H$ is nonabelian.
Otherwise, take any nontrivial proper characteristic subgroup if
one exists. The remaining case is elementary abelian by considering
Sylow factors and $\Phi(H)$. Then $1<U<H$ is cyclic of prime order
$u$ and $e\mid u-1$ by \eref{indices}. Thus, $E$ has an invariant
line over $\F_u$, giving $Z$.

As $E$ acts freely on $H^\#$, Section \ref{sec centre} gives a
mode with orbit of length $e$ and $\sqrt h-\sqrt{|H:Z|}>e$.
Section \ref{sec partners} gives \eref{dadehyp} on $H^\#$.
Take $Y$ from Corollary \ref{cor mass}.
Every element of $\mathcal A$ has a nontrivial power in a conjugate
of $H$. Thus, $\mathcal A$ misses $\VV$ as $(h,pq)=1$ by the prime
partition. The deleted axes vanish there as in Theorem \ref{thm five},
and hence so does $Y$.

\begin{theoremn}\label{thm exclude}
No pair of Type P partners can occur.
\end{theoremn}

\begin{proof}[\textbf{Proof.}]
We first show that $n_T+2<2u<h/e$. The second follows from
Lemma \ref{lem normalizer}. If $T$ is of Type II, the first follows
from $v\leq u$ and \eref{indices}. Assume that $T$ is of Type III.
Then $\Delta(T)=(T')^\#$. For each $B$-orbit of nonprincipal
linear modes $\lambda$ of $V$, lifted to $T'$, set
$$
 b_\lambda=\tau_{\Delta(T)}\bigl(\ind_{T'}^T(E_{T'}-\lambda)\bigr).
$$
These $n_T$ vectors have principal coefficient one and squared
norm $p+1$ by adjointness and freeness of $B$ on the modes.
Their supports miss $\mathcal A$ by Section \ref{sec partners}
as $T'=H_T$. Inversion pairs the orbits as $|B|$ is odd.
Choose one $\lambda$ from each of the $n_T/2$ pairs.

The skew differences are orthogonal of squared norm two as the
common principal induction cancels. Their two sign components have
equal norm and are negatives of one another's transposes. Thus,
$\xi_\lambda=-(b_\lambda-\conj{b_\lambda})_+$ are orthonormal
nonprincipal signed units and $b_\lambda+\xi_\lambda$ is symmetric.
As $p+1<2u<h/e$, Corollary \ref{cor mass} gives $\ip Y{\xi_\lambda}\equiv1\pmod2$.
By symmetry the transposes give another $n_T/2$ odd coefficients.
Including the principal coefficient gives $1+n_T\leq\nm Y^2=e$.
Hence, $n_T+2\leq e+1\leq pq+1<2u$.

For the comparison with the grid, we use the differences in
\cite[(13.18)]{PF}. For each $j\neq0$, set
$$
 b_j=\tau_{\Delta_0(S)}\bigl(\ind_{PA}^S E_{PA}-\mu_{0j}\bigr).
$$
The action on the cosets of $PA$ is the affine action on $U$.
Its trace is $u$ on $P$, zero on $PU\setminus P$ and one elsewhere,
as each nonidentity element of $A$ acts freely on $U^\#$.
Thus, its squared norm is $(u+q-1)/q=1+n_S$.
It is perpendicular to $\mu_{0j}$ by averaging over $P$.
In fact, $\mu_{0j}|_{PU}=\eta_j$ is induced from a nonprincipal
mode of $P$ by Lemma \ref{lem split}. Thus, it vanishes on
$PU\setminus P$. Also, $\mu_{0j}$ has degree $u$ and value one
on $A^\#$ by \eref{local} and $\varepsilon_j=1$.
Hence, the difference is supported on $P^\#\cup\VV^S$.
By TI its image is supported on $(P^\#)^G\cup\VV^G$, disjoint
from $\mathcal A$ by the same order argument as above. We have
$$
 \ip{b_j}{E_G}=1,\quad \nm{b_j}^2=2+n_S<2u,\quad
 b_j-\conj{b_j}=Z_{0,-j}-Z_{0j}
$$
by \eref{transfer} for $j,-j$. Thus, $b_j+Z_{0j}$ is symmetric.
Since $\nm{b_j}^2<h/e$, Corollary \ref{cor mass} gives
$\ip Y{Z_{0j}}\equiv\ip{b_j}{E_G}=1\pmod2$.
Interchanging the sides gives the same assertion for $Z_{i0}$,
$i\neq0$, as $2+n_T<2u$. This works for Type III as well,
using TI of $Q^\#$ and $\VV$.

Write $y_{ij}=\ip Y{Z_{ij}}$. Since $Y$ vanishes on $\VV$,
\eref{additive} gives $y_{ij}=y_{i0}+y_{0j}-1$ as in
\cite[(14.11.2)]{PF}. Thus, all $pq$ coefficients are odd and
$pq\leq\sum_{i,j}y_{ij}^2\leq\nm Y^2=e\leq pq$.
Hence, $e=pq$ and $Y$ lies in the grid span.

Take $\Xi=(P^\#)^G\cup(Q^\#)^G\cup\VV^G$.
Off $\Xi$ the differences of transpose entries in the first row
and column vanish by the formulas for $b_j$ and their counterparts.
Subtracting the transpose of \eref{rectangle} gives the same
for every entry, as the induction is supported on $\VV^G$.
Since $Y$ is symmetric and lies in the grid span,
$Y_+-\conj{Y_+}$ is a linear combination of these differences.
Thus, \eref{masslower} applies with this $\Xi$.
By TI, the first two parts have relative sizes
$(1-1/|P|)/(qu)$ and $(1-1/|Q|)/(pv)$. Hence,
$$
 \frac1{2pq}>\frac eh
 \geq 1-\frac{h-1}{eh}-\frac1{qu}-\frac1{pv}
                  -\frac{(p-1)(q-1)}{pq}
 >\frac{p+q-3}{pq}.
$$
Here $p/u+q/v<1$ by \eref{indices}. This is not possible.
\end{proof}

\begin{proof}[\textbf{Proof of the theorem of Feit and Thompson}]
Let $G$ be a counterexample of least order.
By Proposition \ref{prop typeP}, some maximal subgroup is of Type P.
Proposition \ref{prop partners} gives a pair of partners,
contrary to Theorem \ref{thm exclude}.
\end{proof}

\section*{Acknowledgement}
The author made extensive use of large language models to explore proof strategies,
examine individual arguments, and refine the exposition.


\begin{thebibliography}{99}

\bibitem{B} H. Bender, \textit{On the uniqueness theorem,} Illinois J. Math. 14 (1970), 376--384.

\bibitem{BG} H. Bender and G. Glauberman, \textit{Local Analysis for the Odd Order Theorem,} with the assistance of W. Carlip. London Mathematical Society Lecture Note Series, 188. Cambridge University Press, Cambridge, 1994.

\bibitem{C} M. J. Collins, \textit{Characters of finite groups having a self-normalising cyclic subgroup,} J. Algebra 119 (1988), 282--297.

\bibitem{D} E. C. Dade, \textit{Lifting group characters,} Ann. of Math. (2) 79 (1964), 590--596.

\bibitem{DDMS} J. D. Dixon, M. P. F. du Sautoy, A. Mann and D. Segal, \textit{Analytic Pro-$p$ Groups,} 2nd ed. Cambridge Studies in Advanced Mathematics, 61. Cambridge University Press, Cambridge, 1999.

\bibitem{FHT} W. Feit, M. Hall, Jr. and J. G. Thompson, \textit{Finite groups in which the centralizer of any non-identity element is nilpotent,} Math. Z. 74 (1960), 1--17.

\bibitem{FT} W. Feit and J. G. Thompson, \textit{Solvability of groups of odd order,} Pacific J. Math. 13 (1963), 775--1029.

\bibitem{Gl} G. Glauberman, \textit{A new look at the Feit-Thompson odd order theorem,} Mat. Contemp. 16 (1999), 73--92.

\bibitem{Gon} G. Gonthier et al., \textit{A machine-checked proof of the odd order theorem,} in: Interactive Theorem Proving, Lecture Notes in Computer Science, 7998. Springer, Berlin, 2013, 163--179.

\bibitem{Go} D. Gorenstein, \textit{Finite Groups,} 2nd ed. Chelsea, New York, 1980.

\bibitem{Isch} I. M. Isaacs, \textit{Character Theory of Finite Groups,} AMS Chelsea Publishing, Providence, RI, 2006.

\bibitem{Isc} I. M. Isaacs, \textit{Finite Group Theory,} Graduate Studies in Mathematics, 92. American Mathematical Society, Providence, RI, 2008.

\bibitem{CN} M. Yasir K{\i}zmaz, \textit{A real matrix argument for the Feit-Hall-Thompson CN theorem,} unpublished manuscript.

\bibitem{ysr} M. Yasir K{\i}zmaz, \textit{Character free proofs for two solvability theorems due to Isaacs,} Comm. Algebra 46 (2018), no. 6, 2631--2634.

\bibitem{Pe} T. Peterfalvi, \textit{Simplification du chapitre VI de l'article de Feit et Thompson sur les groupes d'ordre impair,} C. R. Acad. Sci. Paris S\'er. I Math. 299 (1984), no. 12, 531--534.

\bibitem{PF} T. Peterfalvi, \textit{Character Theory for the Odd Order Theorem,} translated by R. Sandling. London Mathematical Society Lecture Note Series, 272. Cambridge University Press, Cambridge, 2000.

\bibitem{Q} D. Quillen, \textit{Working papers, 1969--20,} Clay Mathematics Institute, Daniel Quillen archives, 1969, manuscript leaves 5--6 (scan pp. 31--32). Available at \url{https://www.claymath.org/library/Quillen/Working_papers/quillen\%201969/1969-20.pdf}.

\bibitem{Si} D. A. Sibley, \textit{Coherence in finite groups containing a Frobenius section,} Illinois J. Math. 20 (1976), 434--442.

\bibitem{Su} M. Suzuki, \textit{The nonexistence of a certain type of simple groups of odd order,} Proc. Amer. Math. Soc. 8 (1957), 686--695.

\end{thebibliography}
\end{document}